\documentclass[12pt,reqno]{amsart}
\AtBeginDocument{\addtocontents{toc}{\protect\setlength{\parskip}{0pt}}}

\usepackage{amsfonts}
\usepackage{dsfont}
\usepackage{amsmath}
\usepackage{amssymb}
\usepackage{mathrsfs}
\usepackage{url}
\usepackage{amscd}
\usepackage{caption}
\usepackage{enumitem}
\usepackage{graphicx, subfig}
\usepackage[breaklinks]{hyperref}
\usepackage{tikz-cd}
\usetikzlibrary{calc}
\newtheorem{theorem}{Theorem}[section]
\newtheorem{lemma}[theorem]{Lemma}
\newtheorem{proposition}[theorem]{Proposition}

\theoremstyle{definition}
\newtheorem{definition}[theorem]{Definition}
\newtheorem{example}[theorem]{Example}

\theoremstyle{remark}
\newtheorem{remark}[theorem]{Remark}

\numberwithin{equation}{section}

\newcommand{\Z}{\mathbb Z}

\newcommand{\Qbar}{\overline{\mathbb Q}}
\newcommand{\Gm}{\mathbb G_{\mathrm m}}
\newcommand{\supp}{\operatorname{supp}}
\newcommand{\rank}{\operatorname{rank}}

\newcommand{\Span}{\operatorname{span}}

\newcommand{\cP}{\mathcal P}

\begin{document}

\title%{2D anisotropic FUP and quantum open baker's map}
{Discrete FUP for Cantor sets in higher dimension}
%{Anisotropic FUP and  quantum open baker's map\\in two dimensions}
%{Anisotropic FUP and quantum open map\\in two dimensions}

\author{Zhirui Li and Hong Zhang}

\address{Qiuzhen College, Tsinghua University, Beijing 100084, China}
\email{lizhirui12@gmail.com}
\email{hong-zha23@mails.tsinghua.edu.cn}


\date{\today. 
% \ \emph{2020 AMS MSC.}   
% 28A80, 42B10, 43A32, 58J50, 58J40, 81Q50, 81Q12. \\ \emph{Keywords.}   
% anisotropic quantum open baker's map, spectral gap for quantum chaos, anisotropic fractal uncertainty principle,  
% anisotropic porosity, Bedford–McMullen carpet.
}

%\subjclass{Primary 14J60, Secondary 14F05, 14D20}
%\keywords{haha}
%\thanks{}
%\dedicatory{}
\maketitle
\begin{abstract}
    We prove that a self-similar Cantor set in $\mathbb{Z}_{N_1}\times \mathbb{Z}_{N_2}\times \cdots \mathbb{Z}_{N_n}$ has a
    fractal uncertainty principle if and only if it does not contain a pair of orthogonal affine subspaces. This a generalization of \cite{Cohendiscrete} and \cite{jin2026anisotropic} to the higher-dimensional case $n\geq 3$. The mainly new ingredient compared to these two works is a new method in counting torsion points, using input from \cite{Mar19}. Our result has natural applications to open quantum systems. 
\end{abstract}

\tableofcontents  %目录

\section{Introduction}
\label{sec:introduction}

Let $M_1\geq M_2\cdots \geq M_n\geq 2$ be integers.  
Let $D=\operatorname{diag}(M_1,M_2\dots M_n)$ be an $n\times n$ diagonal integer matrix.
Define the group 
\[
    G_k=\mathbb{Z}^n/D^k\mathbb{Z}^n= \mathbb{Z}_{M_1^k}\times \mathbb{Z}_{M_2^k}\times \cdots 
    \mathbb{Z}_{M_n^k}\simeq \prod_{j=1}^n\{0,1,2\cdots M_j^k-1\}
\]
Let $\mathcal{A}, \mathcal{B} \subsetneq \prod_{j=1}^n \{0, 1, \dots, M_j - 1\}$ be non-trivial alphabets (i.e., non-empty proper subsets).
Define $\mathcal{X}_k,\mathcal{Y}_k\subset G_k$ be the \textit{discrete Cantor sets} 
associated with the alphabets $\mathcal{A}$ and $\mathcal{B}$, respectively, that is 
\[
    \mathcal{X}_k=\left\{\sum_{j=0}^{k-1} D^{j}a_j\,(\operatorname{mod}{D^k\mathbb Z^n}):a_j\in \mathcal{A}\right\},
    \quad \mathcal{Y}_k=\left\{\sum_{j=0}^{k-1} D^{j}b_j\,(\operatorname{mod}{D^k\mathbb Z^n}):b_j\in \mathcal{B}\right\}.
\]
Denote $\mathbf{X},\mathbf{Y}\subset \mathbb{T}^n=\mathbb{R}^n/\mathbb{Z}^n$ the limiting 
Cantor sets of $\mathcal{X}$, that is 
\[
    \mathbf{X}=\left\{\sum_{j=1}^{\infty}D^{-j}a_j:a_j\in \mathcal{A}\right\}\subset \mathbb{T}^n,\quad \mathbf{Y}=\left\{\sum_{j=1}^{\infty}D^{-j}b_j:b_j\in \mathcal{B}\right\}\subset \mathbb{T}^n
\]
In this paper we give a complete characterization of 
the condition under which the discrete \textit{fractal uncertainty principles}(FUP) holds, in terms of the existence of orthogonal 
affine torus in the limiting Cantor sets. The main theorem is
\begin{theorem}\label{thm:main theorem}
    The following two conditions are equivalent.
    \begin{itemize}
        \item there exists $\beta>0$ and constant $C>0$, so that the following discrete FUP holds 
        \begin{equation}
            ||\mathds{1}_{\mathcal{Y}_k} \mathcal{F}_{G_k}\mathds{1}_{\mathcal{X}_k}||\leq CM_n^{-k\beta}
        \end{equation}
        \item The pair $(\mathbf{X},\mathbf{Y})$ of limiting Cantor sets satisfies the following \textbf{No-Orthogonality} condition:
        for every rational linear subspace $V\subset \mathbb{R}^n$ with $W=V^{\perp}$, 
        if $\mathbf{p}+\mathbb{T}_V\subset \mathbf{Y}$ for some $\mathbf{p}\in\mathbb{T}^n$, 
        then $\mathbf{q}+\mathbb{T}_{W}\nsubseteq \mathbf{X}$ for every $\mathbf{q}\in\mathbb{T}^n$.  
    \end{itemize}
\end{theorem}

Here we state the notation to understand this theorem.
For a rational linear subspace $V\subset\mathbb R^n$, namely a linear
subspace spanned by $V\cap\mathbb Z^n$, equivalently $V$ admits a basis consisting of 
integer vectors.  We write
$$
\Lambda_V:=V\cap\mathbb Z^n,
\qquad
\mathbb T_V:=(V+\mathbb Z^n)/\mathbb Z^n
\simeq V/\Lambda_V.
$$
Thus $\mathbb T_V$ is the subtorus of $\mathbb T^n$ associated with
$V$. If $W=V^\perp$, then $W$ is again rational, and we refer to
$\mathbb T_W$ as the orthogonal complementary subtorus of
$\mathbb T_V$.

We recall the (unitary) Fourier transform on $G_k$ is given by
\begin{equation}\label{eq:Disc}
    \mathcal{F}_{G_k}u(x)=\frac{1}{\sqrt{|G_k|}}\sum_{y\in G_k} \exp(2\pi i \langle x,D^{-k}y\rangle) \,u(y)
\end{equation}

This theorem should be viewed as a natural generalization of \cite{Cohendiscrete} and 
\cite{jin2026anisotropic} to the higher dimensional case $n\geq 3$.

\subsection{Background and Related paper}

The \textit{Fractal Uncertainty Principle} (FUP), introduced by Dyatlov and Zahl in \cite{dyatlov2016spectral}, asserts roughly that no non-trivial function can be simultaneously localized in both position and frequency near fractal sets. Quantitatively, given $0 < h \ll 1$ and subsets $X, Y \subset \mathbb{R}^d$, one considers the semiclassical Fourier transform
\[
\mathcal{F}_h f(\xi) := (2\pi h)^{-d/2} \int_{\mathbb{R}^d} e^{-\frac{i}{h} \langle x, \xi \rangle} f(x) \, dx.
\]
An FUP is said to hold for a pair of subsets $X,Y\subset \mathbb{R}^n$ if there exist constants $\beta > 0$ and $C > 0$ such that for all $h \in (0, 1)$,
\begin{equation}\label{eq:FUP-def}
\|\mathds{1}_{X_h} \mathcal{F}_h \mathds{1}_{Y_h}\|_{L^2(\mathbb{R}^d) \to L^2(\mathbb{R}^d)} \le C h^\beta,
\end{equation}
where $X_h$ and $Y_h$ denote the $h$-neighborhood of $X$ and $Y$, respectively.
This principle has striking applications in quantum chaos, notably in establishing spectral gaps for open quantum systems \cite{dyatlov2016spectral,bourgain2018spectral,MR4736525,tao2024spectral} and characterizing the support of semiclassical measures  \cite{MR3849286,MR4374954,athreya2025semiclassical,kim2025semiclassical}. Beyond quantum chaos, it can also be applied in control theory and observability estimates on negatively curved manifolds \cite{MR3934848,MR4061399,FuGongWang2026Observability}.

In dimension one, the continuous FUP is now well understood thanks to the milestone work of Bourgain and Dyatlov \cite{bourgain2018spectral}, who established \eqref{eq:FUP-def} whenever $X$ and $Y$ satisfy David-Alhfors regularity, or more generally \textit{porous} sets at scales between $h$ and $1$, see e.g. \cite[Definition 5.1]{MR3849286} for the definition. In higher dimensions, however, the situation is substantially more delicate. The natural generalization of 1D-porosity to higher dimension, such as \textit{ball porosity}, is no longer sufficient to guarantee an FUP. Indeed, let $V\subset \mathbb{R}^d$ be a non-trivial linear subspace and $V^\perp$ be its orthogonal complement, if $X$ contains an affine $V$ and $Y$ contains an affine $V^\perp$, then FUP fails for the pair $X,Y$ trivially. Thus, additional geometric conditions are indispensable to eliminate such flat subspace obstructions.

To overcome this difficulty in higher dimensions, Cohen \cite{MR4927737} achieved a major breakthrough by introducing the notion of \textit{line porosity} and proving a higher-dimensional continuous FUP under the assumption that one set is ball-porous while the other is line-porous. His approach built upon the work of Han--Schlag \cite{MR4085124}, which established an FUP under the existence of a \textit{damping function}; Cohen \cite{MR4927737} then showed that line porosity guarantees such a damping function, via  establishing a higher-dimensional \textit{Beurling–Malliavin multiplier theorem}. 
See also \cite{dyatlov2018dolgopyat}, \cite{CladekTao} and \cite{MR4930594} for 
the improvement of the exponent $\beta$ in \eqref{eq:FUP-def} over the \textit{pressure bound} given by the (upper box) dimension of the sets $X,Y$.

However, line porosity is a rather stringent restriction, whereas ball porosity is much easier to satisfy, and Cohen's result is in this sense unbalanced with respect to the two sets. In most applications to quantum chaos, the sets $X$ and $Y$ typically play dual roles and share identical geometric properties; one should therefore expect an FUP formulated under symmetric hypotheses on both sets, which remains a major open problem.

To bypass the multiscale analytical difficulties of the continuous setting, it is natural to study the FUP for discrete Cantor sets as a toy model. Here, the underlying self-similarity simplifies the problem, allowing one to leverage powerful algebraic structures that are otherwise inaccessible in the continuous case.

In the one-dimensional setting, Dyatlov and Jin \cite{dyatlov2017resonances} reduces the spectral gap problem for 1D \textit{open quantum baker's map}, a toy model of open quantum system, to an 1D FUP problem for discrete Cantor sets, that is $n=1$ in our notation. In the one-dimension case such discrete FUP can be obtained via elementary algebra. They also proved that the corresponding continuous FUP can imply such discrete FUP.
Cohen \cite{Cohendiscrete} established the two-dimensional discrete FUP for Cantor sets, that is 
the FUP holds if and only if the limiting Cantor sets do not contain a pair of orthogonal lines. His result corresponds to our notation as $n=2$ and $M_1=M_2$. Thus our main Theorem \ref{thm:main theorem} is a natural generalization of Cohen's 2D result to the higher-dimensional case $n\geq 3$.
Cohen's method relies on arithmetic geometry, particularly the torsion point counting theorem of Ruppert and Beukers--Smyths.
It says the torsion points of a curve not containing a torsion-line component admit a quadratic bound in the coordinate degrees, see \cite[\S4.1]{BS02} and \cite[Appendix~A]{Cohendiscrete} for the original argument, explanation and proof sketch respectively.
More recently, based on the work of Cohen \cite{Cohendiscrete}, Jin, Zhang and the second author \cite{jin2026anisotropic} considered an anisotropic discrete FUP in two dimensions, that is $n=2$ and $M_1>M_2$.

For further quantitative investigations into the optimal exponent $\beta$ in \eqref{eq:FUP-def}—in both continuous and discrete settings, ranging from explicit lower bounds in general and random setups to sharp maximizers for specific patterns—we refer the reader to \cite{dyatlov2017resonances,MR4081109,MR4779150,han2024fractal,kangabire2024bounds,lai2025fractal,jin2026quantitative,cohen20261}.

\subsection{Proof sketch and Comparison to Cohen's proof}

The self-similarity of discrete Cantor sets imply the following 
sub-multiplicativity
\begin{equation}\label{eq:sub-multiplicativity}
    || \mathds{1}_{\mathcal{Y}_{k_1+k_2}} \mathcal{F}_{G_{k_1+k_2}}\mathds{1}_{\mathcal{X}_{k_1+k_2}} ||_{\ell ^2\to \ell^2}
    \leq || \mathds{1}_{\mathcal{Y}_{k_1}} \mathcal{F}_{G_{k_1}}\mathds{1}_{\mathcal{X}_{k_1}} ||_{\ell ^2\to \ell^2} 
    || \mathds{1}_{\mathcal{Y}_{k_2}} \mathcal{F}_{G_{k_2}}\mathds{1}_{\mathcal{X}_{k_2}} ||_{\ell ^2\to \ell^2},
\end{equation}
for $k_1,k_2\in \mathbb{N}^*$, see for example \cite[Appendix A]{jin2026anisotropic} for the case $n=2$, and the generalization to all $n$ is trivial.

Due to this sub-multiplicativity, it suffices to show that for some $k\in \mathbb{Z}$, there does not exist 
non-zero functions $f_k:G_k\to \mathbb{C}$ with $\operatorname{supp} f_k\subset \mathcal{X}_k$ and $\operatorname{supp} \hat{f}_k\subset \mathcal{Y}_k$. 
So we assume for each $k\in \mathbb{Z}$ there exists a non-zero function $f_k:G_k\to \mathbb{C}$ with $\operatorname{supp} f_k\subset \mathcal{X}_k$ and $\operatorname{supp} \hat{f}_k\subset \mathcal{Y}_k$, and we need to do some operation on $f_k$ to deduce contradiction.

The key algebraic ingredient in Cohen's proof is the polynomial peeling lemma \cite[Lemma~20]{Cohendiscrete}, which leads to the Fourier multiplier lemma \cite[Lemma~11]{Cohendiscrete}. 
By identifying the discrete grid $(\mathbb Z/N\mathbb Z)^2$ with $\mu_N^2\subset(\mathbb C^\times)^2$, Cohen reduces the problem to torsion point counting. 
For an irreducible polynomial $P$ with $\deg P\le D$ which does not define a torsion line, the Ruppert and Beukers--Smyth theorem \cite[Theorem~19]{Cohendiscrete} gives $|Z(P)\cap\mu_\infty^2|\le 22D^2$.
Combined with \cite[Lemma~21]{Cohendiscrete}, Cohen produces a polynomial $G$ of degree less than $D$ such that $0<|S\setminus Z(G)|\le(\frac{39}{40})|S|$. Repeating these steps and by induction, this finally proves Cohen's peeling lemma.

In higher dimensions, however, an irreducible hypersurface $V=Z(P)$ which is not a torsion coset may contain positive-dimensional torsion cosets, so $|V\cap\mu_\infty^n|$ can be infinite. 
To overcome this difficulty, we will not control \emph{the number of torsion points}, but the \emph{degrees of torsion loci} of each dimension, it coincide with the number of torsion points in dimension zero.
The Mart\'inez's estimate \cite[Theorem~1.4]{Mar19} controls these degrees in terms of the volume of the Newton polytope.

In Section~\ref{subsec: Torsion point counting}, we convert these degree bounds into estimates for the restriction ranks of weighted polynomial spaces on maximal torsion cosets by Proposition~\ref{prop:weighted-torsion-strata}. 
In Section~\ref{subsec:General peeling lemma}, we partition the set of torsion points $S$ into packets $S_j$ whose evaluation ranks $r_j=\operatorname{rank}(\mathcal P_{D/2}\to\overline{\mathbb Q}^{S_j})$ satisfy $\sum_jr_j\lesssim D^Q\lesssim\dim\mathcal P_{D/2}$ and treat them separately. 
This yields the anisotropic peeling lemma and, subsequently, the subspace multiplier lemma (Lemma~\ref{lem:relative-multiplier}) used in Section~\ref{sec:Induction Proof}.

Next we discuss our argument in Section~\ref{sec:Induction Proof}.
For convenience, we first assume that all $M_i$ are equal. By applying the multiplier lemma, for each $k$ we can reduce the support of the function to a hyperplane in $\mathbb{Z}^n / D^k \mathbb{Z}^n$, and we can push-forward it into the torus by the map $\iota_k=D^{-k}$. In Cohen's argument for $n=2$, it suffices to check whether the corresponding line in $\mathbb{T}^2$ is contained in the limiting Cantor set. In higher dimensions, the natural strategy is an induction on dimension: we restrict the function to the resulting hyperplane and iteratively invoke the multiplier lemma. In the second step we shall obtain a codimension-2 plane and so on. A major technical difficulty, however, is that this hyperplane may vary with $k$ and exhibit complicated behavior—due to wrapping on the torus, it may become extremely steep and wind densely along certain directions, or conversely, lie parallel to some of the coordinate axes. To resolve this issue, we extract a convergent subsequence of the \textbf{orthogonal complement} of these hyperplanes in the Hausdorff metric, whose existence is guaranteed by the Blaschke Selection Theorem, Proposition~ \ref{prop:Blaschke Selection Theorem}. Passing to the limit allows us to fix a uniform hyperplane across all $k$. Moreover, the function obtained by the multiplier lemma is supported in some hyperplane \textit{closed} to the limit hyperplane, thus we can transform their support into the limit hyperplane with small enlargement to the Fourier support, by simply restrict the function to the limit hyperplane, see the Step 1 argument in 
Section \ref{subsect:Sufficiency of the No-Orthogonality condition} for the detatils.

Let us consider the case $n=2$ and compare this Hausdorff limit argument with Cohen's approach in \cite[Section 3.3]{Cohendiscrete}. A hyperplane (line) in $\mathbb{T}^2$ can be characterized by its normal vector, which is a primitive integer vector $\mathbf{v} = (v_1, v_2) \in \mathbb{Z}^2$. For $n=2$, this yields a sequence $\{\mathbf{v}^k\}_{k=1}^\infty$ of primitive integer vectors in $\mathbb{Z}^2$, such that the support of $f_k$ is contained in the corresponding hyperplane in $G_k$. In our framework, the dichotomy is very clear: if the sequence $\{\mathbf{v}^k\}$ is bounded, taking the Hausdorff limit is equivalent to fixing an integer vector along a subsequence; if $\{\mathbf{v}^k\}$ is unbounded, the line spanned by $\mathbf{v}^k$, which is the orthogonal complement of the line with $\mathbf{v}_k$ as the normal vector, becomes increasingly dense and converge in the Hausdorff metric to the entire torus $\mathbb{T}^2$, up to some subsequence. Cohen observed that when the normal vectors become large, the resulting line wind densely around the torus (see \cite[Lemma 13]{Cohendiscrete}). Consequently, in his proof of 
\cite[Proposition 16]{Cohendiscrete} the vectors $\mathbf{v}^k$ are uniformly bounded, which is essentially the same as the case where the normal vector is fixed.

For general case that some $M_j$ may differ, we need to impose the restriction that this fixed hyperplane must be $D$-invariant. This can be achieved using Proposition \ref{prop:DkV will tends to Dinvariant W in limit}, and some trick involving the self-similarity of the Cantor set. See the Step 2 argument in 
Section \ref{subsect:Sufficiency of the No-Orthogonality condition} for the detatils.

\vspace{1\baselineskip}
\noindent

\textbf{Organization of the paper}. 
\begin{itemize}
    \item In Section 2, we collect some standard preliminaries for the proof of the main theorem. In particular, Section 2.2 reviews the technique of taking the Hausdorff limit, and Section 2.3 covers basic facts about the Fourier transform on finite abelian groups.
    \item In Section 3, we establish the peeling lemma (Theorem~\ref{thm:peeling}), which is the main algebraic tools of our multiplier argument in Section~\ref{sec:Induction Proof}. 
    Section~\ref{subsec: Weighted polynomial spaces and anisotropic degree} introduces weighted polynomial spaces and anisotropic degree, together with their basic properties in Lemma~\ref{lem:anisotropic-degree-properties}.
    In Section~\ref{subsec: Torsion point counting}, we use Martínez's torsion coset degree arguments \cite[Theorem~1.4]{Mar19} and Laurent's theorem \cite[Théorème~2]{Lau84} to control the restriction ranks of polynomial spaces on torsion cosets, see Proposition~\ref{prop:weighted-torsion-strata}. Section~\ref{subsec:General peeling lemma} combines these estimates with an inductive argument to prove the general peeling lemma (Theorem~\ref{thm:peeling}), and then deduces the multiplier lemma (Proposition~\ref{lem:multiplier lemma})  used in Section~\ref{sec:Induction Proof} .  
   \item Section 4 is devoted to the proof of the main theorem (Theorem~\ref{thm:main theorem}).  In Section 4.1, We extend the multiplier lemma to a subspace setting.
    In Section 4.2 we establish the sufficiency of No-Orthogonality condition. We apply the subspace multiplier lemma to the functions supported on the subspaces obtained by induction, as outlined in the proof sketch. 
    In Section 4.3, We construct a counterexample to the discrete FUP in the case where the non-orthogonality condition fails.
    \item In Section 5, we apply this discrete FUP for Cantor sets to establish a spectral gap for the $n$-dimensional open quantum baker's map, which serves as a discrete toy model for more general open quantum systems arising in physics and geometry. Such an application is by now standard; see, for example, \cite[Section 2]{jin2026anisotropic}.
\end{itemize}

\textbf{AI disclosure}. The torsion point counting argument and the induction method in Section~\ref{subsec:General peeling lemma} were inspired by our interactions with ChatGPT 5.6, an AI assitant developed by OpenAI. Moreover, the Hausdorff limit argument and the self-similarity trick in 
Section~\ref{subsect:Sufficiency of the No-Orthogonality condition} were also inspired by the same AI system. Additionally, AI was also used to check the correctness of our proofs and polish the writing. The authors take full responsibility for the mathematical content and the final text.
 
\vspace{1\baselineskip}
\noindent

\section{Preliminaries}\label{sec:Preliminary and basic fact}
In this section we collect some elementary or standard 
propositions, which may be used in the proof of the main theorem.

\subsection{Invariant subspaces and lattices}\label{sec:Some notation and basic fact in Linear algebra}
Recall from the Section~\ref{sec:introduction} that $$D=\operatorname{diag}(M_1,\ldots M_n),\qquad M_1\geq\cdots\geq M_n\geq2,$$
and $G_k:=\mathbb{Z}^n/D^k\mathbb{Z}^n$ where $k\geq 1$. We define 
\begin{equation}\label{eq:definiton of iotak}
\iota_k\colon G_k\longrightarrow\mathbb{T}^n\qquad \iota_k([x]):=D^{-k}x\pmod{\mathbb{Z}^n},
\end{equation}
this is a well-defined injective group homomorphism.
Let $m_1>\cdots m_s$ be the distinct values among $M_1,\ldots,M_n$, and $E_{\alpha}:=\ker (D-m_{\alpha}I)$ with $1\leq\alpha\leq s$.
Then 
$$
\mathbb{R}^n=\bigoplus_{\alpha=1}^s E_{\alpha},\qquad D|_{E_{\alpha}}=m_{\alpha} I_{E_{\alpha}}.
$$
We also set $$Z_{\alpha}:= E_{\alpha}\cap\mathbb{Z}^n,\qquad n_{\alpha}:= \dim E_{\alpha}$$ and denote by $\pi_{E_\alpha}:\mathbb{R}^n\to E_{\alpha}$ the projection associated with the above decomposition.
\begin{lemma}\label{lem:D-invariant hull}
For every linear subspace $U\subset\mathbb{R}^n$, the smallest $D$-invariant subspace containing $U$ is $\bigoplus_{\alpha=1}^s \pi_{E_\alpha}(U)$. 
Consequently, a linear subspace $W\subset\mathbb{R}^n$ is $D$-invariant if and only if $W=\bigoplus_{\alpha=1}^s W\cap E_{\alpha}$. 
\end{lemma}

\begin{proof}
For each $\alpha$, $\pi_{E_\alpha}$ is given by the following polynomial of $D$:
$$
=\prod_{\beta\neq\alpha}\frac{D-m_\beta I}{m_\alpha-m_\beta}.
$$

Let $H:=\bigoplus_{\alpha=1}^s\pi_{E_\alpha}(U)$. 
Since $\sum_{\alpha=1}^s\pi_{E_\alpha}=I$, every $u\in U$ can be written as $u=\sum_\alpha\pi_{E_\alpha}(u)$, hence $U\subset H$. 
Moreover, $\pi_{E_\alpha}(U)\subset E_\alpha$ and $D$ acts on $E_\alpha$ as multiplication by $m_\alpha$, so $H$ is $D$-invariant.

Now let $H'\subset\mathbb R^n$ be any $D$-invariant subspace containing $U$. 
Since each $\pi_{E_\alpha}$ is a polynomial in $D$, the space $H'$ is preserved by $\pi_{E_\alpha}$. 
Thus $\pi_{E_\alpha}(U)\subset H'$ for every $\alpha$, and consequently $H\subset H'$. Therefore $H$ is the smallest $D$-invariant subspace containing $U$.

Finally, suppose $W$ is $D$-invariant. 
Then $\pi_{E_\alpha}(W)\subset W$, and since $\pi_{E_\alpha}(W)\subset E_\alpha$, we have $\pi_{E_\alpha}(W)\subset W\cap E_\alpha$. 
Conversely, $\pi_{E_\alpha}$ is the identity on $E_\alpha$, so $W\cap E_\alpha\subset\pi_{E_\alpha}(W)$. 
Hence $\pi_{E_\alpha}(W)=W\cap E_\alpha$, and therefore
$
W=\bigoplus_{\alpha=1}^s(W\cap E_\alpha).
$
The converse is immediate, since $D$ acts as the scalar $m_\alpha$ on each $E_\alpha$.
\end{proof}

We next describe the finite discretizations of a $D$-invariant rational subspace $W$. 
Let $W\subset\mathbb R^n$ be a $D$-invariant rational subspace of dimension $d$, and $V:=W^\perp$. 
Write $$W=\bigoplus_{\alpha=1}^s W_\alpha,$$where $W_\alpha:=W\cap E_\alpha$ and $d_\alpha:=\dim W_\alpha$. We set $\Lambda_W,\Lambda_V,\mathbb{T}_W,\mathbb{T}_V$ as in Section~\ref{sec:introduction}, 
and write $\Lambda_{W,k}:=\iota_k^{-1}(\mathbb{T}_W)\subset G_k$, similarly we write $\Lambda_{V,k}:=\iota_k^{-1}(\mathbb{T}_V)$.

\begin{proposition}
\label{prop:equivariant-lattice-model}
There exist integer matrices
$
B:\mathbb Z^d \to \mathbb Z^n,
$
$
  L:\mathbb Z^n \to \mathbb Z^{n-d}
$
together with diagonal matrices
$
    \widetilde D
    :=
    \bigoplus_{\alpha=1}^s m_\alpha I_{d_\alpha},
$
$
    D'
    :=
    \bigoplus_{\alpha=1}^s
    m_\alpha I_{n_\alpha-d_\alpha},
$
such that the following diagram commutes and has split exact rows:
\begin{equation}\label{eq:exact-diagram}
\begin{CD}
0 @>>> \mathbb Z^d @>{B}>>
\mathbb Z^n @>{L}>>
\mathbb Z^{n-d} @>>> 0 \\
@. @V{\widetilde D}VV
@V{D}VV
@V{D'}VV @. \\
0 @>>> \mathbb Z^d @>{B}>>
\mathbb Z^n @>{L}>>
\mathbb Z^{n-d} @>>> 0 .
\end{CD}
\end{equation}
Moreover, if $B^T:\mathbb Z^n\to\mathbb Z^d$ denotes the transpose map, then
\[
    B(\mathbb Z^d)=\Lambda_W,
    \qquad \ker B^T=\Lambda_V\qquad
    DB=B\widetilde D,
    \qquad
    \ker L=\Lambda_W,
    \qquad
    LD=D'L.
\]

For every \(k\geq1\), the map $B$ and $L$ induce homomorphisms $\varphi_k:\mathbb{Z}^d/\widetilde D^k\mathbb{Z}^d\to G_k$ and $\ell_k:G_k\to\mathbb Z^{n-d}/(D')^k\mathbb Z^{n-d}$ given by $\varphi_k([y]):=[By]$ and
$\ell_k([x]):=[Lx]$. They fit into a split exact sequence
\begin{equation}\label{eq:finite exact sequence G_k}
    0
    \longrightarrow
    \mathbb Z^d/\widetilde D^k\mathbb Z^d
    \xrightarrow{\;\varphi_k\;}
    G_k
    \xrightarrow{\;\ell_k\;}
    \mathbb Z^{n-d}/(D')^k\mathbb Z^{n-d}
    \longrightarrow0, 
\end{equation}
The image of $\varphi_k$ is precisely $\Lambda_{W,k}$. Hence $\Lambda_{W,k}\simeq\mathbb Z^d/\widetilde D^k\mathbb Z^d\simeq \prod_{\alpha=1}^s(\mathbb Z/m_\alpha^k\mathbb Z)^{d_\alpha}$.
In particular,
$|\Lambda_{W,k}|=\prod_{\alpha=1}^s m_\alpha^{kd_\alpha}$.
\end{proposition}

\begin{proof}
For each $\alpha$, set $\Gamma_\alpha:=W_\alpha\cap Z_\alpha$. Since $W_\alpha$ is rational, $\Gamma_\alpha$ has rank $d_\alpha$ and is saturated in $Z_\alpha$. Indeed, if $rz\in\Gamma_\alpha$ for some $z\in Z_\alpha$ and $r\geq1$, then $z=r^{-1}(rz)\in W_\alpha$, hence $z\in\Gamma_\alpha$. Therefore $Z_\alpha/\Gamma_\alpha$ is free abelian of rank $n_\alpha-d_\alpha$.

Choose a split exact sequence
\[
    0\longrightarrow\mathbb Z^{d_\alpha}
    \xrightarrow{B_\alpha}
    Z_\alpha
    \xrightarrow{L_\alpha}
    \mathbb Z^{n_\alpha-d_\alpha}
    \longrightarrow0
\]
whose image under \(B_\alpha\) is \(\Gamma_{\alpha}\).
Since \(D\) acts on \(E_\alpha\) by multiplying
\(m_\alpha\), this sequence is automatically equivariant with
respect to \(D|_{E_{\alpha}}\). Taking direct sums
over \(\alpha\) gives the diagram above. In particular, the rows in \eqref{eq:exact-diagram} are exact, spilt and
$B(\mathbb Z^d)=\Lambda_W$, $\ker L=\Lambda_W$. Since
$B(\mathbb R^d)=W$, we also have
$\ker B^T=\mathbb Z^n\cap W^\perp=\Lambda_V$.

We next pass to the finite quotients. Write $P:\mathbb{Z}^n\to\mathbb{Z}^d$, $K:\mathbb{Z}^{n-d}\to\mathbb{Z}^n$ satisfying $PB=I_{\mathbb{Z}^d}$ and $LK=I_{\mathbb{Z}^{n-d}}$ because the sequence splits, we can also require that $PD=\tilde{D}P$ and $KD'=DK$. The relations
$DB=B\widetilde D$ and $LD=D'L$ show that $\varphi_k$ and $\ell_k$ are well defined. If $\varphi_k([y])=0$, then $By=D^kx$ for some $x\in\mathbb Z^n$, and hence
$y=PBy=PD^kx=\widetilde D^kPx$; thus $\varphi_k$ is injective.

Moreover, since $W$ is $D$-invariant,
$$
[x]\in\Lambda_{W,k}
\Longleftrightarrow
D^{-k}x\in W+\mathbb Z^n
\Longleftrightarrow
x\in\Lambda_W+D^k\mathbb Z^n.
$$
Hence $\operatorname{im}\varphi_k=\Lambda_{W,k}$.

Finally, define $\sigma_k:\mathbb Z^{n-d}/(D')^k\mathbb Z^{n-d}\to G_k$ by
$\sigma_k([z])=[Kz]$. Since $K(D')^k=D^kK$, this is well defined, and
$\ell_k\circ\sigma_k=I$, so $\ell_k$ is surjective. If $\ell_k([x])=0$, write
$Lx=(D')^kz$. Then
$L(x-D^kKz)=0$, so $x-D^kKz\in\Lambda_W=B(\mathbb Z^d)$, and therefore
$[x]\in\operatorname{im}\varphi_k$. This shows that \eqref{eq:finite exact sequence G_k} is split exact.
\end{proof}

Due to the ‌anisotropy that each $M_j$ may be different, we need to 
introduce the following anisotropic size adapted to our setting. This definition is a 
natural higher-dimensional generalization of that $\alpha$-distance in 
\cite[Definition 2.1]{jin2026anisotropic}.

\begin{definition}\label{def:qball and n tuple}
Let $d\geq 1$ and $\mathbf{N}=(N_1,\ldots,N_d)\in\mathbb{R}^d$ be a $d$-tuple of integers satisfying $N_1\geq N_2\geq\cdots\geq N_d\geq 2$.
We 
define the associated \textit{anisotropic weight vector }$q=(q_1,q_2\cdots q_d)\in [1,\infty)^d$
by 
\[
    q_j:=\frac{\log N_j}{\log N_d},
\]
and set 
\(
Q(q):=\sum_{j=1}^d q_j.
\)
For $x=(x_1,\ldots,x_d)\in\mathbb{R}^d$, define its 
\textit{anisotropic $q$-size} by
\[
\lvert x \rvert_q:=\max_{1\leq j\leq d}|x_j|^{1/q_j},
\]
It satisfies the triangle inequality $|x+y|_q\leq |x|_q+|y|_q$ since $(a+b)^{\alpha}\leq a^\alpha+b^\alpha$ for all $a,b>0$ and $\alpha\in (0,1)$.
For $R\geq 0$, define the \textit{$q$-ball of radius $R$} in $\mathbb{Z}^d$ by 
\[
    B_q(R)=\left\{x\in \mathbb{Z}^d:
    |x|_q\leq R\right\}
\]
We use the same notation for its image in $\mathbb{Z}_{\mathbf{N}}:=\mathbb{Z}_{N_1}\times\cdots\mathbb{Z}_{N_d}$.
\end{definition}

\begin{remark}\label{rmk:Role of q size}
    This $q$-size in $G_k$ is related to the natural distance in $\mathbb{T}^n$ as $k\to +\infty$ via the map $\iota_k$. More concretely, 
    let $q$ be the weight vector associated with the $n$-tuple $(M_1,M_2\dots M_n)$, suppose we have found $u_k\in G_k=\mathbb{Z}^n/D^k\mathbb{Z}^n$ for each $k$, 
    then we have, as $k\to +\infty$
    \[
        u_k\in B_q(R_k) \text{ with } R_k=o(M_n^k)
        \Longleftrightarrow d_{\mathbb{T}^n}(\iota_k(u_k),0)=o(1).
    \]
\end{remark}

% The following lemma is an elementary fact in 
% Linear algebra, which will be used in Section 5.1.
% \begin{lemma}
%     Let $W\subset \mathbb{R}^n$ be a $d$-dimensional $D$-invariant rational subspace and $V\subset \mathbb{R}^n$ be its orthogonal complement. Let $B$ be as in Proposition \ref{prop:Characterization of LambdaWk}. 
%     Let $q\in (0,1]^n$ and 
% be associated with the $n$-tuples $(M_1,M_2\cdots M_n)$, 
% and $\tilde{q}\in [0,1]^d$ be associated with the
% $d$-tuples $(\underbrace{m_1, \dots, m_1}_{d_1 \text{ times}}, \underbrace{m_2, \dots, m_2}_{d_2 \text{ times}}, \dots, \underbrace{m_s, \dots, m_s}_{d_s \text{ times}})$, in the sense of Definition \ref{def:qball and n tuple}.
% \end{lemma}

\subsection{Taking limit for subsets of torus}\label{sec:Taking limit for subsets of torus}

In the proof of Theorem~\ref{thm:main theorem}, we will sometimes take limits for a sequence of closed subsets of torus. In this subsection we collect the definition of this limit and 
some standard results.

We recall for two nonempty compact subsets $U,V$ of a metric space 
with distance $d$, the \textit{Hausdorff distance $d_{\operatorname{H}}(U,V)$} is defined by 
\[
    \begin{aligned}
    d_{\text{H}}(U,V)&=\inf \{\varepsilon>0:d(U,y)<\varepsilon,\;d(V,x)<\varepsilon\quad \forall x\in U,\,y\in V\},
    \end{aligned}
\] where $d(x,A):=\inf_{a\in A}d(x,a)$.
We use the term \textit{Hausdorff topology} for the topology induced by the Hausdorff distance.

The following well-known Blaschke Selection Theorem states that the collection of nonempty closed subsets of a compact metric space is compact in the Hausdorff topology; see, for example, \cite[Theorem 7.3.8]{Buragometricgeometry}.
\begin{proposition}
    \label{prop:Blaschke Selection Theorem}
    Let $U_k\subset \mathbb{T}^n$ be a sequence of nonempty closed subsets. 
    Then there exists a subsequence $U_{k_j}$ converging to a 
    closed subset $U\subset \mathbb{T}^n$ in Hausdorff distance. Moreover, 
    if each $U_k$ is a subtorus, then the limit $U$ is also a subtorus.
\end{proposition}

\begin{proof}
    The first assertion follows from the standard Blaschke Selection Theorem.

    For second assertion, it suffices to prove $U$ is  a closed connected subgroup. Suppose that each $U_k$ is a subtorus and that $U_k\to U$ in Hausdorff distance. Since $0\in U_k$ for every $k$, we know $0\in U$. 
    For any $x,y\in U$, choose $x_k,y_k\in U_k$ with $x_k\to x$ and $y_k\to y$. Then $x_k-y_k\in U_k$ for all $k$, so Hausdorff convergence gives $x-y\in U$. Thus $U$ is a closed subgroup of $\mathbb{T}^n$.

    Suppose on the contrary that $U$ is disconnected, we could write $U=U'\sqcup U''$ for
    nonempty disjoint compact sets $U',U''$. Let
    $\delta:=d(U',U'')>0$.
    For sufficiently large $k$, Hausdorff convergence implies that
    $U_k$ is contained in the union of the disjoint
    $\delta/3$-neighborhoods of $U'$ and $U''$ and intersects both.
    This contradicts the connectedness of $U_k$.
    Hence $U$ is a closed connected subgroup of $\mathbb T^n$,
    and therefore a subtorus.
    % Let $U_k$ be a subtorus, and $U_k\to U$ in Hausdorff 
    % topology for some closed set $U\subset \mathbb{T}^n$. It's easy to see that the unit of $\mathbb{T}^n$ is in the final limit $U$. And for any $x,y\in U$, we can find $x_k,y_k\in U_k$ such that $x_k\to x$ and $y_k\to y$ as $k\to +\infty$, 
    % thus $x_k-y_k\in U_k$ implies that $x-y\in U$. This proves that $U$ is a subgroup of $\mathbb{T}^n$. And if $U$ can be decomposed as 
    % the disjoint union of two non-empty closed subsets $U',U''$ of $U$, then since the $\varepsilon$-neighborhood of $U'$ has empty intersection with the $\varepsilon$-neighborhood of $U''$, this must be contradictory to the fact that $U$ is the 
    % Hausdorff limit of a sequence of connected closed 
    % sets. Thus we know $U$ is a connected subgroup, 
    % hence a subtorus.
\end{proof}

\begin{example}\label{exa:D invariant lattice converges to subtorus}
    Let $V\subset\mathbb R^n$ be a $D$-invariant rational subspace.
    Then $\iota_k(\Lambda_{V,k})$ converges to $\mathbb T_V$ in the
    Hausdorff topology as $k\to\infty$.

    Indeed, under the identification
    $\mathbb T_V\simeq V/\Lambda_V$, we have
    $\iota_k(\Lambda_{V,k})=D^{-k}\Lambda_V/\Lambda_V$.
    Choose a fundamental domain $\mathcal F$ for
    $\Lambda_V$ in $V$. For every $v\in V$, there exists
    $\lambda_k\in\Lambda_V$ such that $D^kv-\lambda_k\in\mathcal F$.
    Thus $v-D^{-k}\lambda_k\in D^{-k}\mathcal F$.
    Since $\sup_{z\in\mathcal F}\|D^{-k}z\|\to0$ uniformly, these finite
    subgroups become uniformly dense in $\mathbb T_V$, as claimed.
\end{example}

The following proposition has an interpretation in 
\textit{equidistribution theory}. Its proof is postponed to Appendix~\ref{subsec:proof of 2.6}. 
\begin{proposition}\label{prop:DkV will tends to Dinvariant W in limit}
    Let $V\subset \mathbb{R}^n$ be a rational subspace. 
    Then $D^k\mathbb{T}_V$ converges, as $k\to\infty$, to the minimal $D$-invariant subtorus $\mathbb{T}_W$ containing $\mathbb{T}_V$ in the Hausdorff topology. Here $W=\bigoplus_{\alpha=1}^s\pi_{E_\alpha}(V)$ is the minimal $D$-invariant subspace containing $V$.
\end{proposition}

As an application of the above proposition, we obtain 
the following lemma, which allows us 
to replace a subtorus by the minimal $D$-invariant one containing it in Section \ref{subsect:Sufficiency of the No-Orthogonality condition}.
\begin{lemma}\label{lem:replace V by its Dinvariant W}
    Suppose a $D$-invariant closed subset $U\subset \mathbb{T}^n$ 
    contains an affine translate of a subtorus $\mathbb{T}_V$. 
    If $\mathbb T_W$ is the minimal $D$-invariant subtorus containing
    $\mathbb T_V$, then some affine translate of $\mathbb T_W$
    is contained in $U$.
\end{lemma}

\begin{proof}
    Suppose that $\mathbf{p}+\mathbb{T}_V\subset U$ for some $\mathbf{p}\in\mathbb{T}^n$.
    Since $U$ is $D$-invariant, we know 
    \[     D^k\mathbf{p}+D^k\mathbb{T}_V\subset U,\quad k\geq 1
    \]
    By compactness, choose a subsequence $k_j\to\infty$ such that $D^{k_j}\mathbf{p}\to\mathbf{p}_0\in\mathbb{T}^n$. Then Proposition~\ref{prop:DkV will tends to Dinvariant W in limit} implies that
    $D^{k_j}\mathbf p+D^{k_j}\mathbb T_V$ converges to
    $\mathbf p_0+\mathbb T_W$ in Hausdorff distance.
    Since $U$ is closed, $\mathbf p_0+\mathbb T_W\subset U$.
    \end{proof}

As a corollary of this lemma, we know the 
\textit{No-Orthogonality} condition in Theorem~\ref{thm:main theorem} is equivalent to the following \textit{No \textbf{$D$-invariant} Orthogonality condition}: 
for every $D$-invariant rational subspace $V\subset\mathbb{R}^n$ with $W=V^{\perp}$, if some affine $\mathbb T_V$-coset is contained
in $\mathbf Y$, then no affine $\mathbb T_W$-coset is contained
in $\mathbf X$.

Indeed, suppose that \textit{No-Orthogonality} fails, so that
$\mathbf p+\mathbb T_V\subset\mathbf Y$ and
$\mathbf q+\mathbb T_{V^\perp}\subset\mathbf X$
for some rational subspace $V\subset\mathbb{R}^n$ and
$\mathbf p,\mathbf q\in\mathbb T^n$.
Let $V'$ be the smallest $D$-invariant subspace containing $V$.
Since $\mathbf Y$ is closed and $D(\mathbf Y)\subset\mathbf Y$,
Lemma~\ref{lem:replace V by its Dinvariant W} gives
$\mathbf p'+\mathbb T_{V'}\subset\mathbf Y$ for some $\mathbf p'$.
Moreover, $(V')^\perp\subset V^\perp$, so
$\mathbf q+\mathbb T_{(V')^\perp}\subset\mathbf X$.
Since $D$ is symmetric, $(V')^\perp$ is also $D$-invariant.
Thus the restricted condition fails as well.
The converse is immediate.
% In the proof of 
% This lemma shows that 

% \begin{proof}
%     Recall in subsection we can find 
% \end{proof}

% \begin{lemma}
%     Let $W\subset \mathbb{R}^n$ be a $D$-invariant 
%     rational subspace, and $\mathbf{X}\subset \mathbb{T}^n$
%     be closed. Suppose that any affine $\mathbb{T}_W$ is not contained in the set $\mathbf{X}$, 
%     then there exists a uniform constant $c>0$, such that 
%     for any $\mathbf{p}\in \mathbf{X}$, there exists an interval $I=I(\mathbf{p})\subset \mathbb{T}_{W}$ 
%     with $I\cap \mathbf{X}=\emptyset$ and $|I|\geq c$.
% \end{lemma}

% \begin{proof}
    
% \end{proof}

\subsection{Fourier transform on finite abelian group}\label{subsect:Fourier transform on the subgroup}
We briefly recall the Fourier transform on finite Abelian groups and fix the conventions used below; we refer to \cite[Chapter 7]{stein2003fourier} 
and \cite{Terras1999} for background.

For a finite abelian group $G$, let $\widehat{G}:=\operatorname{Hom}(G,\mathbb{S}^1)$ be its dual group, it is also a finite abelian group. For a function $f:G\to\mathbb{C}$, the \textit{Fourier transform on $G$} can be defined via 
$$
\mathcal F_Gf(\xi):=\frac{1}{|G|^{1/2}}\sum_{x\in G}\overline{\xi(x)}f(x),
\qquad \xi\in\widehat G.
$$ With this definition, \textit{Fourier inversion} is given by 
$$
f(x)=\frac{1}{|G|^{1/2}}\sum_{\xi\in\widehat G}\mathcal F_Gf(\xi)\xi(x).
$$

For $G=\mathbb{Z}_{\mathbf{N}}$, we identify $\widehat{G}$ with $G$ through the pairing $
    \xi(x):=\exp\left(2\pi i\sum_{j=1}^n\frac{x_j\xi_j}{N_j}\right)
$ for every $x,\xi\in G$. We also use the notation $\langle \!\langle \xi,x\rangle\!\rangle$ to denote $\xi(x)$. In this case, the Fourier transform on $\mathbb{Z}_{\mathbf{N}}$ can be explicitly written as
    $$
        \hat{g}(x) = \frac{1}{|G|^{1/2}} \sum_{y\in G} \exp\left(-2\pi i\sum_{j=1}^n \frac{x_jy_j}{N_j}\right) g(y), \quad x \in G.
    $$

Under this identification, multiplication of characters corresponds to addition in the frequency variable. We will use multiplicative notation for elements of an abstract dual group $\widehat G$, and additive notation after identifying $\widehat G$ with $G$.

We first record how Fourier support behaves under restriction to a translation of a subgroup.

\begin{lemma}\label{lem:Fourir support Relation via embedding}
Let $\varphi:H\to G$ be an injective homomorphism of finite abelian groups, and let
$\widehat\varphi:\widehat G\to\widehat H$ be its dual map,
$\widehat\varphi(\xi)=\xi\circ\varphi$.
For $g:G\to\mathbb C$ and $c\in G$, define
$\widetilde g:H\to\mathbb C$ by
$\widetilde g(y):=g(\varphi(y)+c)$.
Then
$$
\operatorname{supp}\widehat{\widetilde g}
\subset
\widehat\varphi(\operatorname{supp}\widehat g).
$$
\end{lemma}
\begin{proof}
By the Fourier inversion formula, we have
\[
    \begin{aligned}
    \tilde{g}(y)=g(\varphi(y)+c) &= \frac{1}{|G|^{1/2}} \sum_{\xi \in \hat{G}} \hat{g}(\xi) \xi(\varphi(y)+c)\\
    &= \frac{1}{|G|^{1/2}}\sum_{\xi \in \hat{G}} \hat{g}(\xi) \, \hat{\varphi}(\xi)(y)\,\xi(c)\\
    &=\frac{1}{|G|^{1/2}}\sum_{\eta\in \hat{H}} \eta(y)\sum_{\xi\in \hat{\varphi}^{-1}(\eta)}\xi(c)\hat{g}(\xi).
    \end{aligned}
\]
Since characters $\{\eta:\eta\in\widehat{H}\}$ are linear independent, comparing with the Fourier inversion formula on $\tilde{g}$, we obtain:
\begin{equation}\label{eq:Auxilary formula in lem:Fourir support Relation via embedding}
    \hat{\tilde{g}}(\eta) = \sqrt{\frac{|H|}{|G|}}\sum_{\substack{\xi \in \hat{G} \\ \hat{\varphi}(\xi) = \eta}} \xi(c)\hat{g}(\xi).
\end{equation}
This completes the proof.
\end{proof}

We now specialize to a subgroup $H\leq G$. Let 
$
    H^\perp:=\{\xi\in \hat{G}:\xi(x)=1 \quad \forall x\in H \},
$ be the \textit{annihilator} of $H$. The restriction map $\rho:\widehat{G}\to\widehat{H}$, $\rho(\xi)=\xi|_H$ is surjective with kernel $H^{\perp}$, hence $\widehat{G}/H^{\perp}\simeq \widehat{H}$.

The following lemma implies the Fourier support of a function support on a $H$-coset of $G$ is translating invariant along $H^\perp$, which is the essential idea for our paper and also \cite{Cohendiscrete}, \cite{jin2026anisotropic}.
\begin{lemma}\label{lem:coset-fourier-transform}
    Let $g:G\to \mathbb{C}$ supported on the set $H+c$ for some $c\in G$. Then the Fourier transform of $g$ 
    satsifies    \begin{equation}\label{eq:Translation invariance}
        \hat{g}(\xi\eta)=\overline{\eta(c)}\hat{g}(\xi),\quad \xi\in \hat{G},\eta\in H^{\perp}.
    \end{equation}
    Morever, let $\tilde{g}:H\to \mathbb{C}$ defined by $\tilde{g}(x)=g(x+c)$, and denotes $\mathcal{F}_H \tilde{g}$ the Fourier transform of $\tilde{g}$ with respect to the group $H$. 
    Then the relation between the support of these two Fourier transforms is 
\begin{equation}\label{eq:Relation of the transform on G and the transform on subgroup H}
\begin{aligned}
\operatorname{supp}\mathcal F_H\widetilde g
&=
\bigl\{
[\xi]\in\widehat G/H^\perp:
\xi\in\operatorname{supp}\widehat g
\bigr\},\\
\operatorname{supp}\widehat g
&=
\bigcup_{[\xi]\in
\operatorname{supp}\mathcal F_H\widetilde g}
\xi H^{\perp}.
\end{aligned}
\end{equation}
\end{lemma}

\begin{proof}
    For $\xi\in \hat{G}$ and $\eta\in H^\perp$, we have 
    \[
        \begin{aligned}
        \hat{g}(\xi\eta)=\frac{1}{|G|^{1/2}}\sum_{x\in H+c} \overline{(\xi\eta)(x)}g(x)&=
        \frac{1}{|G|^{1/2}}\sum_{y\in H} \overline{\xi(y+c)\eta(y+c)}g(y+c)\\
        &=\overline{\eta(c)}\bigl(\frac{1}{|G|^{1/2}}\sum_{y\in H} \overline{\xi(y+c)}g(y+c)\bigr)\\
        &=\overline{\eta(c)}\hat{g}(\xi),
        \end{aligned}
    \]
    Moreover, since $\tilde{g}(y)=g(c+y)$ for all $y\in H$. Then $$
    \hat{g}(\xi)=\frac{1}{|G|^{1/2}}\sum_{y\in H}\overline{\xi(c+y)}g(c+y)=\frac{\overline{\xi(c)}}{|G|^{1/2}}\sum_{y\in H}\overline{\xi(y)}\tilde{g}(y).
    $$ And $\mathcal{F}_H\tilde{g}(\rho(\xi))=\frac{1}{|H|^{1/2}}\sum_{y\in H}\overline{\rho(\xi)(y)}\widetilde{g}(\rho(\xi))$.
    So \begin{equation}\label{eq:Fourier trans of H and G}
    \hat{g}(\xi)=\sqrt{\frac{|H|}{|G|}}\overline{\xi(c)}\mathcal{F}_H\tilde{g}(\rho(\xi)), 
    \end{equation}which implies $\operatorname{supp}\hat{g}=\rho^{-1}(\operatorname{supp}\mathcal{F}_H\widetilde{g})$, this concludes \eqref{eq:Relation of the transform on G and the transform on subgroup H} since $\ker\rho=H^{\perp}$ and $\widehat{H}\simeq \widehat{G}/H^{\perp}$.
\end{proof}
Next we state a lemma that records two facts used in the proof of Lemma~\ref{lem:relative-multiplier}. In that proof we need to describe the dual map $\hat{\varphi}_k$ explicitly.

\begin{lemma}
\label{lem:finite-annihilator}
Let \(W\subset\mathbb R^n\) be a \(D\)-invariant rational
subspace of dimension $d$, and set \(V:=W^{\perp}\). 
For $k\geq 1$, identify $G_k=\mathbb{Z}^n/D^k\mathbb{Z}^n$ with its dual $\widehat{G_k}$ by the pairing 
$$
\langle [x],[z] \rangle_{G_k}:=\exp\bigl(2\pi i\langle x,D^{-k}z\rangle \bigr),\qquad [x],[z]\in G_k
$$ and similarly identify $\mathbb{Z}^d/\widetilde{D}^k\mathbb{Z}^d$ with its dual.

Then
\(
    (\Lambda_{W,k})^\perp=\Lambda_{V,k},
\) and consequently,
\(
    \widehat{\Lambda_{W,k}}
    \simeq
    G_k/\Lambda_{V,k}.
\)
Under this indentification, the dual map of $\varphi_k$ in Proposition~\ref{prop:equivariant-lattice-model} is an isomorphism $\hat{\varphi}_k:
    G_k/\Lambda_{V,k}
    \xrightarrow{\sim}
    \mathbb Z^d/\widetilde D^k\mathbb Z^d,$
and is explicitly written as
\begin{equation}\label{eq:dual-coordinate-map}
    \hat{\varphi}_k
    \bigl([x]+\Lambda_{V,k}\bigr)
    =
    B^Tx+\widetilde D^k\mathbb Z^d,\quad x\in \mathbb{Z}^n,\,[x]\in G_k.
\end{equation}
  where $\tilde{D}$ and $B$ are given as in Proposition~\ref{prop:equivariant-lattice-model}.
\end{lemma}
\begin{proof}
Since $W$ is rational, its orthogonal complement $V=W^{\perp}$ is also rational. Moreover, $V$ is $D$-invariant since $D$ is diagonal and $W$ is $D$-invariant.
We first prove the annihilator identity, Let $[w]\in\Lambda_{W,k}$ and $[v]\in \Lambda_{V,k}$, by Proposition~ \ref{prop:equivariant-lattice-model},
we may choose representatives $w\in\Lambda_W$ and $v\in\Lambda_V$, they satisfy $D^{-k}w\in W$, $D^{-k}v\in V$ and $\langle x,D^{-k}z\rangle=0$. 
Hence
$\langle[w],[v]\rangle_{G_k}=1$, which proves
$\Lambda_{V,k}\subset(\Lambda_{W,k})^\perp$.
 
By Proposition~\ref{prop:equivariant-lattice-model}, applied to
\(W\) and \(V\), we know$    |\Lambda_{W,k}|\,
    |\Lambda_{V,k}|
    =
    |G_k|$.
Since a subgroup and its annihilator have orders whose product
is \(|G_k|\), the preceding inclusion is an equality.

It remains to compute the dual map. For any
\(
    x\in\mathbb Z^n,\
    y\in\mathbb Z^d,
\)
by definition of dual maps, we know 
\[
\begin{aligned}
\left\langle\!\left\langle 
    \varphi^*_k([x]+\Lambda_{V,k}),
    y+\widetilde D^k\mathbb Z^d
\right\rangle \!\right\rangle
&=
\left\langle\!\left\langle
    [x]+\Lambda_{V,k},
    \varphi_k(y+\widetilde D^k\mathbb Z^d)
\right\rangle\!\right\rangle
\\
&=
\left\langle\!\left\langle
    [x]+\Lambda_{V,k},
   By+D^k\mathbb{Z}^n
\right\rangle\!\right\rangle\\
&=
\exp\left(2\pi i\,\langle x, D^{-k}By\rangle\right)
\\
&=
\exp\left(
    2\pi i\,\langle B^Tx,\tilde{D}^{-k}y\rangle
\right),
\end{aligned}
\]
The last equality comes from $DB=B\widetilde{D}$ by Proposition~\ref{prop:equivariant-lattice-model},
this is exactly the character represented by $B^Tx+\widetilde D^k\mathbb Z^d.$
\end{proof}

The simplest and actually the most important example in this paper is the indicator function of a coset.
\begin{example}\label{exp:Indicator function of coset}
Let $V\subset\mathbb R^n$ be a $D$-invariant rational subspace and
set $W:=V^\perp$. Let $H:=\Lambda_{V,k}\subset G_k$, and for
$a\in G_k$ consider the indicator function
$f:=\mathds{1}_{a+H}$.

For $\xi\in\widehat G_k\simeq G_k$, we have
$$
\widehat f(\xi)=\frac{1}{|G_k|^{1/2}}\sum_{x\in G_k}\overline{\xi(x)}f(x)
=
\frac{\overline{\xi(a)}}{|G_k|^{1/2}}
\sum_{h\in H}\overline{\xi(h)}.
$$
By orthogonality of characters on finite group, the sum equals $|H|$ if
$\xi\in H^\perp$ and vanishes otherwise, hence
$\operatorname{supp}\widehat f=H^\perp$.
By Lemma~\ref{lem:finite-annihilator},
$
\operatorname{supp}\widehat f=\Lambda_{W,k}.
$
\end{example}

\section{Peeling lemma}\label{sec:Peeling lemma}
\subsection{Weighted polynomial spaces and anisotropic degree}\label{subsec: Weighted polynomial spaces and anisotropic degree}
In this section, we fix the notations used in Section~\ref{sec:Peeling lemma}. Fix an algebraic closure $\overline{\mathbb{Q}}\subset\mathbb{C}$.  Recall in Definition~\ref{def:qball and n tuple}, the integers $M_1\geq M_2\cdots \geq M_n\geq 2$ determine the weights
$$
  q_r:=\frac{\log M_r}{\log M_n}\quad(1\leq r\leq n),
  \qquad Q:=\sum_{r=1}^n q_r.
$$
Then $q_r\geq1$ for every $r$, and $\prod_{r=1}^nM_r=M_n^Q$. For the polynomial arguments below, we allow any fixed $q=(q_1,\ldots,q_n)\in[1,\infty)^n$ and $Q=\sum_{r=1}^nq_r$.
For any $u\in\Z^n$, write
$$
  |u|_q:=\max_{1\leq r\leq n}|u_r|^{1/q_r}.
$$
For any real number $R>0$, define
$$
  \Lambda_R:=\prod_{r=1}^n\{0,1,\ldots,\lfloor R^{q_r}\rfloor\},
  \qquad
  \cP_R:=\Span_{\Qbar}\{z^\alpha:\alpha\in\Lambda_R\}.
$$
where  $z^\alpha=\prod_rz_r^{\alpha_r}$.  The monomials form a basis of $\mathcal P_R$, and hence
$$
R^Q\le\dim_{\overline{\mathbb Q}}\mathcal P_R
=\prod_{r=1}^n\bigl(\lfloor R^{q_r}\rfloor+1\bigr)
\le2^nR^Q\qquad(R\ge1).
$$
For a nonzero Laurent polynomial $P(z)=\sum_{\alpha\in\mathbb Z^n}c_\alpha z^\alpha \in \overline{\mathbb Q} [z_1^{\pm1},\ldots,z_n^{\pm1}] $, define its support to be the finite set
$ \operatorname{supp}P := \{\alpha\in\mathbb Z^n:c_\alpha\neq0\}. 
$
For \(1\leq r\leq n\), define the width of \(P\) in the \(r\)-th coordinate by
\[
  \operatorname{wd}_r(P):=
  \max_{\alpha,\gamma\in\supp P}|\alpha_r-\gamma_r|
\]
and define its anisotropic degree by
$$
\deg_qP:=\max_{1\leq r\leq n}\operatorname{wd}_r(P)^{1/q_r}.
$$
This quantity is unchanged when \(P\) is multiplied by a Laurent monomial. Here we list some basic facts about anisotropic degree of a polynomial $P$.

\begin{lemma}\label{lem:anisotropic-degree-properties} 
Let \(P,P_1,P_2\) be nonzero Laurent polynomials. 
\begin{enumerate} 
\item If \(\deg_qP\leq R\), then there exists \(\beta\in\mathbb Z^n\) such that \[ z^\beta P\in\mathcal P_R. \] 
\item For every \(1\leq r\leq n\), \begin{equation}\label{eq:width-product} \operatorname{wd}_r(P_1P_2) = \operatorname{wd}_r(P_1) + \operatorname{wd}_r(P_2). 
\end{equation} Consequently, \begin{equation}\label{eq:subadddegree} \deg_q(P_1P_2) \leq \deg_qP_1+\deg_qP_2. \end{equation} 
\item If \(F\) is a nonzero Laurent factor of \(P\), then \[ \deg_qF\leq\deg_qP. \] \end{enumerate} 
\end{lemma} 
\begin{proof} 
For (1), set 
$
\beta_r := -\min_{\alpha\in\operatorname{supp}P}\alpha_r 
$
for each $1\leq r\leq n$. The \(r\)-th coordinates of the elements in \(\operatorname{supp}(z^\beta P)\) then lie between \(0\) and \(\operatorname{wd}_r(P)\). If \(\deg_qP\leq R\), thus $z^{\beta}P\in\mathcal{P}_R$ since 
\[ 
\operatorname{wd}_r(P)\leq\lfloor R^{q_r}\rfloor. 
\]
To prove (2), fix \(r\) and regard the Laurent polynomials as elements of 
\[ 
A_r[z_r^{\pm1}], \qquad A_r := \overline{\mathbb Q} [z_1^{\pm1},\ldots,\widehat{z_r^{\pm1}},\ldots,z_n^{\pm1}]. 
\]
Since \(A_r\) is an integral domain, both the largest and the smallest powers of \(z_r\) add under multiplication, this gives \eqref{eq:width-product}. Since for any \(q_r\geq1\), 
\[ 
(a+b)^{1/q_r} \leq a^{1/q_r}+b^{1/q_r} \qquad (a,b\geq0). 
\] 
Taking the maximum over \(r\) proves \eqref{eq:subadddegree}. Finally, if \(P=FG\), then \eqref{eq:width-product} gives 
\[ 
\operatorname{wd}_r(F) \leq \operatorname{wd}_r(P) 
\] for every \(r\). 
Therefore \(\deg_qF\leq\deg_qP\). 
\end{proof}
Finally, we record a fact which is easy to prove but useful. For any nonzero Laurent polynomial $P$, $\deg_qP=0$ is equivalent to $P=cz^{\alpha}$ for some $c\neq 0,\alpha\in\mathbb{Z}^n$.
\subsection{Torsion point counting}
\label{subsec: Torsion point counting}
Throughout this section, algebraic varieties are considered over \(\mathbb C\). We write 
\( 
\mathbb G_m^n=(\mathbb C^\times)^n 
\)
and let \(\mu_\infty\subset\mathbb C^\times\) denote the group of all roots of unity. A \emph{torsion coset} in \(\mathbb G_m^n\) is a translate
\[ 
L=\omega H, 
\]
where \(H\leq\mathbb G_m^n\) is a connected algebraic subtorus and \(\omega\in\mu_\infty^n\).

Let \(\Delta\subset\mathbb R^n\) be a full-dimensional integral
polytope, and set
\[
    A_\Delta:=\Delta\cap\mathbb Z^n,
    \qquad
    \mathcal L_\Delta
    :=
    \operatorname{span}_{\mathbb C}
    \{z^\alpha:\alpha\in A_\Delta\}, \quad
    N_{\Delta}:=|A_{\Delta}|-1.
\]
Consider the monomial map
\[
    \psi_\Delta:
    \mathbb G_m^n
    \longrightarrow
    \mathbb P^{N_{\Delta}},
    \qquad
    z\longmapsto[z^\alpha]_{\alpha\in A_\Delta}.
\]

For a reduced, pure \(d\)-dimensional closed subvariety \(W\subset\mathbb G_m^n\), put 
\[ 
Y_\Delta(W) := \overline{\psi_\Delta(W)}_{\mathrm{red}} \subset\mathbb P^{N_\Delta}. 
\] Following Martínez \cite[\S~5]{Mar19}, we define the \(\Delta\)-degree of \(W\) by \begin{equation}\label{eq:toric-degree} \deg_\Delta W := \deg Y_\Delta(W), \end{equation}
where the right-hand side is the ordinary projective degree. Martínez also observes that this degree is computed by general Laurent sections supported in \(\Delta\). We record the precise scheme-theoretic form needed below.

\begin{lemma}
\label{lem:generic-delta-sections}
Assume that
\(
0,e_1,\ldots,e_n\in\Delta.
\)
There exists a nonempty Zariski-open subset
\( 
\Omega_\Delta(W)
\subset
\mathbb P(\mathcal L_\Delta)^d
\)
such that, for every
\[([F_1],\ldots,[F_d])\in\Omega_\Delta(W),\]
the scheme
$
    W\cap Z(F_1,...,F_d)
$
is zero-dimensional and 
\begin{equation}
\label{eq:delta-degree-intersection} 
\operatorname{length} \bigl( W\cap Z(F_1,...,F_d)\bigr) = \deg_\Delta W. 
\end{equation} 
\end{lemma}

\begin{proof} 
If $d=0$, then $W$ is finite and reduced. Since the monomials $1,z_1,\ldots,z_n$ separate points of $\mathbb{G}_m^n$, the map $\psi_{\Delta}$ is injective on $W$. Thus both sides of \eqref{eq:delta-degree-intersection} equal to the number of points of $W$. So we assume $d\geq 1$ next.

Since \(0,e_1,\ldots,e_n\in A_\Delta\), the map \(\psi_\Delta\) is a locally closed embedding. 
Indeed, on 
\[ 
U_\Delta := \{X_0X_{e_1}\cdots X_{e_n}\neq0\} \subset\mathbb P^{N_\Delta}, 
\]
its image is defined by the equation
\[ 
\frac{X_\alpha}{X_0} = \prod_{r=1}^n \left(\frac{X_{e_r}}{X_0}\right)^{\alpha_r}, \qquad \alpha\in A_\Delta, 
\] 
and the inverse on this image is 
\(
z_r=\frac{X_{e_r}}{X_0}. 
\) These equations define a closed subscheme of $U_{\Delta}$, since each ratio $\frac{X_{e_r}}{X_0}$ is invertible on $U_{\Delta}$. Hence $\psi_{\Delta}$ identifies $\mathbb{G}_m^n$ with a closed subscheme of $U_{\Delta}$. As $W$ is closed in $\mathbb{G}_m^n$, $\psi_{\Delta}(W)$ is closed in $U_{\Delta}$, consequently, $Y_{\Delta}(W)\cap U_{\Delta}=\psi_{\Delta}(W)$ scheme-theoretically.

Thus 
\(
\psi_\Delta(W)
\) 
is open and dense in \(Y_\Delta(W)\).
Since \(W\) is pure of dimension \(d\), so is \(Y_\Delta(W)\), and therefore 
\[ 
B_\Delta(W) := Y_\Delta(W)\setminus\psi_\Delta(W)=Y_{\Delta}(W)\cap (\mathbb{P}^{N_{\Delta}}\setminus U_{\Delta})
\] 
has dimension at most \(d-1\).

By \cite[Definition~18.1, Exercise~17.19]{Har92}, a general codimension-\(d\) linear subspace 
\(
\Pi\subset\mathbb P^{N_\Delta} 
\)
meets \(Y_\Delta(W)\) in a reduced zero-dimensional scheme of length $\deg Y_{\Delta}(W)$. 
Since \(\dim B_\Delta(W)\leq d-1\), the codimension \(d\) linear subspaces meeting \(B_\Delta(W)\) form a proper closed subset of the corresponding Grassmannian. We may therefore choose \(\Pi\) so that 
\(
Y_\Delta(W)\cap\Pi 
\)
has length \(\deg Y_\Delta(W)\) and is disjoint from \(B_\Delta(W)\).

Write
\[ 
\Pi=H_1\cap\cdots\cap H_d, \qquad H_i= \left\{ \sum_{\alpha\in A_\Delta} c_{i,\alpha}X_\alpha=0 \right\}. 
\] 
The pullback of \(H_i\) under \(\psi_\Delta\) is 
$
F_i(z) := \sum_{\alpha\in A_\Delta} c_{i,\alpha}z^\alpha \in\mathcal L_\Delta. 
$
The coefficient identification \[ \mathbb P(\mathcal L_\Delta) \simeq (\mathbb P^{N_\Delta})^\vee \] identifies Laurent polynomials up to scaling with projective hyperplanes. The open set of linearly independent \(d\)-tuples of hyperplanes maps surjectively to the Grassmannian of codimension-\(d\) linear subspaces. Hence the preceding open locus pulls back to a nonempty Zariski-open subset \[ \Omega_\Delta(W) \subset \mathbb P(\mathcal L_\Delta)^d. \] 

Finally, \(Y_\Delta(W)\cap\Pi\) is supported in the open subset \(\psi_\Delta(W)\), and therefore lies scheme-theoretically in that open subset. The isomorphism 
\[ 
\psi_\Delta|_W: W\xrightarrow{\sim}\psi_\Delta(W) 
\]
identifies it with 
$ 
W\cap Z(F_1,\ldots,F_d). 
$ Taking scheme-theoretic lengths gives 
\[ 
\operatorname{length} \bigl(W\cap Z(F_1,\ldots,F_d)\bigr) = \deg Y_\Delta(W) = \deg_\Delta W, 
\] 
as required.
\end{proof}

By Lemma~\ref{lem:generic-delta-sections}, whenever
\(0,e_1,\ldots,e_n\in\Delta\), the \(\Delta\)-degree may be computed
either by general Laurent sections or as the ordinary projective degree
of \(Y_\Delta(W)\).

For a closed subvariety \(V\subset\mathbb G_m^n\), write
\[
    V_{\mathrm{tors}}
    :=
    \overline{V\cap\mu_\infty^n}^{\,\mathrm{Zar}}
\]
for the Zariski closure of its torsion points, endowed with the reduced scheme
structure. For \(j\geq0\), let \(V_{\mathrm{tors}}^{j}\) denote the
reduced union of the \(j\)-dimensional irreducible components of
\(V_{\mathrm{tors}}\).

\begin{remark}
We always equip \(V_{\mathrm{tors}}\) and
\(V_{\mathrm{tors}}^{j}\) with their reduced induced scheme structures, so that each irreducible component is counted with multiplicity one. By Laurent's theorem \cite[Théorème~2]{Lau84}, $V_{\mathrm{tors}}$ is a finite union of torsion cosets. Since every torsion coset is irreducible and its torsion points are Zariski dense, the irreducible components of $V_{\mathrm{tors}}$ are precisely the maximal torsion cosets contained in \(V\).
% A non-reduced thickening would make
% \(\deg_\Delta(V_{\mathrm{tors}}^{0})\) no longer equal the
% number of isolated torsion points.
\end{remark}

\begin{theorem}
\label{thm:martinez-hypersurface}
Let
$
    P\in
    \overline{\mathbb Q}
    [z_1^{\pm1},\ldots,z_n^{\pm1}]
$
be a nonzero nonunit Laurent polynomial supported in
a full-dimensional integral polytope
\(\Delta\subset\mathbb R^n\), where $0,e_1,\ldots,e_n\in\Delta$, and
\[
V:=Z(P)_{\mathrm{red}}\subset\mathbb G_m^n
\] 
 endowed with the reduced structure. For every
\(0\leq j\leq n-1\), there is a constant \(C_{n,j}>0\), depending only
on \(n\) and \(j\), such that
\begin{equation}
\label{eq:martinez-torsion-strata}
    \deg_\Delta\bigl(V_{\mathrm{tors}}^{j}\bigr)
    \leq
    C_{n,j}\operatorname{vol}_n(\Delta),
\end{equation}
where \(\operatorname{vol}_n\) denotes Euclidean volume on
\(\mathbb R^n\).
\end{theorem}

\begin{proof}
This is the specialization of
\cite[Theorem~1.4]{Mar19} to the hypersurface \(V=Z(P)\) of pure dimension $n-1$.
His \(\Delta\)-degree agrees
with the projective degree in \eqref{eq:toric-degree}. Thus
\eqref{eq:martinez-torsion-strata} follows from Martínez's estimate,
with \(C_{n,j}\) equal to his explicit constant.
\end{proof}

For \(R\geq1\), set $    \Delta_R
    :=
    \prod_{r=1}^n
    [0,\lfloor R^{q_r}\rfloor]$.
Then
\[
    \Delta_R\cap\mathbb Z^n=\Lambda_R,
    \qquad
    0,e_1,\ldots,e_n\in\Delta_R.
\]
For a torsion coset \(L\subset\mathbb G_m^n\), define its restriction
rank at scale \(R\) by
\begin{equation}
\label{eq:restriction-rank}
    h_R(L)
    :=
    \dim_{\overline{\mathbb Q}}
    \{F|_L:F\in\mathcal P_R\}.
\end{equation}

\begin{lemma}
\label{lem:restriction-rank-degree}
Let \(R\geq1\), and \(L\subset\mathbb G_m^n\) be a proper
\(d\)-dimensional torsion coset, where \(1\leq d\leq n-1\). Then
\begin{equation}
\label{eq:restriction-rank-degree}
    h_R(L)
    \leq
    \deg_{\Delta_R}L+d
    \leq
    n\deg_{\Delta_R}L.
\end{equation}
\end{lemma}

\begin{proof}
Put
\(
   Y:=
    \overline{\psi_{\Delta_R}(L)}_{\mathrm{red}}.
\)
Since $L$ is a torsion coset, it is defined over $\overline{\mathbb{Q}}$, and extending the scalars to $\mathbb{C}$ preserves the restriction rank. And we identify
\(\mathcal{P}_R\) with the space of linear forms on
\(\mathbb P^{|\Lambda_R|-1}\), which has coordinate $\left[ X_{\alpha}\right]_{\alpha\in\Lambda_R}$, and associate 
\(
F=\sum_{\alpha\in\Lambda_R}c_\alpha z^\alpha
\) with
\(
\ell_F=\sum_{\alpha\in\Lambda_R}c_\alpha X_\alpha.
\)

Since
\(
\ell_F\circ\psi_{\Delta_R}=F
\)
and \(\psi_{\Delta_R}(L)\) is Zariski dense in \(Y\), we have
\[
    F|_L=0
    \quad\Longleftrightarrow\quad
    \ell_F|_Y=0.
\]
Thus the kernel of the restriction map
\(\mathcal P_R\to\mathcal O(L)\) is \(I(Y)_1\), the space of
linear forms vanishing on \(Y\). Consequently,
\begin{equation}\label{eq:hR-linear-span}
    h_R(L)=\dim(\mathcal{P}_R/I(Y)_1)=\dim\langle Y\rangle+1.
\end{equation}

Since \(0,e_1,\ldots,e_n\in\Delta_R\), the map
\(\psi_{\Delta_R}\) is a locally closed embedding on \(\mathbb G_m^n\) as in the proof of Lemma~\ref{lem:generic-delta-sections}. Hence
\(Y\) is an irreducible projective variety of dimension \(d\), and
\(
\deg Y=\deg_{\Delta_R}L.
\)
By \eqref{eq:hR-linear-span}, viewing $Y$ as a subvariety of its linear span $\langle Y \rangle\cong\mathbb{P}^{h_R(L)-1}$, by definition, \(Y\) is nondegenerate.
\cite[Corollary~18.12]{Har92} therefore gives
\[
    \deg_{\Delta_R}L
    =
    \deg Y
    \geq
    \operatorname{codim}_{\langle Y\rangle}Y+1
    =
    h_R(L)-d,
\]
where we used \eqref{eq:hR-linear-span}. This proves
\[
    h_R(L)\leq\deg_{\Delta_R}L+d.
\]

Finally, \(\deg_{\Delta_R}L\geq1\) and \(d\leq n-1\), so
\[
    \deg_{\Delta_R}L+d
    \leq
    \deg_{\Delta_R}L
    +(n-1)\deg_{\Delta_R}L
    =
    n\deg_{\Delta_R}L.
\]
\end{proof}

We now combine Theorem~\ref{thm:martinez-hypersurface} with
Lemma~\ref{lem:restriction-rank-degree}. For an irreducible Laurent
polynomial \(P\), let \(\mathcal C_d(P)\) denote the set of
\(d\)-dimensional maximal torsion cosets contained in \(Z(P)\).
We call \(P\) a \emph{torsion binomial} if, up to multiplication by a
nonzero scalar and a Laurent monomial,
\[
    P=z^u-\eta,
\]
where \(u\in\mathbb Z^n\setminus\{0\}\) is primitive and
\(\eta\in\mu_\infty\).

\begin{proposition}
\label{prop:weighted-torsion-strata}
Let \(R\geq1\), and
\(
P\in
\overline{\mathbb Q}
[z_1^{\pm1},\ldots,z_n^{\pm1}]
\)
irreducible over $\overline{\mathbb{Q}}$, not a torsion binomial, and
\(\deg_qP\leq R\). Then there exists a constant \(C_q>0\) satisfies
\begin{equation}\label{eq:weighted-torsion-strata}
    |\mathcal C_0(P)|
    +
    \sum_{d=1}^{n-2}
    \ \sum_{L\in\mathcal C_d(P)}
    h_R(L)
    \leq
    C_qR^Q.
\end{equation}
The sum is understood to be zero when \(n\leq2\).
\end{proposition}

\begin{proof}
After multiplying \(P\) by a Laurent monomial, we may assume that
\(\operatorname{supp}P\subset\Delta_R\). Put \(V:=Z(P)\) be a irreducible hypersurface of dimension $n-1$.
We claim \(V\) contains no
\((n-1)\)-dimensional torsion coset. Indeed, such a coset has the form
\[
    L=\{z\in\mathbb{G}_m^n:z^u=\eta\}
\]
for some primitive \(u\in\mathbb Z^n\) and
\(\eta\in\mu_\infty\). If \(L\subset V\), then \(V=L\) since $V$ is irreducible and $\dim V=\dim L$. Consequently, their defining prime ideals coincide in Laurent polynomial ring, and $P$ is associated to the torsion binomial $z^{u}-\eta$, a contradiction.

By Laurent's theorem \cite[Théorème~2]{Lau84},
\(V_{\mathrm{tors}}\) is a finite union of torsion cosets.
Since torsion points are Zariski dense in every torsion coset, the irreducible components of $V_{\mathrm{tors}}$ are exactly the maximal torsion cosets contained in $V$.
So
\[
    \deg_{\Delta_R}\bigl(V_{\mathrm{tors}}^{d}\bigr)
    =
    \sum_{L\in\mathcal C_d(P)}
    \deg_{\Delta_R}L,
    \qquad 0\leq d\leq n-2
\]
since $\psi_{\Delta_R}$ is an embedding and the degree is additive over the irreducible components of a reduced equidimensional variety.  For \(d=0\), each component is a reduced point, so
\[
    |\mathcal C_0(P)|
    =
    \deg_{\Delta_R}\bigl(V_{\mathrm{tors}}^{0}\bigr).
\]
Theorem~\ref{thm:martinez-hypersurface} and Lemma~\ref{lem:restriction-rank-degree}
 therefore yield
\[
\begin{aligned}
    |\mathcal C_0(P)|
    +
    \sum_{d=1}^{n-2}
    \sum_{L\in\mathcal C_d(P)}h_R(L)
    &\leq
    \deg_{\Delta_R}\bigl(V_{\mathrm{tors}}^{0}\bigr)
    +
    n\sum_{d=1}^{n-2}
    \deg_{\Delta_R}\bigl(V_{\mathrm{tors}}^{d}\bigr)  \\
    &\leq
    C_n\operatorname{vol}_n(\Delta_R)
    \leq
    C_qR^Q,
\end{aligned}
\]
since
\[
    \operatorname{vol}_n(\Delta_R)
    =
    \prod_{r=1}^n\lfloor R^{q_r}\rfloor
    \leq R^Q.
\]
Here the constant $C_q$ can be picked to be $C_q=C_{n,0}+n\sum_{d=1}^{n-2}C_{n,d}$.
\end{proof}

The next lemma converts any positive-dimensional torsion stratum into
a single torsion equation of bounded anisotropic degree.

\begin{lemma}
\label{lem:small-torsion-hyperplane}
Let \(P\) be a nonzero Laurent polynomial satisfying
\(\deg_qP\leq R\). If a positive-dimensional torsion coset
\(L=\omega H\) is contained in \(Z(P)\), then there exist a primitive
vector \(u\in\mathbb Z^n\setminus\{0\}\) and
\(\eta\in\mu_\infty\) such that
\begin{equation}\label{eq:small-torsion-hyperplane}
    L\subset\{z\in\mathbb G_m^n:z^u=\eta\},
    \qquad
    |u|_q\leq R.
\end{equation}
\end{lemma}

\begin{proof}
Write
\(  P=\sum_{\alpha\in\operatorname{supp}P}c_\alpha z^\alpha
\)
and let
\[
    \rho:\mathbb Z^n=X^*(\mathbb{G}_m^n)\longrightarrow X^*(H)
\]
be restriction of characters. Since \(P\) vanishes identically on
\(\omega H\), linear independence of the characters of \(H\) gives
\[
    \sum_{\rho(\alpha)=\chi}c_\alpha\omega^\alpha=0
    \qquad
    \text{for every }\chi\in X^*(H).
\]
Since every summand is nonzero, so each fiber $\{\alpha\in\supp P:\rho(\alpha)=\chi\}$ contains at least two elements, so one can pick $\alpha\neq\gamma\in \operatorname{Supp}P$ satisfy
\(\alpha-\gamma\in\ker\rho\).

Write \(\alpha-\gamma=gu\), where \(u\in\mathbb{Z}^n\) is primitive and $g\in\mathbb{Z}_{>0}$. Since
\(h^{gu}=1\) for every \(h\in H\), the image of the character
\(h\mapsto h^u\) is contained in the finite group \(\mu_g\).
As \(H\) is connected, this image is connected and hence trivial;
thus \(u\) also annihilates \(H\). Therefore \(z^u\) is trivial on \(H\), and hence
constant on \(L=\omega H\), with value
\[
    \eta:=\omega^u\in\mu_\infty.
\]
Finally, for every \(r\),
\[
    |u_r|
    \leq|\alpha_r-\gamma_r|
    \leq\operatorname{wd}_r(P)
    \leq R^{q_r},
\]
which gives \(|u|_q\leq R\).
\end{proof}

\subsection{General peeling lemma}
\label{subsec:General peeling lemma}
The following peeling lemma is used in Section~\ref{sec:Induction Proof}, and it is the main algebraic geometry tool of this paper.
\begin{theorem}
\label{thm:peeling}
For every $n\in\mathbb{Z}_{\geq 2},q=(q_1,...,q_n)\in\left[1,\infty\right)^n$, there is a constant $C=C(q,n)$ depend only on $q,n$ such that every finite
nonempty set $S\subset\mu_\infty^n$ admits a nonzero Laurent polynomial
$A$ over $\Qbar$, a primitive vector $u\in\Z^n\setminus\{0\}$, and
$\eta\in\mu_\infty$ satisfying
$$
  \varnothing\neq S\setminus Z(A)
  \subset\{z\in\Gm^n:z^u=\eta\}
$$
and
\begin{equation}\label{eq: exp increase of deg_qA}
  \deg_qA+|u|_q\leq C|S|^{1/Q}.    
\end{equation}
\end{theorem}

\begin{proof}
This proof follows from the induction strategy of the proof of \cite[Lemma~20]{Cohendiscrete}. The main new ingredient in higher dimensions is the use of Proposition~\ref{prop:weighted-torsion-strata} to control the total restriction ranks of torsion-coset packages in Case~3.
Let \(C_{\mathrm{tor}}\) be the constant $C_q$ in
Proposition~\ref{prop:weighted-torsion-strata}. Set
\[
    C_0:=3,
    \qquad
    C_2:=2^Q C_{\mathrm{tor}},
    \qquad
    N_*:=\lceil 2C_2\rceil+1,
    \qquad
    \kappa:=\frac{1}{2N_*},
\]
and put
\[
    \kappa_0:=\min\{1/2,\kappa\}.
\]
Choose an integer \(s_0\) such that \(\kappa s_0>1\), and then choose
\(C_{\mathrm{peel}}\) large enough such that
\begin{equation}\label{eq:peeling-constant-choice}
    C_{\mathrm{peel}}
    \geq s_0,
    \qquad
    C_0+
    C_{\mathrm{peel}}(1-\kappa_0)^{1/Q}
    \leq C_{\mathrm{peel}}.
\end{equation}
All these constants depend only on \(q\) and \(n\).
And we prove the theorem by strong induction on
\(
    s:=|S|.
\)

Suppose first that \(s\leq s_0\). Fix \(p\in S\). For every
\(x\in S\setminus\{p\}\), choose an index \(i(x)\) such that
\(x_{i(x)}\neq p_{i(x)}\), and define
\[
    A_p(z)
    :=
    \prod_{x\in S\setminus\{p\}}
    \bigl(z_{i(x)}-x_{i(x)}\bigr),
\]
with the empty product interpreted as \(1\). Then
\(
S\setminus Z(A_p)=\{p\}
    \subset\{z_1=p_1\}.
\) Moreover, we know $\deg_qA_p\leq s-1$ and $|e_1|_q=1$. 
Thus the required estimate follows from
\(C_{\mathrm{peel}}\geq s_0\).

Now we assume that \(s>s_0\), and the result has been proved for
all $S$ with $|S|<s$.

Choose the least integer \(D\geq1\) for which there exists a nonzero
polynomial
\(
    F\in\mathcal P_D
\)
vanishing on \(S\). Such a \(D\) exists by choosing
\(   D_*:=\left\lceil(s+1)^{1/Q}\right\rceil,\) 
then
\[
    \dim_{\overline{\mathbb Q}}\mathcal P_{D_*}
    \geq D_*^Q
    \geq s+1,
\]
so the evaluation map
\(
\mathcal P_{D_*}\longrightarrow
    \overline{\mathbb Q}^{\,S}
\)
has nontrivial kernel. Consequently, such $D$ exists and
\begin{equation}\label{eq:minimal-D-bound}
    D\leq D_*
    \leq 
    C_0s^{1/Q}.
\end{equation}

Among all nonzero \(F\in\mathcal P_D\) vanishing on \(S\), choose one
with the smallest number of nonunit irreducible factors, counted with
multiplicity in
\(
    \overline{\mathbb Q}
    [z_1^{\pm1},\ldots,z_n^{\pm1}].
\)

Since \(F\in\mathcal P_D\),
\(
    \deg_qF\leq D.
\)
Set $E:=\mathcal P_{D/2}$ and $ m:=\dim_{\overline{\mathbb Q}}E$.
The evaluation map
\begin{equation}\label{eq:E-evaluation}
    \operatorname{ev}_S:
    E\longrightarrow\overline{\mathbb Q}^{\,S}
\end{equation}
is injective by miniality of $D$ when $D\geq 2$. If \(D=1\), then \(q_r\geq1\) implies
\(  E=
    \operatorname{span}_{\overline{\mathbb Q}}\{1\},
\)
and evaluation map is again injective. We shall
also use the following estimate:
\begin{equation}\label{eq:m-lower-bound}
    m
    =
    \prod_{r=1}^n
    \left(
        \left\lfloor(D/2)^{q_r}\right\rfloor+1
    \right)
    \geq
    2^{-Q}D^Q.
\end{equation}

We distinguish the following three cases.

\medskip
\noindent
\textit{Case 1: \(F\) is reducible.} 
Write
\(
    F=F_1F_2
\)
with \(F_1,F_2\) both non-unit factors of $F$. Since
\(
    S\subset Z(F_1)\cup Z(F_2),
\)
we may assume
\(
|S\cap Z(F_2)|\geq s/2.
\)
By Lemma \ref{lem:anisotropic-degree-properties},
\(\deg_qF_2\leq D.\)
After multiplying \(F_2\) by a nonzero Laurent monomial, we may assume that
\(F_2\in\mathcal P_D\) without changing its zeros in
\(\mathbb G_m^n\).

By minimality of the number of non-unit irreducible factors of $F$, \(F_2\) cannot vanish on all of \(S\). Hence
\(
S':=S\setminus Z(F_2)
\)
is nonempty and
\(
|S'|\leq s/2.
\)
Apply the induction hypothesis to \(S'\), we obtain a nonzero Laurent polynomial 
\(A'\) over $\overline{\mathbb{Q}}$, a primitive vector \(u\in \mathbb{Z}^n\setminus\{0\}\) and \(\eta\in\mu_{\infty}\). Set
\(
    A:=F_2A'.
\)
Then
\(
    S\setminus Z(A)
    =
    S'\setminus Z(A'),
\)
so the survivor is nonempty and contained in
\(\{z^u=\eta\}\). The added polynomial cost is at most \(D\), where $D\leq C_0s^{1/Q}$.

\medskip
\noindent
\textit{Case 2: \(F\) is a torsion binomial.}
Up to multiplication by a nonzero scalar and a Laurent monomial,
\(
    F=z^u-\eta
\)
for some primitive \(u\in\mathbb Z^n\setminus\{0\}\) and
\(\eta\in\mu_\infty\). Since \(F\) vanishes on \(S\), taking $A=1$, since \(
    |u|_q=\deg_qF\leq D,
\), the required estimate follows from \eqref{eq:minimal-D-bound} and
\eqref{eq:peeling-constant-choice}.

\medskip
\noindent
\textit{Case 3: \(F\) is irreducible and not a torsion binomial.}
By Laurent's theorem \cite[Théorème~2]{Lau84}, every point of \(S\) lies on a maximal torsion
coset contained in \(Z(F)\). As shown in the proof of 
Proposition~\ref{prop:weighted-torsion-strata}, no such coset has
dimension \(n-1\). Assign each point of $S$ lying on a positive dimensional maximal coset to exactly one such coset, grouping together all points assigned to the same coset. The remaining points form singleton packets, this gives a
partition
\begin{equation}\label{eq:packet-partition}
    S=\bigsqcup_{j\in J}S_j,
\end{equation}
where each \(S_j\) is either a singleton isolated torsion point or is
contained in a maximal torsion coset $L_j\in\mathcal{C}_d(F)$ for some $1\leq d\leq n-2$
and distinct packets correspond to distinct cosets.

Define
\(
    r_j
    :=
    \operatorname{rank}
    \left(
        E\longrightarrow\overline{\mathbb Q}^{\,S_j}
    \right).
\)
For a singleton packet, \(r_j=1\) since \(1\in E\). For a coset
packet \(S_j\subset L_j\),
\(
    r_j\leq h_D(L_j)
\)
because \(E=\mathcal P_{D/2}\) and the map factor through $\mathcal{P}_D|_{L_j}$. Therefore
Proposition~\ref{prop:weighted-torsion-strata} and \eqref{eq:m-lower-bound} gives
\begin{equation}\label{eq:packet-rank-budget}
    \sum_{j\in J}r_j
    \leq C_{\mathrm{tor}}D^Q\leq 
    C_2m.
\end{equation}

Call a packet \emph{high-rank} if \(r_j\geq m/2\), otherwise \emph{low-rank}. By
\eqref{eq:packet-rank-budget}, there are at most \(N_*\) high-rank packets.
Suppose first that their union contains at least \(s/2\) points, so one of them called
\(S_j\) satisfies $|S_j|\geq\frac{s}{2N_*}=
\kappa s>1$.
So this packet is not a singleton, it is contained in a positive-dimensional torsion coset
\(L_j\). Lemma~\ref{lem:small-torsion-hyperplane} gives a primitive
\(u_0\in\mathbb Z^n\setminus\{0\}\) and
\(\eta_0\in\mu_\infty\) such that
\[
    L_j\subset\{z^{u_0}=\eta_0\},
    \qquad
    |u_0|_q\leq D.
\]
Put
\(
    B:=z^{u_0}-\eta_0,
\)
if \(B\) vanishes on all of \(S\), take \(A=1\), \(u=u_0\), and
\(\eta=\eta_0\). Otherwise,
\(
    S':=S\setminus Z(B)
\)
is nonempty and satisfies
\[
    |S'|
    \leq
    s-|S_j|
    \leq
    (1-\kappa)s.
\]
Apply the induction hypothesis to \(S'\), obtaining
\(A'\), \(u\), and \(\eta\) and set
\(
    A:=BA'.
\)
Again,
\(
    S\setminus Z(A)
    =
    S'\setminus Z(A'),
\)
and the added polynomial degree is
\[
    \deg_qB=|u_0|_q\leq D\leq C_0s^{1/Q}.
\]
It remains to consider the case in which the low-rank packets contain
at least \(s/2\) points. Process these packets in any order and group
them into bins as follows. Keep adding packets to the current bin as
long as the sum of their ranks remains strictly smaller than \(m\).
If adding the next packet would make this sum at least \(m\), close
the current bin and start a new one with that packet.

By the procedure of construction, every bin has rank sum strictly smaller than \(m\), and except possibly the last one greater than \(m/2\). Since the total rank sum is at most \(C_2m\),
there are fewer than \(2C_2\) closed bins and at most \(N_*\) bins
altogether.

The low-rank packets contain at least \(s/2\) points, so some bin has
union \(U\subset S\) satisfying
\(
    |U|
    \geq
    \frac{s}{2N_*}
    =
    \kappa s.
\)
By the subadditivity of rank of evaluation map,
\[
    \operatorname{rank}
    \left(
        E\longrightarrow\overline{\mathbb Q}^{\,U}
    \right)
    \leq
    \sum_{S_j\subset U}r_j
    <m.
\]
Therefore there exists a nonzero \(G\in E\) vanishing on \(U\).
The injectivity of \eqref{eq:E-evaluation} implies that \(G\) does
not vanish on all of \(S\). Hence
\(
    S':=S\setminus Z(G)
\)
is nonempty and
\[
    |S'|
    \leq
    s-|U|
    \leq
    (1-\kappa)s.
\]
Apply the induction hypothesis to \(S'\), obtaining
\(A'\), \(u\), and \(\eta\), and set
\(
    A:=GA'.
\)
Then
\(
    S\setminus Z(A)=S'\setminus Z(A'),
\)
and $\deg_qG\leq D/2< D$.

Conclude all cases above, we have therefore replaced \(S\) by a
nonempty set \(S'\) satisfying $|S'|\leq(1-\kappa_0)s$
and obtained a Laurent polynomial of anisotropic degree at most \(D\).
Using the induction hypothesis, \eqref{eq:subadddegree} and \eqref{eq:minimal-D-bound}, we obtain
\[
\begin{aligned}
    \deg_qA+|u|_q
    &\leq
    D+
    C_{\mathrm{peel}}|S'|^{1/Q}  \\
    &\leq
    \left(
        C_0+
        C_{\mathrm{peel}}(1-\kappa_0)^{1/Q}
    \right)s^{1/Q}  \\
    &\leq
    C_{\mathrm{peel}}s^{1/Q}
\end{aligned}
\]
by \eqref{eq:peeling-constant-choice}. This completes the induction.
\end{proof}

\begin{remark}
The main difference from Cohen's peeling argument \cite[Lemma~20]{Cohendiscrete} lies in Case~3. 
The idea is to eliminate a fixed proportion of the points with a degree cost of at most $D\leq C_0s^{1/Q}$. 
In the high-rank packet case, Lemma~\ref{lem:small-torsion-hyperplane} provides a torsion binomial of anisotropic degree at most $D$ vanishing on one of these packets which contain at least $\kappa s$ points.
Otherwise, in the low-rank case, group packets into bins with relatively large size, but the restriction rank $\rank(E\to\overline{\mathbb{Q}}^U)$ is relatively small. 
Some bin contains at least $\kappa s$ points, and hence admits a nonzero vanishing polynomial $G\in E$.
The injectivity of $\operatorname{ev}_S$ ensures that $G$ does not vanish on all of $S$.
Thus, in either nonterminal case, we eliminate a fixed proportion of the points at a degree cost of at most $D$, allowing the induction to proceed.
\end{remark}

The one-dimensional case of Theorem~\ref{thm:peeling} is elementary, which states as the follow:
\begin{lemma}
\label{lem:one-dimensional-peeling}
Let $S\subset \mu_\infty$ be a finite nonempty set. Then there exist
a nonzero polynomial $A\in\overline{\mathbb{Q}}[z]$, an integer $u\in\mathbb Z\setminus\{0\}$ and a unit root $\eta\in\mu_\infty$ such that
\[
    \varnothing\neq S\setminus Z(A)
    \subset \{z\in\mathbb G_m:z^u=\eta\},
\]
and $\deg A+|u|\leq |S|$.
More precisely, one may take $u=1$ and
$S\setminus Z(A)$ consists of a single point.
\end{lemma}

\begin{proof}
Fix $p\in S$ and define 
\[
    A(z):=\prod_{x\in S\setminus\{p\}}(z-x).
\]
Then $A(z)\in\overline{\mathbb{Q}}[z]$ and 
\(
    S\setminus Z(A)=\{p\}.
\)
Taking $u=1$ and $\eta=p$, we obtain
\[
    \varnothing\neq S\setminus Z(A)
    \subset \{z:z^u=\eta\}.
\]
Moreover,
\(
    \deg A=|S|-1,
    \ 
    |u|=1,
\)
and hence
\(
    \deg A+|u|=|S|,
\) that completes the proof.
\end{proof}

\begin{remark}
\label{rem:one-dimensional-coefficients}
In general, the coefficient field $\overline{\mathbb{Q}}$ cannot be restricted to
$\mathbb Q$. In dimension one, an easy counter example is \[
    S=\{\zeta_3,\zeta_3^2\},
    \qquad
    \zeta_3=e^{2\pi i/3},
\]
that is because $\zeta_3$ has minimal polynomial $z^2+z+1$ over $\mathbb{Q}[z]$, so for any non-zero polynomial $A\in\overline{\mathbb{Q}}[z]$, $S\setminus Z(A)$ is either $S$ or empty set. For dimension $n\geq 2$, fix a sufficiently large even number $m\geq 4$ and $N:=m^n+1$, $\zeta=e^{2\pi i/N}$. Define two points in $\mu_{\infty}^{n}$ as 
\[
p_m:=(\zeta,\zeta^m,\zeta^{m^2},...,\zeta^{m^{n-1}})\quad p_m^{(2)}:=(\zeta^2,\zeta^{2m},\zeta^{2m^2},...,\zeta^{2m^{n-1}})
\] and $S_m:=\{p_m,p_m^{(2)}\}$, one can prove the fact that 
\[
A(p_m)=0\Longleftrightarrow A(p_m^{(2)})=0
\]
using $\sigma_2:\zeta\to\zeta^2$ is a Galois automorphism of $\mathbb{Q}(\zeta)/\mathbb{Q}$. Then suppose there exists $u=(u_1,...,u_n)\in\mathbb{Z}^n\setminus\{0\}$ and $\eta\in\mu_{\infty}$ such that $p_m,p_m^{(2)}\in\{z:z^u=\eta\}$, it means 
\[
N\mid c(u):=u_1+mu_2+m^2u_3+...+m^{n-1}u_n.
\]
We prove such $u$ must satisfy $||u||_{\infty}\geq \frac{m}{2}$, suppose the contrary, then $|u_j|\leq \frac{m}{2}-1$, then $|c(u)|<m^n+1=N$, that means $c(u)=0$. By modulo $m$, we get $u_1\equiv 0\ (\operatorname{mod} m)$, then $u_1=0$ since $|u_1|<\frac{m}{2}$. Recursively, we know $u_i=0$ for all $i$ and contradicts with $u\neq 0$. For a fixed weight $q=(q_1,\ldots,q_n)\in[1,\infty)^n$ and $q_{\mathrm{max}}=\max_{1\leq j\leq n} q_j$, so $|u|_q\geq (\frac{m}{2})^{1/q_{\mathrm{max}}}$ tends to infinity as $m\to\infty$, contradict with \eqref{eq: exp increase of deg_qA}.
\end{remark}

The following multiplier lemma, which should be viewed as the 
higher-dimensional generalization of \cite[Lemma~11]{Cohendiscrete}, can be easily deduced from the Peeling lemma.
\begin{proposition}\label{lem:multiplier lemma}
    Let $m\geq 1$ be an 
    integer and $N_1\geq N_2\cdots \geq N_m\geq 2$ are $m$ integers, and 
    a nonzero function $f:\mathbb{Z}_{\mathbf{N}}:=\mathbb{Z}_{N_1}\times \mathbb{Z}_{N_2}\cdots \times\mathbb{Z}_{N_m}\to \mathbb{C}$ with $\operatorname{supp} f=S$. 
    Let $q$ associated with $\mathbf{N}=(N_1,...,N_m)$ as in Definition~\ref{def:qball and n tuple}. 
    Then we can find a primitive vector $u\in \mathbb{Z}^m\setminus \Gamma_{\mathbf{N}}$, a rational number $\zeta\in \mathbb{Q}$, a non-zero function $g$ and a constant $C_q$,
    such that
    \begin{equation}\label{eq:support set of g}
       \operatorname{supp} g\subset S\cap 
        \bigl\{x\in \mathbb{Z}_{\mathbf{N}}:\sum_{j=1}^m \frac{x_ju_j}{N_j}\equiv \zeta \,\,(\operatorname{mod} 1)\bigr\} 
    \end{equation}
    \begin{equation}
        \operatorname{supp} \hat{g}\subset \operatorname{supp} \hat{f}+B_{q}(C_q|S|^{1/Q}),\quad |u|_{q}\leq C_q|S|^{1/Q}
    \end{equation}
    Here $\Gamma_{\mathbf{N}}:=N_1\mathbb{Z}\times\cdots\times N_m\mathbb{Z}$. 
\end{proposition}

\begin{proof}
    Define the map $\psi:\mathbb{Z}_{\mathbf{N}}\to (\mathbb{C}^\times)^m$ as
    \[
        \psi(x):=\left(\exp\left(2\pi i\frac{x_1}{N_1}\right),\exp\left(2\pi i\frac{x_2}{N_2}\right)\cdots \exp\left(2\pi i\frac{x_m}{N_m}\right)\right)
    \]
    Apply Theorem~\ref{thm:peeling} when $m\geq 2$ and Lemma~\ref{lem:one-dimensional-peeling} when $m=1$ to the non-empty set $\psi(S)\subset\mu_{\infty}^{m}$. Set $R=C_q|S|^{1/Q}$ where $C_q\geq 1$ is the constant from the corresponding peeling lemma, so we can find a Laurent polynomial $A\in\mathbb{C}[z_1^{\pm},...,z_m^{\pm}]$,
    a primitive vector $u=(u_1\cdots u_m)\in \mathbb{Z}^m\setminus\{0\}$, and $\zeta\in \mathbb{Q}$ with
    \[
        \varnothing\neq \psi(S)\setminus Z(A)
        \subset\{z\in\Gm^n:z^u=\exp(2\pi i\zeta)\}.
    \]
    By Lemma~\ref{lem:anisotropic-degree-properties}(1), after multiplying $A$ by a Laurent monomial, which does not change its zero set in $(\mathbb{C}^{\times})^m$, we may assume $\supp A\subset \Lambda_R\subset B_q(R)$.
    We define the function $h:\mathbb{Z}_{\mathbf{N}}\to \mathbb{C}$ as $h(x)=A(\psi(x))$ and $g(x):=h(x)f(x)$, since 
    \[
    \supp g=\{x\in S:A(\psi(x))\neq 0\}
    \]
    and $\psi(S)\setminus Z(A)\neq \emptyset$ by the choice of $A$, we know $g\neq 0$. A direct computation gives \eqref{eq:support set of g}.
    Write $A(z)=\sum_{\alpha\in\Lambda_R}c_{\alpha}z^{\alpha}$, we know $h(x)=\sum_{\alpha\in\Lambda_R}c_{\alpha}\exp\left(2\pi i\sum_{j=1}^m\frac{\alpha_jx_j}{N_j}\right)$ and direct computation of Fourier transformation gives 
    $$\hat{h}(\xi)=|G|^{1/2} \sum_{\substack{\alpha \in \Lambda_R \\ \alpha \equiv \xi\,(\operatorname{mod}{\Gamma_N})}}c_{\alpha}.$$   
    So we have $\supp\hat{h}\subset \pi_N(\Lambda_R)$ where $\pi_N:\mathbb{Z}^m\to G$ is the natural quotient map. For any $\alpha\in\Lambda_R$, we know $|\alpha|_q\leq R$, so
    \[
        \operatorname{supp} \hat{g}\subset\supp\hat{f}+\supp\hat{{h}}\subset \supp\hat{f}+ B_q(R)
    \] and $|u|_q\leq R$ follows from the same peeling result.
    It remains to ensure that $u\notin\Gamma_{\mathbf{N}}$. If $u\in \Gamma_{\mathbf{N}}$, since $u\neq 0$, then some coordinate $u_j$ is a nonzero multiple of $N_j$.
    By definition of $q_j$, we know 
    $$|u|_q\geq |u_j|^{1/q_j}\geq N_j^{1/q_j}=N_m,$$
    that means $R=C_q|S|^{1/Q}\geq N_m$. Since $f\neq 0$, choose $a\in\mathbb Z_{N_m}$ such that the slice
    $\{x\in\mathbb Z_{\mathbf N}:x_m=a\}\cap\supp f\neq\varnothing$, and set
    $$
    b(x):=\mathds{1}_{\{x_m=a\}},
    \qquad
    g':=bf,
    \qquad
    u':=e_m,
    \qquad
    \zeta':=\frac{a}{N_m}\,(\operatorname{mod}1).
    $$
    Then $g'\neq0$, $u'\notin\Gamma_{\mathbf{N}}$ is primitive and $e_m\notin\Gamma_{\mathrm{N}}$.
    Moreover,
    $$
    \operatorname{supp}g'
    \subset
    \operatorname{supp}f\cap
    \left\{
    x\in\mathbb Z_{\mathbf N}:
    \sum_{j=1}^m\frac{x_ju'_j}{N_j}
    \equiv\zeta'\pmod1
    \right\}.
    $$ Since $R\geq N_m$ and $N_j^{1/q_j}=N_m$ for every $j$, every element of $\mathbb{Z}_{\mathrm{N}}$ has a representative of $q$-size less than $N_m$. Thus $B_q(R)=\mathbb{Z}_{\mathrm{N}}$, so  $
    \operatorname{supp}\widehat g
    \subset
    \operatorname{supp}\widehat f+B_q(R).
    $ and $|u|_q=1\leq R$. So in this case we replace $(g,u,\zeta)$ by $(g',u',\zeta')$, thus in all cases the vector $u$ may be chosen outside
    $\Gamma_{\mathbf N}$.  
    This completes the proof.
\end{proof}

\section{Induction proof}\label{sec:Induction Proof}

\subsection{The multiplier lemma on subspace}\label{subsec:subspace multiplier lemma}
% We extend the multiplier lemma from the full discrete group to functions supported on affine copies of $\Lambda_{W,k}$ as in Section~\ref{sec:Preliminary and basic fact}. 
% More precisely, let $W\subset \mathbb{R}^n$ be a $D$-invariant rational subspace and $V=W^{\perp}$. By proposition~\ref{prop:equivariant-lattice-model}, $\widetilde{H}_k:=\mathbb{Z}^d/\widetilde{D}^k\mathbb{Z}^d$ is isomorphic to  $H_k:=\Lambda_{W,k}\subset G_k$ through the map $\varphi_k:\widetilde{H}_k\to H_k$.

% For a function $f:G_k\to \mathbb{C}$ satisfying $\supp f\subset c+\Lambda_{W,k}$, we first pull it back to $\widetilde{H}_k$ via $\varphi_k$ and apply Proposition~\ref{lem:multiplier lemma} on $\widetilde{H}_k$. The obtained function peels off one direction by restricting the
% support to a codimension-one level set defined by 
% $$
% \langle y,\widetilde D^{-k}v\rangle\equiv\eta\pmod1,
% \qquad
% v\in\mathbb Z^d\setminus\widetilde D^k\mathbb Z^d.
% $$ 
% Using the dual identification map
% $
% \hat{\varphi}_k:G_k/\Lambda_{V,k}
% \xrightarrow{\sim}
% \widetilde H_k,
% $
% we lift this direction to an element
% $u\in\mathbb Z^n$ satisfying $B^Tu=v$ and $u\notin\Lambda_V+D^k\mathbb{Z}^n$.
% Consequently, the resulting function is supported on a nontrivial
% character fibre in $G_k$,
% $$
% \{x\in G_k:
% \langle x,D^{-k}u\rangle\equiv\zeta\pmod1\},
% $$
% while its Fourier support enlarges only by an anisotropic ball
% $B_q(R)$ with controlled radius. This should be viewed as a subspace version of \cite[Lemma 1]{Cohendiscrete}. 

The main ingredient of this subsection is the following crucial lemma used in our proof 
of Theorem~\ref{thm:main theorem}. This lemma roughly says that for 
functions supported on the discretized set $\Lambda_{W,k}$ of a fixed subspace $W$, 
we can ``peel off" one direction of the support to achieve dimension reduction, at the cost of only a slight expansion of the Fourier support. 
This should be viewed as a subspace version of \cite[Lemma~11]{Cohendiscrete}.

Let $W\subset\mathbb R^n$ be a nonzero $D$-invariant rational subspace,
set $V:=W^\perp$, and write $d_\alpha:=\dim(W\cap E_\alpha)$, where $E_{\alpha}:=\ker (D-m_{\alpha}I)$ as in Section~\ref{sec:Preliminary and basic fact}.
Retain the ambient weight vector $q$ from
Definition~\ref{def:qball and n tuple}, and put
$$
m_W:=\min_{\alpha:d_\alpha>0}m_\alpha,
\qquad
Q_W:=\sum_{\alpha:d_\alpha>0}
d_\alpha\frac{\log m_\alpha}{\log m_W},
\qquad
\gamma_W:=\frac{\log M_n}{\log m_W}.
$$
Thus $0<\gamma_W\leq1$, and
$|\Lambda_{W,k}|=m_W^{kQ_W}$ by
Proposition~\ref{prop:equivariant-lattice-model}.

\begin{lemma}[Multiplier lemma on subspace]
\label{lem:relative-multiplier}
There exists $C_W\geq 1$, depending only on $D$ and $W$, with the following property. For every $k\geq1$, $c\in G_k$ and nonzero function $f:G_k\to\mathbb{C}$ satisfying $\supp f\subset c+\Lambda_{W,k}$, there exist a nonzero function $g:G_k\to\mathbb{C}$, a primitive vector $u\in\mathbb{Z}^n\setminus(\Lambda_V+D^k\mathbb{Z}^n)$, $\zeta\in\mathbb{Q}/\mathbb{Z}$ and $R\geq 1$ such that
\begin{equation}\label{eq:relative-multiplier-physical}
    \operatorname{supp}g
\subset\operatorname{supp}f\cap
\{x\in G_k:\langle x,D^{-k}u\rangle\equiv\zeta\pmod1\},
\end{equation}
\begin{equation}\label{eq:relative-multiplier-fourier}
\operatorname{supp}\widehat g
\subset\operatorname{supp}\widehat f+B_q(R),
\qquad
|u|_q\leq R
\end{equation}
\begin{equation}\label{eq:relative-multiplier-radius}
    R\leq
C_W|\operatorname{supp}f|^{\gamma_W/Q_W}.
\end{equation}

% Let $V:=W^\perp,$ and \(f_k:G_k\to\mathbb C\) be a nonzero function satisfying $    \operatorname{supp}f_k
%     \subset
%     c+\Lambda_{W,k}$
% for some \(c\in G_k\). Then there exist a nonzero function \(g_k:G_k\to\mathbb C\),
% a primitive vector $ u_k\in\mathbb Z^n\setminus (\Lambda_{V}+D^k\mathbb{Z}^n),$
% a number \(\zeta\in\mathbb Q/\mathbb Z\), and \(R\geq1\) such
% that
% \begin{equation}
%     \operatorname{supp}g_k
%     \subset
%     \operatorname{supp}f_k
%     \cap
%     \left\{
%         x\in G_k:
%         \langle x,D^{-k}u_k\rangle
%         \equiv\zeta\pmod1
%     \right\},
%     \label{eq:relative-multiplier-physical}
% \end{equation}
% \begin{equation}
%     \operatorname{supp}\widehat g_k
%     \subset
%     \operatorname{supp}\widehat f_k
%     +
%     \Lambda_{V,k}
%     +
%     B_q(R),
%     \label{eq:relative-multiplier-fourier}
% \end{equation}
% \begin{equation}
%     |u|_q\leq R,
%     \qquad
%     R
%     \leq
%     C_W
%     |\operatorname{supp}f|^{\gamma_W/Q_W}.
%     \label{eq:relative-multiplier-radius}
% \end{equation}
% Here \(C_W\) depends only on \(D\) and \(W\), and is independent
% of \(k\), \(c\), and \(f\), and $q$ is associated with $(M_1,..,M_n)$ as in \ref{def:qball and n tuple}
\end{lemma}

The detailed proof is given in
Appendix~\ref{app:relative-multiplier}.
Its idea is easy as follows: we identify
\(\Lambda_{W,k}\) with $\mathbb Z^d/\widetilde D^k\mathbb Z^d$ by
Proposition~\ref{prop:equivariant-lattice-model}, apply
Proposition~\ref{lem:multiplier lemma} in coordinates of $\mathbb Z^d/\widetilde D^k\mathbb Z^d$, and
then transfer the resulting function back to \(G_k\). The behavior of this transfer in the Fourier side is described by Lemma~\ref{lem:finite-annihilator}. The annoying exponent $\gamma_W/Q_W$ comes from comparing the anisotropic scale of $\mathbb Z^d/\widetilde D^k\mathbb Z^d$ with
the ambient one $G_k$.

\begin{remark}\label{rmk:Rk is oMnk assuming polynomial loss of suppfk}
If a sequence of nonzero functions $f_k$ as above satisfies
$$|\operatorname{supp}f_k|\leq C_0\theta^k|\Lambda_{W,k}|$$
for fixed $C_0>0$ and $0<\theta<1$ (typically it can be obtained if $f_k$ is supported on a ``fractal'' subset of $\Lambda_{W,k}+c$), then the radius $R_k$ given by
Lemma~\ref{lem:relative-multiplier} satisfies
\begin{equation}\label{eq:Rk is oMnk}
    \begin{aligned}
    R_k
    &\leq
    C
    \left(
        \theta^k m_W^{kQ_W}
    \right)^{\gamma_W/Q_W}=  C\theta^{\gamma_W k/Q_W}M_n^k
    =
    o(M_n^k).
\end{aligned}
\end{equation}
since $m_W^{\gamma_W}=M_n$.
\end{remark}

\subsection{Sufficiency of the No-Orthogonality condition}
\label{subsect:Sufficiency of the No-Orthogonality condition}

Suppose the limiting Cantor sets satisfy the No-Orthogonality condition. 
By sub-multiplicativity \eqref{eq:sub-multiplicativity}, we assume that for any $k\in \mathbb{Z}_{\geq 1}$, there exists non-zero a function $f_k:G_k\to \mathbb{C}$ 
such that $\operatorname{supp} f_k\subset \mathcal{X}_k$ and $\operatorname{supp} \hat{f}_k\subset \mathcal{Y}_k$. 
It suffices to deduce a contradiction.
 
Our proof proceeds by induction. Suppose at step $j$, we have the following inductive hypothesis:
\begin{itemize}
    \item \textbf{Subspace chain:} We have obtained a sequence of strictly increasing $D$-invariant rational subspaces of $\mathbb{R}^n$:
    \[
        0=V_0\subsetneq V_1 \subsetneq V_2 \subsetneq \cdots \subsetneq V_j,
    \]
    where some affine $\mathbb{T}_{V_j}$ is completely contained in $\mathbf{Y}$. Consequently, letting $W_j=V_j^\perp$, the No-Orthogonality condition implies that no affine $\mathbb{T}_{W_j}$ is completely contained in $\mathbf{X}$.
    
    \item \textbf{Function sequence:} We have an integer sequence $\{k_l\}_{l=1}^\infty$ with $1\leq k_1<k_2<k_3<\cdots$ (which may depend on the induction step $j$), and for each $l$, we have obtained a non-zero function $f_{j,l}:G_{k_l}\to \mathbb{C}$ such that:
    \begin{itemize}
        \item $\operatorname{supp} f_{j,l}\subset \mathcal{X}_{k_l}\cap (\Lambda_{W_j,k_l}+c_{j,l})$ for some $c_{j,l}\in G_{k_l}$.
        \item $\operatorname{supp} \hat{f}_{j,l}\subset \mathcal{Y}_{k_l}+B_q(R_{j,l})$ for some $R_{j,l}=o(M_n^{k_l})$ as $l\to +\infty$.
    \end{itemize}
\end{itemize}
Recall that $q=(q_1,q_2,\dots ,q_n)$ is associated with the $n$-tuple $(M_1,M_2,\dots , M_n)$ as in Definition \ref{def:qball and n tuple}. Initially, for the base case $j=0$, we set $V_0=0$, the sequence $k_l=l$, and $f_{0,l}=f_l$ as in the contradiction assumption. 

We note that if $\mathbb{T}_{V_j}$ is the whole torus, then there is a contradiction since $\mathbf{Y}$ is a proper subset of torus.

So we can assume $\dim W_j\geq 1$. For the next step, to ease notation, we drop the induction index $j$ for the intermediate functions and auxiliary error bounds in this step.
% We define the auxiliary function $h_{l}:\Lambda_{W_j,k_l}\to \mathbb{C}$ as 
% \[
%     h_{l}(x):=f_{j,l}(x+c_{j,l}),\quad x\in \Lambda_{W_j,k_l}.
% \]
We apply the subspace version Multiplier Lemma \ref{lem:relative-multiplier} to the function $f_{j,l}:G_{k_l}\to \mathbb{C}$ and the subspace $W_{j}\subset \mathbb{R}^n$. 
By induction assumption we have known that 
the support of $f_{j,l}$ is contained in the intersection 
of a $\Lambda_{W,k}$-coset and the Cantor set $\mathcal{X}_{k_l}$. The following lemma controls the size of 
$\operatorname{supp} f_{j,l}$, giving an exponential decay in density in some sense.

\begin{lemma}\label{lem:affine torous counting}
    Let $\mathbb{T}_W\subset \mathbb{T}^n$ be a $D$-invariant subtorus of dimension $d$, and let $d_j=\dim(W\cap E_j)$.
    Suppose for any $\mathbf{p}\in \mathbb{T}^n$, 
    the set $\mathbf{p}+\mathbb{T}_W$ is not contained in the limiting Cantor set $\mathbf{X}$, 
    then there exists a constant $C>0$ and $\theta\in (0,1)$, such that 
    \[
        \lvert \mathcal{X}_k\cap (\Lambda_{W,k}+c) \rvert \leq C\theta^k |\Lambda_{W,k}|
    \] 
    for any $c\in G_k$ and $k\in \mathbb{N}_*$.
\end{lemma}

% \textit{\textbf{modify: right hand side $m_1^{d_1}m_2^{d_2}\ldots m_s^{d_s}$ should be changed to $|\Lambda_{W,k}|$ or written to be $$\frac{|\mathcal{X}_k\cap (c+\Lambda_{W,k})|}{|\Lambda_{W,k}|}\leq C\theta ^k$$ this is easy for me to understand what the theorem says}}

\begin{proof}
    Recall that we can 
    find integer matrix $L:\mathbb{R}^n\to\mathbb{R}^{n-d}$ as in Proposition \ref{prop:equivariant-lattice-model}, and $\Lambda_{W,k}$ can be characterized
    as
    \begin{equation}\label{eq:Characterization of LambdaWk in the proof of lem:affine torous counting}
        [x]\in \Lambda_{W,k} \Longleftrightarrow 
        Lx \equiv 0 \mod{(D')^k\mathbb{Z}^{n-d}}
    \end{equation}
    where $D'$ is also given in Proposition \ref{prop:equivariant-lattice-model}.
    Proposition \ref{prop:equivariant-lattice-model}
    also gives 
    \[
    \lvert \Lambda_{W,k} \rvert = m_1^{kd_1}m_2^{kd_2}\cdots m_s^{kd_s}.
    \]
    % \textbf{\textit{Remark: 3 citations for Proposition 2.2 maybe too dense, need cancel 2, and if modify the statement above, this part can rewrite or delete?}}

    We first claim that there exists some $k_0\in \mathbb{Z}_{\geq 1}$ such that
    \begin{equation}\label{eq:first claim in the proof of affine torus counting}
        \lvert \mathcal{X}_{k_0}\cap (\Lambda_{W,k_0}+c) \rvert \leq 
        \lvert \Lambda_{W,k_0} \rvert - 1,\quad \forall c\in G_{k_0}.
    \end{equation}
    Indeed, by compactness of $\mathbb{T}^n$ there exists an $\varepsilon_0>0$ such that for any $\mathbf{p}\in \mathbb{T}^n$, we can find $\mathbf{q}=\mathbf{q}(\mathbf{p})\in \mathbb{T}_W$ with 
    \begin{equation}\label{eq:distance between q and x is large}
        d_{\mathbb{T}^n}(\mathbf{q}+\mathbf{p},\mathbf{x})\geq 10\varepsilon_0,\quad \forall \mathbf{x}\in \mathbf{X}.
    \end{equation}
    Recall the map $\iota_k$ defined as in \eqref{eq:definiton of iotak}. We know both $\mathcal{X}_k$ and $\iota_k(\Lambda_{W,k})$ \textit{approximate} the sets $\mathbf{X}$ and $\mathbb{T}_W$, respectively, in the following sense: 
    there exists a constant $C_W$ depending on $W$, such that
    \[
    \begin{aligned}
        &\text{For each } \mathbf{q}\in \mathbb{T}_W, \text{ there exists } \tilde{\mathbf{q}}\in \iota_k(\Lambda_{W,k}) \text{ with } d_{\mathbb{T}^n}(\tilde{\mathbf{q}},\mathbf{q})\leq C_WM_n^{-k}.\\
        &\text{For any } \tilde{\mathbf{x}}\in \iota_k(\mathcal{X}_k), \text{ there exists } \mathbf{x}\in \mathbf{X} \text{ with } d_{\mathbb{T}^n}(\tilde{\mathbf{x}},\mathbf{x})\leq C_WM_n^{-k}.
    \end{aligned}
    \]
    Combining with equation \eqref{eq:distance between q and x is large}, this implies that if we choose large $k_0$ so that $C_WM_n^{-k_0}\leq \varepsilon_0$, then for any $c\in G_{k_0}$ we can find $\tilde{\mathbf{q}}\in \iota_{k_0}(\Lambda_{W,k_0})$ depending on $c$ so that $\tilde{\mathbf{q}}+\iota_{k_0}(c)$ is not in $\iota_{k_0}(\mathcal{X}_{k_0})$, which completes the proof of the claim \eqref{eq:first claim in the proof of affine torus counting} due to the injectivity of $\iota_{k_0}$.

    Next we turn to estimate the cardinality of $\mathcal{X}_k\cap(\Lambda_{W,k}+c)$.
    Recall from \eqref{eq:Characterization of LambdaWk in the proof of lem:affine torous counting} that for any $c\in G_k$ and $x\in \mathbb{Z}^n$, the coset $\Lambda_{W,k}+c$ admits the characterization
    \[   
    [x]\in\Lambda_{W,k}+c \Longleftrightarrow Lx\equiv Lc \mod{(D')^{k}\mathbb{Z}^{n-d}}.  
    \]
    By identifying $[x]\in G_k = \mathbb{Z}^n/D^k\mathbb{Z}^n$ with its unique integer representative $x=(x_1, \dots, x_n)$
    in the set $\mathcal{R}_k\subset \mathbb{Z}^n$ defined as
    \[
    \mathcal{R}_k := \left\{ (x_1, \dots, x_n) \in \mathbb{Z}^n \;\middle\vert\; 0 \leq x_i \leq M_i^k - 1 \text{ for each } i \right\},
    \] 
    the problem of finding the cardinality of $\mathcal{X}_k\cap(\Lambda_{W,k}+c)$ reduces to counting the number of such $n$-tuples $x$ satisfying
    \[
    \begin{aligned}
        Lx&\equiv Lc \pmod{(D')^{k}\mathbb{Z}^{n-d}},\\
        x&=\alpha^{(0)}+D\alpha^{(1)}+D^2\alpha^{(2)}\cdots +D^{k-1}\alpha^{(k-1)},\quad \alpha^{(j)}\in \mathcal{A}.
    \end{aligned}
    \]
    Write $k=tk_0+r$ for unique integers $t \in \mathbb{Z}_{\geq 0}$ and $0 \leq r < k_0$. By grouping the digits into blocks of length $k_0$, we can uniquely write any $x\in \mathcal{X}_k$ as
    \[
        x=y^{(0)}+D^{k_0}y^{(1)}+\cdots +D^{(t-1)k_0}y^{(t-1)}+D^{tk_0}z,\quad y^{(j)}\in \mathcal{X}_{k_0},\quad z\in \mathcal{X}_{r},
    \]
    where each $y^{(j)}$ is viewed as an $n$-tuple in $\mathcal{R}_{k_0}$, and $z$ is viewed as an $n$-tuple in $\mathcal{R}_{r}$. Note that if $r=0$ we set $z=0$.
    We need to satisfy 
    \[
        Lx\equiv Lc \mod{(D')^k\mathbb{Z}^{n-d}}.
    \]
    Reducing modulo $(D')^{k_0}\mathbb{Z}^{n-d}$ and using the relation $LD=D'L$, we know $y^{(0)}$ must satisfy
    \[
        Ly^{(0)}\equiv Lc \mod{(D')^{k_0}\mathbb{Z}^{n-d}}.
    \]
    Thus from \eqref{eq:first claim in the proof of affine torus counting} we know the number of possible choices of $y^{(0)}$ 
    is bounded by $\lvert\Lambda_{W,k_0}\rvert-1$. And for each 
    fixed $y^{(0)}$, reducing modulo $(D')^{2k_0}\mathbb{Z}^{n-d}$ forces
    \[
        Ly^{(1)}\equiv c' \mod{(D')^{k_0}\mathbb{Z}^{n-d}}
    \]
    for some $c'\in \mathbb{Z}^{n-d}$ depending on $Lc$ and $y^{(0)}$.
    % \textbf{\textit{Change: write $c'=c_1'=((D')^{-k_0}(Lc-Ly^{(0)})\in\mathbb{Z}^{n-d}$ explicitly maybe better}}
    Proceeding inductively, 
    % \textbf{\textit{Remark: Here a key part is why we can do this inductively, or says why new congruence fibre is a $\Lambda_{W,k_0}$-coset?}}
    at each step $j=0,1,\dots, t-1$, the number of valid choices for $y^{(j)}$ is bounded by $\lvert\Lambda_{W,k_0}\rvert-1$.
    Finally, the tail component $z$ has at most $\lvert\mathcal{X}_{r}\rvert$ choices, which is bounded by a constant. Consequently, the total number of valid $n$-tuples $x\in \mathcal{R}_k$ is controlled by $\lvert\mathcal{X}_r\rvert (\lvert\Lambda_{W,k_0}\rvert-1)^{t}$. 
    So we have proved that
    \[
    \lvert\mathcal{X}_k\cap(\Lambda_{W,k}+c)\rvert \leq \lvert\mathcal{X}_r\rvert \cdot (\lvert\Lambda_{W,k_0}\rvert-1)^{t}
    \]
    for all $c \in G_k$ and $k=tk_0+r$.
    Thus we obtain for the constant $C:=\max_{0\leq r<k_0}|\mathcal{X}_r|<\infty$ independent of $k$ that
    \[
        \begin{aligned}
        \lvert\mathcal{X}_k\cap(\Lambda_{W,k}+c)\rvert&\leq 
        C(\lvert\Lambda_{W,k_0}\rvert-1)^{k/k_0}\\
        &\leq C\left(\frac{\lvert\Lambda_{W,k_0}\rvert-1}{
        \lvert\Lambda_{W,k_0}\rvert
        }\right)^{k/k_0}\lvert\Lambda_{W,k_0}\rvert^{k/k_0}\\
        &\leq C\theta^{k}m_1^{kd_1}m_2^{kd_2}\cdots m_s^{kd_s}=C\theta^k|\Lambda_{W,k}|,
        \end{aligned}
    \]
    as desired, where we take $\theta$ as 
    \[
        \theta=\left(\frac{\lvert\Lambda_{W,k_0}\rvert-1}{
        \lvert\Lambda_{W,k_0}\rvert
        }\right)^{1/k_0}\in (0,1).
    \]
\end{proof}

\begin{remark}\label{rmk:after lemma affine torous counting}
    The proof of this lemma actually shows that, 
    if for some $k_0\in \mathbb{Z}_{\geq 1}$ we have
    \[
        \lvert \mathcal{X}_{k_0}\cap (\Lambda_{W,k_0}+c) \rvert \leq 
        \lvert \Lambda_{W,k_0} \rvert - 1,\quad \forall c\in G_{k_0}.
    \]
    then the conclusion of this Lemma still holds.
\end{remark}

Using the estimate on $|\operatorname{supp} f_{j,l}|$ obtained by Lemma \ref{lem:affine torous counting} and Remark \ref{rmk:Rk is oMnk assuming polynomial loss of suppfk}, we 
can obtain a non-zero function $g_{l}:G_{k_l}\to \mathbb{C}$, a primitive non-zero
vector $u_{l}\in \mathbb{Z}^n\setminus 
(\Lambda_{V_j}+D^{k_l}\mathbb{Z}^n)$, and a number $\tilde{R}_{l}$
such that 
\begin{align}
    \operatorname{supp} g_{l}\subset & \operatorname{supp} f_{j,l}\cap 
    \{x\in G_{k_l}:\langle x,D^{-k_l}u_{l}\rangle\equiv \zeta_l \mod 1\},\quad \text{for some } \zeta_l\in \mathbb{Q}/\mathbb{Z},\label{eq:support condition of gl1}\\
    \operatorname{supp} \hat{g}_{l}\subset &\operatorname{supp} \hat{f}_{j,l}+B_{q}(\tilde{R}_{l}),\label{eq:support condition of supp gl}\\
    |u_{l}|_{q}\leq& \tilde{R}_{l},\quad  \tilde{R}_{l}=o(M_n^{k_l}),\quad \text{as } l\to +\infty. \label{eq:estimate for q norm of uj+1k}
\end{align}
By abuse of notation, we will also use $u_{l}$ to denote its image in 
the quotient map $\mathbb{Z}^n\to G_{k_l}$.
% \textbf{\textit{Remark: Here Lemma~\ref{lem:relative-multiplier} gives
% $\operatorname{supp}\widehat g_l\subset
% \operatorname{supp}\widehat f_{j,l}
% +\Lambda_{V_j,k_l}+B_q(\widetilde R_l)$. And The displayed stronger form is valid because
% $\operatorname{supp}f_{j,l}$ is contained in a
% $\Lambda_{W_j,k_l}$-coset, because Lemma 2.8 or 2.9; what's more $\zeta$ should be $\zeta_l\in\mathbb{Q}/\mathbb{Z}$}}

The support condition of $g_{l}$ and 
the inductive assumption on the support condition of $f_{j,l}$ imply the translation-invariance of $\operatorname{supp} \hat{g}_l$(see \eqref{eq:Translation invariance})
\begin{equation}\label{eq:auxilary formula 1 in induction proof}
    \operatorname{supp} \hat{g}_{l}+\Lambda_{V_j,k_l}+\mathbb{Z}u_{l}=
    \operatorname{supp} \hat{g}_{l}.
\end{equation}
% \textbf{\textit{Remark: maybe we can involve the word "translation invariance" here}}
Now we invoke Proposition \ref{prop:Blaschke Selection Theorem} to deduce that, by passing to a subsequence (which we still denote by $\{k_l\}_{l=0}^\infty$ to ease notation), we have for some closed nonempty subsets
\begin{equation}\label{eq:auxilary formula 2 in induction proof}
\begin{aligned}
       \iota_{k_l}(\operatorname{supp} \hat{g}_{l})&\to E \quad \text{for some closed subset } E\subset \mathbb{T}^n,\\
    \mathbb{T}_{V_j}+\mathbb{Z}\iota_{k_l}(u_{l})&\to F \quad \text{for some closed subset } F\subset \mathbb{T}^n,
\end{aligned}
\end{equation}
where all convergences are in the sense of the Hausdorff distance. Up to a subsequence, the set $F$ is actually a subtorus $\mathbb{T}_{V^\infty} $ strictly larger than $\mathbb{T}_{V_j}$, as shown in the following lemma.

\begin{lemma}\label{lem:Auxilary lemma in the sufficiency proof}
    We can choose a subsequence, so that 
    $\mathbb{T}_{V_j}+\mathbb{Z}\iota_{k_l}(u_l)$ 
    tends to some subtorus $\mathbb{T}_{V^\infty}$ strictly larger than $\mathbb{T}_{V_j}$.
\end{lemma}
\begin{proof}
    Let $v_l=D^{-k_l}u_{l}\in \mathbb{R}^n$. The estimate \eqref{eq:estimate for q norm of uj+1k} and remark \ref{rmk:Role of q size} implies that $|v_l|=o(1)$ as $l\to +\infty$.
    We shall view $v_l$ as an element of  $\mathbb{T}^n=\mathbb{R}^n/\mathbb{Z}^n$, 
    and we use the notation $\mathbb{R}v_l$ to denote the line in $\mathbb{T}^n$ along the direction $v_l$, which is valid since $v_l$ is a rational vector. 
    The fact that $u_{l}\in \mathbb{Z}^n\setminus (\Lambda_{V_j}+D^{k_l}\mathbb{Z}^n)$ and the $D$-invariance of $V_j$ imply that 
    $v_l$ is not in $\mathbb{T}_{V_j}$.
    Thus the set $\mathbb{T}_{V_j}+\mathbb{R}v_l$ 
    is a subtorus strictly larger than $\mathbb{T}_{V_j}$. 
    Therefore, by Proposition \ref{prop:Blaschke Selection Theorem}, we know $\mathbb{T}_{V_j}+\mathbb{R}v_l$ tends to some subtorus $\mathbb{T}_{V^\infty}$, up to some further subsequence. 

    Moreover, since $|v_l|=o(1)$ as $l\to +\infty$, we deduce
    \[
        d_{\text{H}}(\mathbb{T}_{V_j}+\mathbb{R}v_l,\mathbb{T}_{V_j}+\mathbb{Z}v_l)\to 0,\quad \text{as } l\to+\infty.
    \]
    Therefore, $\mathbb{T}_{V_j}+\mathbb{Z}v_l$ also tends to 
    the subtorus $\mathbb{T}_{V^\infty}$ in the Hausdorff distance.

    It remains to show that $\mathbb{T}_{V^\infty}$ is strictly larger than $\mathbb{T}_{V_j}$. We claim that, 
    there exists a constant $\delta=\delta(V_j)>0$, so that 
    we can always find $w_l\in \mathbb{R}v_l$ such that 
    $d_{\mathbb{T}^n}(w_l,\mathbb{T}_{V_j})\geq \delta$. 
    Suppose this claim holds, we can choose $w_l\to w$ for some $w\notin \mathbb{T}_{V_j}$ up to a subsequence by compactness, and the Hausdorff convergence forces $w\in \mathbb{T}_{V^\infty}$. This will complete the proof. 

    To prove the claim, we recall by Proposition \ref{prop:equivariant-lattice-model}, we can find integer vectors \[\gamma_1,\gamma_2,\dots ,\gamma_{d}\] as $\mathbb{Z}$-basis of $\mathbb{Z}\cap W_j$, where $d=\operatorname{dim} W_j$ and $W_j=V_j^\perp$. For each vector $v_l\notin V_j$ we can find one of the basis $\gamma_q=\gamma_{q_l}$ so that 
    $\langle \gamma_q,v_l\rangle\neq 0$.
    Thus we can choose 
    \[
        w_l=\frac{1}{2\langle \gamma_q,v_l\rangle}v_l \mod \mathbb{Z}^n\in \mathbb{R}v_l\subset \mathbb{T}^n=\mathbb{R}^n/\mathbb{Z}^n .
    \]
    Let $\tilde{w}_l\in \mathbb{R}^n$ be any lift of $w_l$ in $\mathbb{R}^n$, 
    then we have by Cauchy-Schwartz inequality 
    \[
        \begin{aligned}
        d(w_l,\mathbb{T}_V)&=\inf_{y\in V,m\in \mathbb{Z}^n} |\tilde{w}_l-y-m|\\
        &\geq \inf_{m\in \mathbb{Z}^n}\frac{1}{|\gamma_q|} \left\lvert \langle \tilde{w}_l,\gamma_q\rangle-\langle m,\gamma_q\rangle\right \rvert\\
        &\geq \frac{\operatorname{dist}_{\mathbb{R}}(\langle w_l,\gamma_q\rangle,\mathbb{Z})}{|\gamma_q|}\geq \frac{1}{2|\gamma_q|}
        \end{aligned}
    \]
    This proves the claim with
    \[
        \delta(V_j)=\min_{q=1}^d \frac{1}{2|\gamma_q|}, 
    \]
    and completes the proof.
\end{proof}

% \textbf{\textit{Remark: (1) $|v_{l}|=o(1)$ may need a one line calculation? (2) $u_l\notin\Lambda_{V_j}+D^{k_l}\mathbb{Z}^n$ implies $v_l+\mathbb{Z}^n\notin\mathbb{T}_{V_j}$ need to prove (1-2 line proof is Okay) (3)(The Key part) Need to clarify How to pick $\delta=\delta(V_j)$, we need to pick $\delta$ explicitly!}}

Combining \eqref{eq:auxilary formula 1 in induction proof}, \eqref{eq:auxilary formula 2 in induction proof}, the fact that $\iota_{k_l}(\Lambda_{V_j,k_l})\to \mathbb{T}_{V_j}$ proved in example \ref{exa:D invariant lattice converges to subtorus}, and this lemma, we obtain
\begin{equation}\label{eq:E plus V equals to E}
    E+\mathbb{T}_{V^\infty}\subset E.
\end{equation}
% \textbf{\textit{maybe a 1-2 lines explanation of how to get this formula is better}}
On the other hand, we know 
\[
\iota_{k_l}(\mathcal{Y}_{k_l}+B_{q}(R_{j,l})+B_q(\tilde{R}_l))
    \to \mathbf{Y}
\]
in the Hausdorff distance as $l\to +\infty$. 
So the support condition \eqref{eq:support condition of supp gl} of $\hat{g}_{l}$ 
and the induction hypothesis on $\operatorname{supp} \hat{f}_{j,l}$ imply that 
\[
    E\subset \mathbf{Y}.
\]
This relation, combined with \eqref{eq:E plus V equals to E}, implies that 
some affine $\mathbb{T}_{V^\infty}$ is completely contained in $\mathbf{Y}$. 

Note that the space $V^\infty$ 
is not necessarily $D$-invariant. However, by Lemma \ref{lem:replace V by its Dinvariant W}, if we let $V_{j+1}\subset \mathbb{R}^n$ be the rational subspace such that $\mathbb{T}_{V_{j+1}}$ is the minimal $D$-invariant subtorus containing $\mathbb{T}_{V^\infty}$, we know some affine $\mathbb{T}_{V_{j+1}}$ is also contained 
in $\mathbf{Y}$. This $V_{j+1}$ is exactly the next subspace 
along the desired subspace chain in the inductive assumption. 
% \textbf{\textit{Here write out $V_{j+1}:=\bigoplus_{\alpha=1}^s\pi_{E_{\alpha}}(V^{\infty})$ explicitly may be a better choice?}}

To complete the induction step, it remains to construct the next sequence of functions $f_{j+1,\nu}:G_{\tilde{k}_\nu}\to \mathbb{C}$ along some new integer sequence $\{\tilde{k}_\nu\}_{\nu\geq 1}$
increasing to infinity. We remark that the fact that $V^\infty$ may not equal $V_{j+1}$ is somewhat bothersome and causes a technical difficulty.
To highlight the main strategy of the proof without obscuring it with technicalities, we divide our argument into two steps. We shall first present the construction of $f_{j+1,\nu}$ under the simplifying assumption that $V_{j+1} = V^\infty$, which captures the core idea. Afterwards, we will address the general case $V_{j+1} \neq V^\infty$ by introducing a necessary technical modification. 

% \textbf{\textit{Maybe too long for me (8 lines), if write out $V_{j+1}$ explicitly, we can reduce this part into 4-5 lines}}

\textbf{Step 1: The simplified case $V_{j+1} = V^\infty$.} 
Assuming $V_{j+1} = V^\infty$, to construct $f_{j+1,l}$, we simply pick $c_{j+1,l}\in G_{k_l}$ such that 
$g_{l}$ does not vanish identically on $c_{j+1,l}+\Lambda_{W_{j+1},k_l}$, where $W_{j+1}\subset \mathbb{R}^n$ 
is the orthogonal complement of $V_{j+1}$. And we define $\tilde{k}_l=k_l$ as the newly extracted subsequence.  We then define 
\[
    f_{j+1,l}=\mathds{1}_{\Lambda_{W_{j+1},k_l}+c_{j+1,l}}g_{l}.
\]
Since the Fourier transform of any indicator function of a $\Lambda_{W_{j+1},k_l}$-coset is supported in 
$\Lambda_{V_{j+1},k_l}$, we obtain 
\[
    \operatorname{supp} \hat{f}_{j+1,l}
        \subset \operatorname{supp} \hat{g}_{l}+\Lambda_{V_{j+1},k_l}.
\]
Notice that by \eqref{eq:auxilary formula 2 in induction proof}, the fact that $\iota_{k_l}(\Lambda_{V_j,k_l})\to \mathbb{T}_{V_j}$ proved in Example \ref{exa:D invariant lattice converges to subtorus}, and the equality $F=\mathbb{T}_{V_{j+1}}$ in this case, 
the subtorus $\mathbb{T}_{V_{j+1}}$ is contained in an $o(1)$-neighborhood of $\iota_{k_l}(\Lambda_{V_j,k_l}+\mathbb{Z}u_{l})$ as $l\to +\infty$. Pulling back by $\iota_{k_l}$ in view of remark \ref{rmk:Role of q size}, we can find $R'_{l}=o(M_n^{k_l})$ such that 
\begin{equation}\label{eq:the relation Lambdaj+1 and Lambdaj and ul}
    \Lambda_{V_{j+1},k_l}\subset \Lambda_{V_j,k_l}+\mathbb{Z}u_{l}+B_q(R'_{l}).
\end{equation}
% \textbf{\textit{This estimate $R_l'$ can or should be expanded in more detail? Or at least write down what is the explicit form of $R_l'$, it is $R_l'=M_n^{k_l}\max_i d_{\mathrm{H}}(\iota_{k_l}(S_l),\mathbb{T}_{V_{j+1}})^{1/q_i}$}}

Therefore, we deduce that
\[
    \begin{aligned}
    \operatorname{supp} \hat{f}_{j+1,l}&\subset \operatorname{supp}\hat{g}_{l}+\Lambda_{V_{j+1},k_l}\\
    &\subset \operatorname{supp}\hat{g}_{l}+\Lambda_{V_j,k_l}+\mathbb{Z}u_{l}+B_q(R'_{l})\\
        &\subset \operatorname{supp} \hat{g}_{l}+B_q(R'_l)
        &&\text{(by \eqref{eq:auxilary formula 1 in induction proof})} \\
        &\subset \operatorname{supp} \hat{f}_{j,l}+B_q(\tilde{R}_{l})+B_q(R'_{l})
        &&\text{(by \eqref{eq:support condition of supp gl})}\\
        &\subset \mathcal{Y}_{k_l}+B_q(\tilde{R}_{l})+B_q(R_{j,l})+B_q(R'_{l})
        &&\text{(by induction assumption on $\hat{f}_{j,l}$)} \\
        &\subset \mathcal{Y}_{k_l}+B_q(R_{j+1,l}),
    \end{aligned}
\]
where in the last step we set $R_{j+1,l}=C_q(\tilde{R}_{l}+R_{j,l}+R'_{l})$ 
for some structural constant $C_q$ depending on $q$.
Since $R_{j+1,l}=o(M_n^{k_l})$, 
both $\operatorname{supp} f_{j+1,l}$ and $\operatorname{supp} \hat{f}_{j+1,l}$ satisfy the 
inductive requirements. This completes the induction step, provided the case $V_{j+1} = V^\infty$.

\textbf{Step 2: The general case $V_{j+1} \neq V^\infty$.} 
We now turn to the general setting. When $V_{j+1} \neq V^\infty$, the previous argument encounters a difficulty because we do not have the inclusion relation \eqref{eq:the relation Lambdaj+1 and Lambdaj and ul}. 
To overcome this, we employ a technical trick based on the self-similarity of Cantor sets to exploit the fact that 
\begin{equation}\label{eq:Dnu TVinfty tends to TVj+1}
    D^\nu \mathbb{T}_{V^\infty}\to \mathbb{T}_{V_{j+1}},\quad \text{as } \nu\to+\infty,
\end{equation}
which is guaranteed by Proposition \ref{prop:DkV will tends to Dinvariant W in limit}.

\vspace{1\baselineskip}
\noindent
\textbf{The Self-Similarity Trick.}
Recall that the limiting Cantor sets exhibit self-similarity: for any $k_1,k_2\in \mathbb{N}^*$, we have
\begin{equation}\label{eq:self-similarity of Cantor set Xk1k2}
    \mathcal{X}_{k_1+k_2}
    =\bigsqcup_{a\in\mathcal{X}_{k_2}}
          \bigl(a+D^{k_2}\mathcal{X}_{k_1}\bigr).
\end{equation}
% \textbf{\textit{Here is a tiny technical thing $\mathcal{X}_{k_2}\subset G_{k_2}$ and $\mathcal{X}_{k_1+k_2}\subset G_{k_1+k_2}$ so here we need to choose a lift put $a\in\mathcal{X}_{k_2}$ back to $\mathcal{X}_{k_1+k_2}$ maybe a 1-line adjustment is OK.}}
Given a function $g:G_{k_1+k_2}\to \mathbb{C}$, we can define a new function $\tilde{g}:G_{k_1}\to \mathbb{C}$ 
by setting
\[
    \tilde{g}(x):=g(a+D^{k_2}x),\quad x\in G_{k_1},
\]
for any fixed $a\in G_{k_2}$.
Let $\pi$ be the natural projection map
\begin{equation}\label{eq:Definition of the natural projection k1k2 to k1}
    \begin{aligned}
    &\pi:G_{k_1+k_2}=\mathbb{Z}^n/D^{k_1+k_2}\mathbb{Z}^n
    \to \mathbb{Z}^n/D^{k_1}\mathbb{Z}^n=G_{k_1}\\
     &\pi(x+D^{k_1+k_2}\mathbb{Z}^n):=x+D^{k_1}\mathbb{Z}^n.
    \end{aligned}
\end{equation}
Then the Fourier support satisfies 
\begin{equation}\label{eq:Relation Fourier transform of g in terms of self-similarity}
    \operatorname{supp} \hat{\tilde{g}}\subset \pi(\operatorname{supp} \hat{g}).
\end{equation}
Indeed, we recall Lemma \ref{lem:Fourir support Relation via embedding}. In our case the map $\varphi:G_{k_1}\to G_{k_1+k_2}$ is given as $\varphi(x)=D^{k_2}x$, and the dual map 
\[
    \begin{aligned}
        \hat{\varphi}:G_{k_1+k_2}=\hat{G}_{k_1+k_2}\to \hat{G}_{k_1}=G_{k_1}
    \end{aligned}
\]
is exactly given by $\hat{\varphi}=\pi$, thus \eqref{eq:Relation Fourier transform of g in terms of self-similarity} follows.
Moreover, this operation ensures that after pushing forward using the map $\iota$, we obtain the key rescaling formula:
\begin{equation}\label{eq:the key rescale formula}
    \iota_{k_1}\circ \pi = D^{k_2}\circ \iota_{k_1+k_2}.
\end{equation}
The emergence of the factor $D^{k_2}$ is exactly what we need to utilize \eqref{eq:Dnu TVinfty tends to TVj+1}.
\vspace{1\baselineskip}

Now, applying this trick, for each integer $\nu \in \mathbb{N}^*$, we shall choose an appropriate index $l_\nu \in \mathbb{Z}_{\geq 1}$. We then set $K_\nu:=k_{l_\nu}$, define the
new sequence $\tilde{k}_\nu := K_\nu - \nu$, and modify 
the function $g$, by defining a new function $\tilde{g}_\nu:G_{\tilde{k}_\nu}\to \mathbb{C}$ as
\[
    \tilde{g}_\nu(x):=g_{l_\nu}(a_\nu+D^\nu x),\quad x\in G_{\tilde{k}_\nu},
\]
where $a_\nu\in G_{\nu}$ is chosen such that $\tilde{g}_\nu$ is not identically zero (which is possible since $g_{l_\nu}$ is non-zero). We note since $\operatorname{supp} g_{l_\nu}\subset \operatorname{supp} f_{j,l_\nu}\subset \mathcal{X}_{K_\nu}$, the self-similarity \eqref{eq:self-similarity of Cantor set Xk1k2} of Cantor sets $\mathcal{X}_{K_\nu}$ implies that $\operatorname{supp} \tilde{g}_\nu\subset \mathcal{X}_{\tilde{k}_\nu}$.
Let $\pi_\nu$ be the projection from $G_{K_\nu}$ to $G_{\tilde{k}_\nu}$, as the definition in \eqref{eq:Definition of the natural projection k1k2 to k1}. By \eqref{eq:Relation Fourier transform of g in terms of self-similarity}, we have
\begin{equation}\label{eq:Auxilary formula for hattildeglnu}
    \operatorname{supp} \hat{\tilde{g}}_\nu\subset \pi_{\nu}(\operatorname{supp} \hat{g}_{l_\nu}).
\end{equation}
Since $\operatorname{supp} \hat{g}_{l_\nu}$ is invariant under translations by $\Lambda_{V_j,K_\nu}+\mathbb{Z}u_{l_\nu}$ as in \eqref{eq:auxilary formula 1 in induction proof}, we obtain 
\begin{equation}\label{eq:Auxilary formula for pinu supp hatglnu}
    \pi_{\nu}(\operatorname{supp} \hat{g}_{l_\nu}) =  
    \pi_{\nu}(\operatorname{supp} \hat{g}_{l_\nu})+\pi_\nu(\Lambda_{V_j,K_\nu}+\mathbb{Z}u_{l_\nu}).
\end{equation}

Our goal is to choose $l_\nu$ and the related $K_\nu$ large enough (i.e., $K_\nu \gg \nu$) such that two conditions hold:
\begin{itemize}
    \item The sequence of new scales $\{\tilde{k}_\nu\}_{\nu=1}^\infty$ is strictly increasing and tends to infinity.
    \item There exists an error term $\rho_\nu=o(M_n^{\tilde{k}_\nu})$ such that the following modified inclusion analogous to \eqref{eq:the relation Lambdaj+1 and Lambdaj and ul} holds:
    \begin{equation}\label{eq:first restriction of lnu}
        \Lambda_{V_{j+1},\tilde{k}_\nu}\subset \pi_{\nu}(\Lambda_{V_j,K_\nu}+\mathbb{Z}u_{l_\nu})+B_q(\rho_\nu).
    \end{equation}
\end{itemize}

Assuming these restrictions are met, we can define the required function $f_{j+1,\nu}:G_{\tilde{k}_\nu}\to \mathbb{C}$ by restricting $\tilde{g}_\nu$ to an appropriate $\Lambda_{W_{j+1},\tilde{k}_\nu}$-coset, exactly as in Step 1 .
% \textbf{\textit{Remark: A good idea is to write down $f_{j+1,\nu}$ explicitly.}}
The Fourier support then satisfies:
\[
    \begin{aligned}
    \operatorname{supp} \hat{f}_{j+1,\nu}&\subset \operatorname{supp}\hat{\tilde{g}}_{\nu}+\Lambda_{V_{j+1},\tilde{k}_\nu}\\
    &\subset \pi_\nu(\operatorname{supp} \hat{g}_{l_\nu})+\pi_{\nu}(\Lambda_{V_j,K_\nu}+\mathbb{Z}u_{l_\nu})+B_q(\rho_\nu)\\
        &\subset \pi_\nu(\operatorname{supp} \hat{g}_{l_\nu})+B_q(\rho_\nu)
        &&\text{(by \eqref{eq:Auxilary formula for pinu supp hatglnu})} \\
        &\subset \pi_\nu(\operatorname{supp} \hat{f}_{j,l_\nu})+B_q(\tilde{R}_{l_\nu})+B_q(\rho_\nu)
        &&\text{(by \eqref{eq:support condition of supp gl})}\\
        &\subset \pi_\nu(\mathcal{Y}_{K_\nu})+B_q(\tilde{R}_{l_\nu})+B_q(R_{j,l_\nu})+B_q(\rho_\nu)
        &&\text{(by induction on $\hat{f}_{j,l}$)} \\
        &\subset \mathcal{Y}_{\tilde{k}_\nu}+B_q(R_{j+1,\nu}),
    \end{aligned}
\]
where in the last step we used the self-similarity projection $\pi_\nu(\mathcal{Y}_{K_\nu}) \subset \mathcal{Y}_{\tilde{k}_\nu}$, and we defined $R_{j+1,\nu}=C_q(\tilde{R}_{l_\nu}+R_{j,l_\nu}+\rho_\nu)$ for some structural constant $C_q$. For the induction to close, we need $R_{j+1,\nu} = o(M_n^{\tilde{k}_\nu})$, which imposes our final restriction on the choice of $K_\nu$:
\begin{equation}\label{eq:second restricition on lnu}
    \tilde{R}_{l_\nu}+R_{j,l_\nu}+\rho_\nu=o(M_n^{\tilde{k}_\nu}).
\end{equation}

It remains to verify that we can indeed pick $l_\nu$ and the related $K_\nu$ large enough to satisfy \eqref{eq:first restriction of lnu} and \eqref{eq:second restricition on lnu}. Pushing forward to $\mathbb{T}^n$ in view of remark \ref{rmk:Role of q size} by the map $\iota_{\tilde{k}_\nu}$, by \eqref{eq:the key rescale formula}, the condition \eqref{eq:first restriction of lnu} follows if we show that $\mathbb{T}_{V_{j+1}}$ is contained in a $o(1)$-neighborhood of $D^{\nu}(\iota_{K_\nu}(\Lambda_{V_j,K_\nu}+\mathbb{Z}u_{l_\nu}))$. 
Using the Hausdorff distance $d_{\text{H}}$, we estimate:
\[
    \begin{aligned}
        &d_{\text{H}}\bigl(\mathbb{T}_{V_{j+1}}, D^\nu(\iota_{K_\nu}(\Lambda_{V_j,K_\nu}+\mathbb{Z}u_{l_\nu}))\bigr)\\
    &\leq d_{\text{H}}(\mathbb{T}_{V_{j+1}},D^\nu \mathbb{T}_{V^\infty})
    + M_1^\nu d_{\text{H}}(\mathbb{T}_{V^\infty},\iota_{K_\nu}(\Lambda_{V_j,K_\nu}+\mathbb{Z}u_{l_\nu})).
    \end{aligned}
\]
The first term on the RHS converges to zero as $\nu\to+\infty$. By combining Lemma \ref{lem:Auxilary lemma in the sufficiency proof} and Example \ref{exa:D invariant lattice converges to subtorus}, the sequence inside the second term is arbitrarily close to $\mathbb{T}_{V^\infty}$ as we choose $K_\nu\in \{k_l\}_{l\geq 1}$ sufficiently large. Thus, we can choose $K_\nu$ sufficiently large such that 
\[
    d_{\text{H}}(\mathbb{T}_{V^\infty},\iota_{K_\nu}(\Lambda_{V_j,K_\nu}+\mathbb{Z}u_{l_\nu}))\leq \frac{1}{\nu M_1^\nu}.
\]
Meanwhile, for \eqref{eq:second restricition on lnu}, we rewrite the error ratio as:
\[
    \frac{\tilde{R}_{l_\nu}+R_{j,l_\nu}}{M_n^{\tilde{k}_\nu}}=
    \frac{\tilde{R}_{l_\nu}+R_{j,l_\nu}}{M_n^{K_\nu}}M_n^{\nu}.
\]
Since $\tilde{R}_{l_\nu}+R_{j,l_\nu}$ is of $o(M_n^{K_\nu})$ by our induction hypothesis and \eqref{eq:estimate for q norm of uj+1k}, we can further enforce $K_\nu\in \{k_l\}_{l\geq 1}$ to be large enough such that this error ratio is bounded by $\frac{1}{\nu}$. 

% \textbf{\textit{Comment: The last argument has not yet controlled
% the error term $\rho_\nu$.
% Please define
% $\delta_\nu:=
% d_H(\mathbb T_{V_{j+1}},D^\nu\mathbb T_{V^\infty})
% +1/\nu$,
% so that $\delta_\nu\to0$ and
% $d_H(\mathbb T_{V_{j+1}},
% \iota_{\tilde k_\nu}
% (\pi_\nu(\Lambda_{V_j,K_\nu}+\mathbb Zu_{l_\nu})))
% \le\delta_\nu$.
% The anisotropic distance-to-radius estimate then allows
% $\rho_\nu:=
% M_n^{\tilde k_\nu}\max_i\delta_\nu^{1/q_i}$.
% This proves the lattice inclusion
% \eqref{eq:first restriction of lnu} and gives
% $\rho_\nu=o(M_n^{\tilde k_\nu})$.
% Together with the existing estimate, we obtain
% $(\widetilde R_{l_\nu}+R_{j,l_\nu}+\rho_\nu)/
% M_n^{\tilde k_\nu}
% \le1/\nu+\max_i\delta_\nu^{1/q_i}\to0$,
% which proves \eqref{eq:second restricition on lnu}.}}

% \textbf{\textit{Above is the remark generated by AI and the key part is write $\rho_v$ explicitly and show the step from $d_{\mathrm{H}}(\mathbb{T}_{V_{j+1}},\iota_{\tilde{k}_v}(\pi_{v}(S_{l_v})))\leq\delta_v$ to construct the $\rho_v$ explicitly.}}

Therefore, both \eqref{eq:first restriction of lnu} and \eqref{eq:second restricition on lnu} hold, completing the induction step.

\vspace{1\baselineskip}

Now we know how to proceed induction. We note that since $V_j$ is strictly smaller than $V_{j+1}$, proceeding at most $n$ steps we will arrive at the case that $\mathbb{T}_{V_j}$ equals to $\mathbb{T}^n$. This leads to a contradiction, and completes the proof of sufficiency of the No-Orthogonality condition.

\subsection{Necessity of the No-Orthogonality condition}

Suppose the No-Orthogonality condition fails. The argument following Lemma \ref{lem:replace V by its Dinvariant W} implies that we can find a $D$-invariant subtorus $\mathbb{T}_W$, its orthogonal complement $\mathbb{T}_V$, and points $\mathbf{p},\mathbf{q}\in \mathbb{T}^n$ such that
\[
    \mathbf{p}+\mathbb{T}_V\subset \mathbf{X},\quad \mathbf{q}+\mathbb{T}_W\subset \mathbf{Y}.
\]
We shall construct for each $k\in \mathbb{N}_*$ a function $f_k:G_k\to \mathbb{C}$ such that $\operatorname{supp} f_k\subset \mathcal{X}_k$ and $\operatorname{supp} \hat{f}_k\subset \mathcal{Y}_k$, 
, which will yield the desired contradiction.

% \textbf{\textit{Remark: Here $\mathbf{X},\mathbf{Y}\subset\mathbb{T}^n$ and $\supp f_k,\supp\hat{f}_k\subset G_k$}, $\mathbf{X},\mathbf{Y}$ should be changed to $\mathcal{X}_k,\mathcal{Y}_k$}

We want to find $a_k,b_k\in G_k$ for each $k$, so that 
\begin{equation}\label{eq:existence of coset contained in Cantor set}
    a_k+\Lambda_{V,k}\subset \mathcal{X}_k, \quad b_k+\Lambda_{W,k}\subset \mathcal{Y}_k
\end{equation}
Once established, we can simply define 
\[
    f_k(x)= \mathds{1}_{a_k+\Lambda_{V,k}}(x)
    \exp(2\pi i\langle x,D^{-k}b_k\rangle)
\]
We recall by example \ref{exp:Indicator function of coset} the Fourier transform of indicator function 
of the set $a_k+\Lambda_{V,k}$ is supported in $\Lambda_{W,k}$, and the frequency modification $\exp(2\pi i\langle x,D^{-k}b_k\rangle)$ translates the Fourier support to the set $b_k+\Lambda_{W,k}$. Thus $f_k$ is as desired.

It remains to show \eqref{eq:existence of coset contained in Cantor set}, and we only do so for $\mathcal{X}_k$, since the argument for $\mathcal{Y}_y$ is the same. 
% \textbf{\textit{$\mathbf{X},\mathbf{Y}$ should be changed to 
% $\mathcal{X}_k$, $\mathcal{Y}_k$ for all $k$ as above}} 
Define $s_k:=\max_{c_k\in G_k} |\mathcal{X}_k\cap (c_k+\Lambda_{V,k})|$ for all $k\in \mathbb{N}^*$. We will show that 
\begin{equation}\label{eq:estimate for sk in necessity proof}
    s_k\geq 5^{-n}|\Lambda_{V,k}|,\quad \forall k\in \mathbb{N}^*.
\end{equation}
Combining with Remark \ref{rmk:after lemma affine torous counting}, this estimate will imply that $s_k=|\Lambda_{V,k}|$ for all $k\in \mathbb{N}^*$ and complete the proof, through argue by contradiction. 

% \textbf{\textit{Maybe write how to get $s_k=|\Lambda_{V,k}|$ explicitly is much better.}}

We view $\mathbf{p}$ is an element in $ [0,1)^n\subset \mathbb{R}^n$. We can always choose $p_k\in \mathbb{Z}^n$ so that $||p_k-D^k\mathbf{p}||_{l^\infty(\mathbb{R}^n)}\leq 1$, and 
$p_k$ can be also regarded as an element in $G_k$.
The key observation is that in $G_k$ we have
\begin{equation}\label{eq:key observation in establish estimate for sk}
    p_k+\Lambda_{V,k}\subset \mathcal{X}_k+\{-2,-1,0,1,2\}^n
\end{equation}
Actually, pushing forward by $\iota_k$ into torus we have
\[
    \begin{aligned}
    \iota_k(p_k+\Lambda_{V,k})
    &\subset \mathbf{p}+\mathbb{T}_V+\prod_{j=1}^n[-M_j^{-k},M_j^{-k}]\\
    &\subset \mathbf{X}+\prod_{j=1}^n[-M_j^{-k},M_j^{-k}]\\
    &\subset \iota_k(\mathcal{X}_k)+\prod_{j=1}^n[-2M_j^{-k},2M_j^{-k}],
    \end{aligned}
\]
where in the last inclusion relation we use the fact that 
\[
    \mathbf{X}\subset \iota_k(\mathcal{X}_k)+\prod_{j=1}^n[-M_j^{-k},M_j^{-k}].
\]
Pull back to $G_k$, we obtain \eqref{eq:key observation in establish estimate for sk}.

From \eqref{eq:key observation in establish estimate for sk}, we have
\[
    \Lambda_{V,k}\subset \bigcup_{a\in 
    \{-2,-1,0,1,2\}^n } (\mathcal{X}_k-p_k+a)\cap \Lambda_{V,k}.
\]
By definition of $s_k$ we then have
\[
    |\Lambda_{V,k}|\leq \sum_{a\in 
    \{-2,-1,0,1,2\}^n} \left|(\mathcal{X}_k-p_k+a)\cap \Lambda_{V,k}\right|\leq 5^ns_k,
\]
thus \eqref{eq:estimate for sk in necessity proof} follows. This completes the proof.

% \subsection{Necessity of the No-Orthogonality condition}

% Suppose the the No Orthogonality condition fails, then the argument after Lemma  \ref{lem:replace V by its Dinvariant W} implies that, we can find a $D$-invariant subtorus $\mathbb{T}_V$, and let $\mathbb{T}_W$ be its orthogonal complement, and some $\mathbf{p},\mathbf{q}\in \mathbb{T}^n$ so that
% \[
%     \mathbf{p}+\mathbb{T}_V\subset \mathbf{Y},\quad \mathbf{q}+\mathbb{T}_W\subset \mathbf{Y}
% \]
% We shall construct for each $k\in \mathbb{N}_*$ a function $f_k:G_k\to \mathbb{C}$ with $\operatorname{supp} f_k\subset \mathbf{X}$ and $\operatorname{supp} f\subset \mathbf{Y}$.

\section{Application to Open quantum baker's map}

We first define the open quantum baker's map in higher dimensions. 
The formulation follows from \cite[Section 1.4]{Cohendiscrete} and \cite[Section 1.1]{jin2026anisotropic}.
Recall integers $M_1\geq M_2\cdots \geq M_n\geq 2$ and the matrix $D=\operatorname{diag}(M_1,M_2,\cdots M_n)$. Let $\mathcal{A}\subset \prod_{j=1}^n \{0, 1, \dots, M_j - 1\}$ be the alphabet.

Given a fixed cutoff function $\chi\in C_c^\infty((0,1)^n;[0,1])$, we 
can view $\chi$ as a function on $\mathbb{T}^n=\mathbb{R}^n/\mathbb{Z}^n$ by embedding $(0,1)^n$ into $\mathbb{T}^n$. We then define its discretization $\chi_{k}$ as a function on $G_k$ by
\[
    \chi_{k}(x)=
    \chi\left(D^{-k}x\right),
    \quad x\in G_k.
\]
We also use the notation $\chi_k^\mathcal{F}$ to represent the operator
\[
\chi_k^\mathcal{F}:=\mathcal{F}_{G_k}^*\chi_k\mathcal{F}_{G_k}
\]
Note we will also use the same notation for any function (not necessarily continuous) from $\mathbb{T}^n$ to $[0,1]$.
Then the (anisotropic) quantum open baker's map $\mathbf{B}_{k}$ is an operator on $\ell^2(G_k)$ defined by
\begin{equation}\label{eq:BN}
       \mathbf{B}_{k}:=\sum_{a\in \mathcal{A}} \mathbf{B}_{k}^{a}, \qquad
        \mathbf{B}_{k}^{a}:=\mathcal{F}_{G_{k}}^*\, \Pi_{k,a}^*
        \chi_{k-1} \,\mathcal{F}_{G_{k-1}} \, 
        \chi_{k-1}\, \Pi_{k,a} ,
\end{equation}
where the $*$ notation means the adjoint of a operator, and the projection operator $\Pi_{k,a} : \ell^2(G_k) \to \ell^2(G_{k-1})$ is defined as follows. Under the identification 
\[
    G_k \simeq \prod_{j=1}^n \left\{0, 1, \dots, M_j^k - 1\right\},
\]
we define
\[  
    \Pi_{k,a}u(x) = u\left(x + D^{k-1}a\right), \qquad x\in \prod_{j=1}^n \left\{0, 1, \dots, M_j^{k-1} - 1\right\}.
\]
% \textbf{\textit{maybe $\mathcal{F}_{G_k}$ $\mathcal{F}_{G_k}^*$ and $\Pi_{k,a}^*$ need a one line definition to clarify.}}
The quantum map $\mathbf{B}_k^a$ corresponds to the following operator $\mathcal{U}^a_k$ on $L^2(\mathbb{R}^n)$:
\[
    \mathcal{U}^a_ku(x) = |\det D|^{k+\frac{1}{2}} \int e^{2\pi i (\langle x+a-Dy, D^k\xi \rangle + \langle x, D^{k-1} a \rangle)} \chi(D\xi) \chi(Dy-a) u(y) \, dy d\xi, \quad x \in \mathbb{R}^n.
\]

% \textbf{\textit{Here $\langle x,D^ka\rangle$ should be $\langle x,D^{k-1}a\rangle$ and $\frac{\sqrt{\det|D|}}{|\det D|^k}$ should be $|\det D|^{k+\frac{1}{2}}$}}
To express this operator semiclassically, we recall that $q = (q_1, \dots, q_n)$ is defined as 
\[
    q_j = \frac{\log M_j}{\log M_n}.
\]
Thus, if we set $h = M_n^{-k}$, the operator $\mathcal{U}^a_k$ can be viewed as an \textit{anisotropic quantization} of the classical map $\kappa_a$, which is a symplectic relation on $(\mathbb{T}^n)^2$ given by
\[
    \kappa_a: \prod_{j=1}^n \left(\frac{a_j}{M_j}, \frac{a_j+1}{M_j}\right) \times \mathbb{T}^n \ni (\mathbf{x}, \mathbf{y}) \mapsto \left(D\mathbf{x}-a, D^{-1}(\mathbf{y}+a)\right) \in (\mathbb{T}^n)^2, \qquad a \in \mathcal{A}. 
\]
This anisotropic quantization means that in each $(x_j, \xi_j)$ phase space plane, the effective Planck constant---representing the smallest observable scale---is given by $h^{q_j}$. 
In the case where all $M_j$ are equal (that is, all $q_j=1$), the operator $\mathcal{U}_k^a$ reduces to the usual semiclassical Fourier integral operator associated with the classical map $\kappa_a$; see, e.g., \cite{Alexandrova_2008} for the relevant definitions.

Since $\mathbf{B}_k$ is a summation of all $\mathbf{B}_k^a$, we thus define the \textit{expanding relation} $\Phi$ as 
\begin{align*}%\label{eq:Phi}
    \Phi: \ \bigcup_{\mathbf{a}=(a_1,a_2\cdots a_n)\in \mathcal{A}} \prod_{j=1}^n \left(\frac{a_j}{M_j}, \frac{a_j+1}{M_j}\right)
    &\longrightarrow (0,1)^2 \nonumber\\[3pt]
    (x_1,x_2\dots x_n)\in\prod_{j=1}^n \left(\frac{a_j}{M_j}, \frac{a_j+1}{M_j}\right)
    &\longmapsto (M_1x_1-a_1,M_2x_2-a_2,\dots M_nx_n-a_n).
\end{align*}

We note that there are no interactions between the projection operators $\Pi_{k,a}$ for distinct $a$, we have the bound
\[
\|\mathbf{B}_{k}\|_{\ell^2\to \ell^2}\leq 1.
\]
Consequently, the \emph{spectrum} $\operatorname{Sp}(\mathbf{B}_{k})$ is contained in the unit disk.

A standard application of our fractal uncertainty for discrete Cantor set is establishing the  spectral gap for the anisotropic quantum open baker's map, as the following.

\begin{theorem}[Spectral gap]\label{thm:spectralgap}
    Consider the limiting Cantor set $\mathbf{X}\subset \mathbb{T}^n$ generated by the alphabet $\mathcal{A}$. Suppose 
    the pair $(\mathbf{X},\mathbf{X})$ satisfies the No-orthogonality condition. Then there exists some $\beta>0$ such that
    \begin{equation}\label{eq:spectralgap}
        \limsup_{k\to \infty} \max\{|\lambda|:\lambda\in \operatorname{Sp}(\mathbf{B}_{k})\} \le M_n^{-\beta},
    \end{equation}
    where $\mathbf{B}_{k}$ is the quantum open baker's map defined in \eqref{eq:BN}. 
\end{theorem}

The proof follows the basic strategies of \cite{dyatlov2017resonances}, \cite{Cohendiscrete}, \cite{jin2026anisotropic}. We give a sketch here, 
and refer the reader to \cite[Section 2]{jin2026anisotropic} for details.

\begin{definition} 
For two points $\mathbf x=(x_1, x_2\dots x_n),\, \mathbf x'=(x_1', x_2',\dots x_n')\in \mathbb T^n$ ,  we introduce the \emph{$q$-distance on $\mathbb{T}^n$}: 
\[
  d_{q,\mathbb{T}^n}(\mathbf x,\mathbf x') := \max_{j=1}^n d_{\mathbb{T}}(x_j,x_j')^{1/q_j}
\] 
where $d_{\mathbb{T}}$ is the metric on $\mathbb T$ defined by
\[
d_{\mathbb{T}}(x,x'):=\min_{a\in \mathbb{Z}} |x-x'-a|, \quad x,x'\in \mathbb T.
\]
We also adopt the following notation of distance between two closed sets $A,B\subset \mathbb{T}^n$
\[
    d_{q,\mathbb{T}^n}(A,B)=\inf_{\mathbf{x}\in A,\mathbf{y}\in B} d_{q,\mathbb{T}^n}(x,y).
\]
\end{definition}

The $q$-distance is a true distance by the trivial inequality $(a+b)^{\alpha}\leq a^\alpha+b^\alpha$ for all $a,b>0$ and $\alpha\in (0,1)$.
The following proposition allows us to evolve up to 
almost twice the \textit{Ehrenfest time}, see \cite[Proposition 2.4]{dyatlov2017resonances} for an interpretation.
% \textbf{\textit{Here we need to define $d_q(A,B):=\inf_{x\in A,y\in B}d_q(x,y)$ as a suppliment}}
\begin{proposition}[Long-time propagation]\label{prop:Propagation of singularities for long times}
Assume that $\varphi, \psi : \mathbb T^n \to [0, 1]$ and integer $\tilde{k} \in [1, k]$, satisfy that there exist constants $c > 0$ and $0 \le \rho < 1$ such that
\begin{equation}\label{eq:2.18 in Dyatlov jin}
    d_{q,\mathbb{T}^n}(\operatorname{supp}\psi, \Phi^{-\tilde{k}}
    (\operatorname{supp}\varphi)) \ge cM_n^{-k\rho}.
\end{equation}
Then for any $N\in \mathbb{N}^*$ we have
\begin{align}
    \|\varphi_{k}\mathbf{B}_k^{\tilde{k}}\psi_{k}\|_{{\ell^2 (G_k)} \to {\ell^2 (G_k)} } &= \mathcal{O}_N(M_n^{-kN}),
     \label{eq:2.19 in Dyatlov jin} \\
    \|\psi_{k}^{\mathcal{F}}\mathbf{B}_k^{\tilde{k}}\varphi_{k}^{\mathcal{F}}\|_{{\ell^2 (G_k)} \to {\ell^2 (G_k)} } &= 
    \mathcal{O}_N(M_n^{-kN}),
    \label{eq:2.20 in Dyatlov jin}
\end{align}
where the implicit constants in $\mathcal{O}_N(M_n^{-kN})$ depends on $c,\rho$ and $N$.
\end{proposition}
\begin{proof}
    The argument follows verbatim from 
    \cite[Proposition 2.6, Lemma 2.7, Proposition 2.8]{jin2026anisotropic}.
\end{proof}
% \textbf{\textit{Here  $M_n^{-k(1-\rho)}$ should be changed to $M_n^{k(1-\rho)}$}}

Fix an integer $k\gg 1$ and a parameter $\rho\in(0,1)$. Let
%\begin{equation}
  \[  \tilde{k} := \lceil \rho k \rceil \in \{1, \dots, k\}.\]
%\end{equation}
Recall the discrete Cantor set $\mathcal{X}_k$ defined by 
\[
    \mathcal{X}_k=\left\{\sum_{j=0}^{k-1} D^ja_j:a_j\in\mathcal{A}\right\}\subset 
    G_k \simeq \prod_{j=1}^n \left\{0, 1, \dots, M_j^k - 1\right\},
\]
we also define
%\begin{equation}
\[ \mathcal{X}_\rho := \bigcup_{\mathbf m}\{\mathcal{X}_k + \mathbf m: \mathbf m=(m_1, m_2\dots m_n) \in \mathbb{Z}^n, |\mathbf m|_q\leq 2M_n^{k(1-\rho)}\}
    \subset G_k,\]
%\end{equation}
where addition $+$ is carried out in the group $G_k$, and $|\mathbf m|_q$ is the $q$-size defined in Definition \ref{def:qball and n tuple}. 
For the same reason as \cite[(2.20)]{jin2026anisotropic}, we have the following implication
\[
    \begin{aligned}
        &(l_1,l_2,\cdots ,l_m)\in G_k,\quad d_{q,\mathbb{T}^n}\left(\left(\frac{l_1}{M_1^k},\frac{l_2}{M_2^k},\cdots,\frac{l_m}{M_m^k}\right),\Phi^{-\tilde{k}}([0,1]^n)\right )\leq M_n^{-k\rho}\\
    &\Longrightarrow (l_1,l_2\cdots l_m)\in \mathcal{X}_\rho.
    \end{aligned}
\]
Thus argue as in \cite[Section 2.2]{jin2026anisotropic}, if for some $\beta>0$ and $C>0$
we have uniformly in $k$
\begin{equation}\label{exponent of FUP in the proof of spectral gap}
    \|\mathds{1}_{\mathcal{X}_k} \mathcal{F}_{G_k}\mathds{1}_{\mathcal{X}_k}\|\leq CM_n^{-k\beta},
\end{equation}
then the spectral radius satisfies
\[
\max\{|\lambda|:\lambda\in \operatorname{Sp}(\mathbf{B}_{k})\} \le \max\bigl(M_n^{-\beta}, C^{1/(\rho k)} M_n^{(2-2\rho-\beta)/\rho}\bigr).
\]
This completes the proof of Theorem \ref{thm:spectralgap} with $\beta$ given by the exponent of the discrete FUP as in \eqref{exponent of FUP in the proof of spectral gap}, by letting $k\to +\infty$ and $\rho\to 1$.

\vskip2mm

\appendix

\section{Omitted proof}

In this appendix, we collect the deferred proofs of Proposition~\ref{prop:DkV will tends to Dinvariant W in limit} 
and Lemma~\ref{lem:relative-multiplier} for the sake of completeness.

\subsection{Proof of Proposition~\ref{prop:DkV will tends to Dinvariant W in limit} }\label{subsec:proof of 2.6}
Denote the subgroups by $H_k:=D^k\mathbb{T}_V$ and $H:=\mathbb T_W$,
and let $m_{H_k}$ and $m_H$ be their normalized Haar measures, viewed as probability measures on $\mathbb{T}^n$. 
For a probability measure $\mu$ on $\mathbb T^n$, write
$\widehat\mu(x):=\int_{\mathbb T^n} e^{-2\pi i\langle x,\mathbf p\rangle}\,d\mu(\mathbf p)$ for its Fourier coefficient at $x\in\mathbb Z^n$. 
The well-known \textit{Weyl criterion} gives
$$
m_{H_k}\rightharpoonup m_H
\quad\Longleftrightarrow\quad
\widehat m_{H_k}(x)\longrightarrow\widehat m_H(x)
\quad\text{for every }x\in\mathbb Z^n,
$$
where the weak convergence $\rightharpoonup$ means convergence of the integrals against
every fixed continuous function on $\mathbb T^n$. 
Actually, if $ m_{H_k}(x)\longrightarrow\widehat m_H(x)
$ for every $x\in\mathbb Z^n$, we know 
$$\int Pdm_{H_k}\to\int Pdm_H$$ for any trigonometric polynomial $P$. By Stone-Weierstrass theorem, trigonometric polynomials are dense in $C(\mathbb{T}^n)$ equipped with uniform norm, so $\int fdm_{H_k}\to\int fdm_H$ for any continuous function $f$, means $m_{H_k}\rightharpoonup m_H$.

Therefore, Proposition~\ref{prop:DkV will tends to Dinvariant W in limit}
follows from the following two lemmas:
\begin{lemma}\label{lem:convergence for Fourier series}
    For any $x\in \mathbb{Z}^n$, we have 
    $\hat{m}_{H_k}(x)\to \hat{m}_H(x)$ as $k\to+\infty$.
\end{lemma}
 
\begin{lemma}\label{lem:weak convergence imply Hausdorff convege}
    For the closed subgroups $H_k\subset H$ defined above, if $m_{H_k}\rightharpoonup m_H$, then $H_k\to H$ in Hausdorff topology.
\end{lemma}

\begin{remark}
The criterion above is the measure-theoretic form of Weyl's
equidistribution criterion; see, for example,
\cite[Chapter~4, \S~2]{stein2003fourier}.
Actually, the Weyl equidistribution theorem for a sequence $\{x_j\}_{j=0}^\infty\subset [0,1]$ can be interpreted as the average of the delta measures $\frac{1}{k}\sum_{j=1}^k \delta_{x_j}$ converges to the uniform measure in $[0,1]$.
\end{remark}

\begin{proof}[Proof of Lemma~\ref{lem:convergence for Fourier series}]
    Let $H_0:=\mathbb{T}_V$ and $m_{H_0}$ be the normalized Haar measure on $\mathbb{T}_V$, then we know by the uniqueness of Haar measure, $m_{H_k}$ is the push-forward of $m_{H_0}$ under the map $D^k:\mathbb{T}_V\to D^k\mathbb{T}_V$. 
    Thus we have 
    \[
        \begin{aligned}
        \hat{m}_{H_k}(x)&=\int_{\mathbb{T}^n} e^{-2\pi i \langle x,\mathbf{p}\rangle } dm_{H_k}(\mathbf{p})\\
        &=\int_{\mathbb{T}^n} e^{-2\pi i \langle x,D^k\mathbf{p}\rangle } dm_{H_0}(\mathbf{p})\\
        &=\int_{\mathbb{T}^n} e^{-2\pi i \langle D^kx,\mathbf{p}\rangle } dm_{H_0}(\mathbf{p})
        =\hat{m}_{H_0}(D^kx)=\mathds{1}_{V^\perp}(D^kx)
        \end{aligned}
    \]
    That is 
    \[
        \hat{m}_{H_k}(x) = 
            \begin{cases}
            1, & \text{if } D^kx \perp V, \\
            0, & \text{otherwise}.
            \end{cases}
    \]
    Similarly we know 
    \[
        \hat{m}_{H}(x) = 
            \begin{cases}
            1, & \text{if } x \perp W, \\
            0, & \text{otherwise}.
            \end{cases}
    \]

    Recall by Lemma~\ref{lem:D-invariant hull}, the minimal $D$-invariant subspace $W$ is given by $W=\oplus_{\alpha=1}^s \pi_{E_\alpha}(V)$, 
    where $E_\alpha$ and $\pi_{E_\alpha}$ is defined in Section~\ref{sec:Some notation and basic fact in Linear algebra}.    
    It follows easily that if $x\perp W$, then $D^k x\perp V$ for all $k$ since $\langle D^kx,v\rangle=\langle x,D^kv\rangle$ for all $x\perp W$ and $v\in V$. 

    Conversely, suppose there exists a subsequence $k_l\to +\infty$ so that $\hat{m}_{H_{k_l}}(x)=1$, that is $D^{k_l}x\perp V$. Write $x=\sum_{\alpha=1}^s x_\alpha$ with $x_\alpha\in E_\alpha$ corresponding to the decomposition $\mathbb{R}^n=\oplus_{j=1}^s E_j$, we deduce that 
    \[
        m_1^{k_l}x_1+m_2^{k_l}x_2+\cdots m_{s}^{k_l}x_s\perp V
    \]
    Dividing by $\lambda_1^{k_l}$, since $m_1>m_2\cdots >m_s$, we know $x_1\perp V$ by letting $k_j\to+\infty$ and $V^{\perp}$ is closed. Thus it is reduced to 
    \[
        m_2^{k_l}x_2+\cdots m_{s}^{k_l}x_s\perp V.
    \]
    Repeat the procedure above, we know all $x_\alpha\perp V$ for $j=1,2\cdots s$. This implies that $x\perp W$ since any $w\in W$ can be written as $w=\sum_{\alpha=1}^s\pi_{E_\alpha}(v_\alpha)$ for $v_1,\ldots,v_s\in V$, and $$\langle x, w\rangle=\sum_j\langle x_j,\pi_{E_j}(v_j)\rangle=\sum_j\langle x_j,v_j\rangle=0.$$
\end{proof}
\begin{proof}[Proof of Lemma~\ref{lem:weak convergence imply Hausdorff convege}]
    Since $H_k$ is contained in $H$, the Hausdorff distance between $H_k$ and $H$ is simplified as 
    \[
        d_{\text{H}}(H_k,H)=\sup_{x\in H} d_{\mathbb{T}^n}(x,H_k).
    \]
    Suppose the contradiction, there exist $\varepsilon>0$, a subsequence $k_{\ell}$ and $x_{\ell}\in H$ such that $d(x_{\ell},H_{\ell})\geq \varepsilon$. 
    Passing to a subsequence of $\{x_{\ell}\}$, we can assume $x_{\ell}\to x_0$ as ${\ell}\to\infty$, so for sufficiently large $\ell$ we can assume $d_{\mathbb{T}^n}(x_0,H_{k_{\ell}})\geq \frac{\varepsilon}{2}$.
    Then we can find a continuous function $f$ with $f(x_0)>0$, and $f$ 
    is supported in an $\frac{\varepsilon}{4}$-ball centered at $x$. 
    It is clear that for all $k_{\ell}$
    \[
        \int f(\mathbf{p}) dm_{H_{k_{\ell}}}(\mathbf{p})= 0,    
    \]
    while
    $
        \int f(\mathbf{p})dm_{H}(\mathbf{p})>0,
    $    
    which contradicts with the assumption that $m_{H_k}$ converges weakly to the measure $m_H$.
\end{proof}

\begin{remark}
    As a corollary, we know  
    \[
        \mathds{1}_{H_k^\perp}(x) \text{ converges to } \mathds{1}_{H^\perp}(x) \text{ for every } x\in \mathbb{Z}^n
        \Longrightarrow H_k\to H \text{ in Hausdorff topology}
    \]
    in proof of Lemma~\ref{lem:convergence for Fourier series}. It
    is a special case of \textit{Pontryagin–Chabauty duality}, see
    \cite[Theorem 1.1]{MR2826931}. Here we have given a direct proof in our setting using Fourier coefficients and weak convergence of Haar measures.
\end{remark}

\subsection{Proof of Lemma~\ref{lem:relative-multiplier}}\label{app:relative-multiplier}
In this subsection we give the detailed proof of Lemma~\ref{lem:relative-multiplier}.

We retain the notation from Section \ref{subsec:subspace multiplier lemma}.
Let \(W\neq0\) be a non-empty $D$-invariant rational subspace of $\mathbb{R}^n$, \(W=\oplus_{\alpha=1}^sW_{\alpha}\) and $d_{\alpha}:=\dim W_{\alpha}$ as in Section \ref{sec:Some notation and basic fact in Linear algebra} and write
\[
    m_W:=\min_{\alpha:d_\alpha>0}m_\alpha \qquad  Q_W
    :=
    \sum_{\alpha:d_\alpha>0}
    d_\alpha\frac{\log m_\alpha}{\log m_W}, \qquad \gamma_W
    :=
    \frac{\log M_n}{\log m_W}
    \in(0,1].
\]
For ease of notation, we will write $\gamma=\gamma_W$ in this subsection.
We adopt the matrix notation $D,\tilde{D},B$ from Proposition \ref{prop:equivariant-lattice-model}.
In the sense of Definition \ref{def:qball and n tuple}, recall that $q\in [1,+\infty)^n$ is associated with the $n$-tuple $(M_1,M_2,\dots,M_n)$, and we define $\tilde{q}\in [1,+\infty)^d$ to be associated  
with the $d$-tuple $(\tilde{D}_{11},\tilde{D}_{22},\dots,\tilde{D}_{dd})$
formed by the diagonal entries of the diagonal matrix $\tilde{D}$.

We remark this choice of $\tilde{q}$ is compatible with the fact that we will work in the group $\mathbb{Z}^d/\tilde{D}^k\mathbb{Z}^d$ in the following argument. Furthermore, $m_W$ is the minimum non-zero entry in the diagonal matrix $\tilde{D}$, and $Q_W=\tilde{q}_1+\tilde{q}_2+\cdots \tilde{q}_d$. The awkward exponent $\gamma$ will contribute in 
the transfer from the $d$-tuple $\tilde{q}$ to the ambient $n$-tuple $q$, as explained in the following lemma.

\begin{lemma}\label{lem:interpretation of choice of gammaW}
    For $v\in \mathbb{Z}^d$, we can find $u\in \mathbb{Z}^n$
    with $B^Tu=v$ satisfying the estimate 
    \begin{equation}\label{eq:interpretation of choice of gammaW estimate 1}
        |u|_{q}\leq C(|v|_{\tilde{q}})^{\gamma}
    \end{equation}
    for some constant $C$ depending on $B$ and $q,\tilde{q}$.

    Moreover, for each $v\in \mathbb{R}^d$ there exists a unique $u\in W$ with $B^Tu=v\in \mathbb{R}^d$. Such 
    $u$ satisfies the same estimate
    \begin{equation}\label{eq:interpretation of choice of gammaW estimate 2}
        |u|_{q}\leq C(|v|_{\tilde{q}})^{\gamma}
    \end{equation}
\end{lemma}

\begin{proof}
    We recall Proposition \ref{prop:equivariant-lattice-model}, we can choose integer matrix $P:\mathbb{Z}^n\to \mathbb{Z}^d$ with $PB=\operatorname{I}_{\mathbb{Z}^d}$ and $PD=\tilde{D}P$. We therefore choose $u=P^Tv\in \mathbb{Z}^n$ and then $B^Tu=v$.

    Next we need to estimate the $q$-size of $u$. We recall 
    we can decompose $\mathbb{R}^n$ as the direct sum of the eigenspace $E_\alpha$ corresponding to the matrix $D$, with $D|_{E_\alpha}=m_\alpha \operatorname{I}_{E_\alpha}$. Thus we can decompose $u$ as 
    \[
        u=\sum_{\alpha=1}^s u_\alpha, \quad u_\alpha\in E_\alpha.
    \]
    Similarly we can decompose $\mathbb{R}^d=\oplus_{\alpha=1}^s \tilde{E}_\alpha$ as eigenspace $\tilde{E}_\alpha$ corresponding to the 
    matrix $\tilde{D}$, with $\tilde{D}|_{\tilde{E}_\alpha}=m_\alpha \operatorname{I}_{\tilde{E}_\alpha}$. And we decompose $v$ as
    \[
        v=\sum_{\alpha=1}^s v_\alpha,\quad v_\alpha\in \tilde{E}_\alpha.
    \]
    
    Since $P$ preserves these decompositions, i.e. $PD=\tilde{D}P$, 
    for every $\alpha=1,2,\dots s$ we know $|u_\alpha|\lesssim |v_\alpha|$ for some constant depending on the matrix $P$. Recall 
    the definition of $q$-norms, $\tilde{q}$-norms in Definition \ref{def:qball and n tuple} and the definition of $\gamma$
    \[
        |u|_q=\max_{\alpha=1}^s (\|u_\alpha\|_{\infty})^{\frac{\log M_n}{\log m_\alpha}},\quad 
        |v|_{\tilde{q}}=\max_{\alpha=1}^s (\|v_\alpha\|_\infty)^{\frac{\log m_W}{\log m_\alpha}},
        \qquad \log M_n=\gamma\log m_W,
    \]
    this implies that
    \[
        |u|_q\leq C(|v|_{\tilde{q}})^{\gamma}
    \]
    for some constant $C$ depending on $B$ and $q,\tilde{q}$. This completes the proof of \eqref{eq:interpretation of choice of gammaW estimate 1}.

    Note that the conditions $u\in W$ and $B^Tu=v$ are equivalent to the condition that $u$ satisfies the equation 
    \[
        \begin{pmatrix}
            B^T\\L 
        \end{pmatrix}u=\begin{pmatrix}
            v\\0
        \end{pmatrix}
    \]
    Viewing all matrices as linear maps between $\mathbb{R}$-linear spaces, we know since $\ker L=W$ and $\ker B^T=V$,  the matrix $\begin{pmatrix}
            B^T\\L 
        \end{pmatrix}$ is then invertible in $M_n(\mathbb{R})$. Hence we can find an inverse $A=\begin{pmatrix}
            A_1 & A_2
        \end{pmatrix}$ with $A_1:\mathbb{R}^d\to \mathbb{R}^n$ and $A_2:\mathbb{R}^{n-d}\to \mathbb{R}^n$. It is easy to see that $A_1$ and $A_2$ preserve the decomposition described above, i.e. 
        \[
            DA_1=A_1\tilde{D},\quad D'A_2=A_2D
        \]
        Moreover we have $u=A_1v$. Thus the estimate \eqref{eq:interpretation of choice of gammaW estimate 2} for $|u|_q$ can be deduced following the same argument above.
\end{proof}

\begin{remark}
    Note that the solution $u\in W$ to $B^Tu=v$ for $v\in \mathbb{Z}^d$ is not necessarily an integer vector, since
    the matrix
    $
        \begin{pmatrix}
            B^T\\L 
        \end{pmatrix}
    $
    may not be invertible in $M_n(\mathbb{Z})$. For example, 
    consider $n=2, d=1$ and $W=\mathbb{R}(1,1),\,V=\mathbb{R}(1,-1)$. Then the matrices $B^T$ and $L$ can be chosen as
    \[
        B^T= (1\quad 1),\quad L=(1,-1).
    \]
    Thus the matrix $\begin{pmatrix}
            B^T\\L 
        \end{pmatrix}$ has determinant $-2$, hence non-invertible in $M_n(\mathbb{Z})$. And we can choose $u=(1/2,1/2)^T\in W$ so that $B^Tu=1\in \mathbb{Z}^d=\mathbb{Z}$.
\end{remark}

We now turn to the proof of the multiplier lemma. 
We fix $k$ for the convenience of notations and introduce the notation
\[
H:=\Lambda_{W,k},\quad \tilde{H}:=\mathbb{Z}^d/\tilde{D}^k\mathbb{Z}^d
\]
Recall there is an isomorphism $\varphi_k:\tilde{H}\to H$ induced by the integer matrix $B:\mathbb{Z}^d\to \mathbb{Z}^n$.

    By assumption of Lemma~\ref{lem:relative-multiplier}, we know $\operatorname{supp} f_k\subset \Lambda_{W,k}+c$ for some $c\in G_k$.
    Thus we can define the function $h:H\to \mathbb{C}$ via $h(x)=f_k(c+x)$, and also define the function $\tilde{h}:\widetilde{H}\to \mathbb{C}$ via 
    $\tilde{h}(y):=h(\varphi_k(y))=f_k(c+\varphi_k(y))$.

    % We now apply Proposition~\ref{lem:multiplier lemma} on the function $\tilde{H}$ on $\mathbb{Z}^d/\widetilde{D}^k\mathbb{Z}^d$. Let $\widetilde q$ be the associated weight vector and choose
    % $C_{\widetilde q}\geq1$ so that Lemma~\ref{lem:lifting-intrinsic-balls} holds with this constant. Set
    % $T:=C_{\widetilde q}|\operatorname{supp}\widetilde h|^{1/Q_W}$.
    % Since $\widetilde h\neq0$, after enlarging
    % $C_{\widetilde q}$ if necessary we may assume $T\geq1$.

    Apply Proposition \ref{lem:multiplier lemma} for the function $\tilde{h}$ 
    defined on $\tilde{H}=\mathbb{Z}^d/\tilde{D}^k\mathbb{Z}^d$,
    we obtain a non-zero function    $\tilde{g}:\tilde{H}\to \mathbb{C}$, a
    constant $C_{\tilde{q}}$ independent of $k$, a real number $\tilde{R}$ satisfies
    \begin{equation}\label{eq:Control of tilde R in the proof of 4.1}
        \tilde{R}\leq C_{\tilde{q}}|\operatorname{supp} f_k|^{1/Q_W},
    \end{equation}
    a primitive vector
    $\tilde{u}\in \mathbb{Z}^d\setminus \tilde{D}^k\mathbb{Z}^d$,
    and some $\zeta\in \mathbb{Q}$ such that 
    \[
        \begin{aligned}
            &\operatorname{supp} \tilde{g}\subset \operatorname{supp} \tilde{h}\cap \left\{y\in \tilde{H}:
            \langle y,\tilde{D}^{-k}\tilde{u}\rangle \equiv \zeta\,(\operatorname{mod}1)\right\},\\ 
            &\operatorname{supp} \mathcal{F}_{\tilde{H}_k}\tilde{g}\subset \operatorname{supp} \mathcal{F}_{\tilde{H}_k} \tilde{h}+
             B_{\tilde{q}}(\tilde{R}), \qquad ||u||_{\tilde{q}}\leq \tilde{R}.
        \end{aligned}
    \]
    We can also assume that $\tilde{R}\geq 1$ since $f_k$ is non-zero.

    Now we push everything defined in $\tilde{H}$ forward to $H+c\subset G$ using $\varphi_k$.
    We simply define the desired function $g_k:G_k\to \mathbb{C}$ 
    supported in $\Lambda_{W,k}+c$ as 
    \[ g_k(c+\varphi_k(y)):=\tilde{g}(y)
    \] and $g_k=0$ outside $c+H_k$. This definition implies $\supp g_k\subset \supp f_k$ immediately since $\supp\tilde{g}\subset\supp \tilde{h}$. 
    By \eqref{eq:interpretation of choice of gammaW estimate 1}, we can find $u_k\in \mathbb{Z}^n$ with $B^Tu_k=\tilde{u}$ satisfying the estimate
    \begin{equation}\label{eq:estimate for u_K in the proof of subspace multiplier lemma}
        |u_k|_{q}\lesssim (|\tilde{u}|_{\tilde{q}})^{\gamma}\leq \tilde{R}^\gamma
    \end{equation}
    with constant independent of $k$.
    The relation $DB=B\tilde{D}$ implies
    \[
        \langle B y,D^{-k}u_k\rangle=\langle y,\tilde{D}^{-k}\tilde{u}\rangle
    \]  for all $y\in\mathbb{Z}^d$.
    Combining with the definition of $\varphi_k$ 
    % the fact that $\varphi_k$ is induced from $B$, 
    , we obtain
    \begin{equation}\label{eq:estimate for supporf of gk in the proof of subspace multiplier lemma}
        \begin{aligned}
            \operatorname{supp} g_k&=\varphi_k(\operatorname{supp} \tilde{g})+c\\
            &\subset \operatorname{supp} f_k\cap \left\{x\in G_k:
            \langle x,D^{-k}u_k\rangle\equiv \zeta+\langle c,D^{-k}u_k\rangle \mod 1\right\}.
        \end{aligned}
    \end{equation}
    And we also note that $u_k\notin \Lambda_{V}+D^k\mathbb{Z}^n$, suppose the contrary, if $u_k=v+D^kt$ for some $v\in \Lambda_V$ and $t\in \mathbb{Z}^n$, then $\tilde{u}=B^Tu_k=B^Tv+B^TD^kt=\tilde{D}^kB^Tt$ is in $\tilde{D}^k\mathbb{Z}^d$. Here we use the fact that $B^T|_{V}=0$. Meanwhile, the equality $B^Tu_k=\tilde{u}$ and the fact that $\tilde{u}$ is primitive, imply $u_k$ is primitive.

    It remains to examine the support of the Fourier transform of $g_k$. In view of \eqref{eq:Relation of the transform on G and the transform on subgroup H}, it is natural to consider the new function $g^\sharp:H\to \mathbb{C}$ defined $g^\sharp_k(x)=g_k(x+c)$.
    Note that the isomorphism $\varphi_k$
    induces the dual isomorphism $\varphi_k$
    \[
    \hat{\varphi}_k:
    G_k/\Lambda_{V,k}
    \xrightarrow{\sim}
    \mathbb Z^d/\tilde D^k\mathbb Z^d,
   \]
    as described in Lemma \ref{lem:finite-annihilator}.
    Then we know
    \begin{equation}\label{eq:Fourier support of gk sharp}
        \begin{aligned}
        \operatorname{supp} \mathcal{F}_{H}g_k^\sharp&=(\hat{\varphi}_k)^{-1}(\operatorname{supp} 
        \mathcal{F}_{\tilde{H}} \tilde{g})\\
        &\subset (\hat{\varphi}_k)^{-1}(\operatorname{supp} 
        \mathcal{F}_{\tilde{H}} \tilde{h})+(\hat{\varphi}_k)^{-1}(
        B_{\tilde{q}}(\tilde{R}_k))\\
        &=\operatorname{supp} \mathcal{F}_H h+(\hat{\varphi}_k)^{-1}(B_{\tilde{q}}(\tilde{R}_k))
        \end{aligned}
    \end{equation}
    We need the following lemma. 
    \begin{lemma}\label{lem:transfer estimate from Btildeq ball R to Bq ball}
        Let $\varphi_k$ and $\hat{\varphi}_k$ be as above and $R\geq 1$. 
        Suppose we are given $x\in \mathbb{Z}^n$,
        with 
        \[
            [x]+\Lambda_{V,k}\in (\hat{\varphi}_k)^{-1}(B_{\tilde{q}}(R))\subset G_k/\Lambda_{V,k},
        \]
        where $[x]\in G_k$ is the image of $x$
        under the quotient map $\mathbb{Z}^n\to G_k=\mathbb{Z}^n/D^k\mathbb{Z}^n$. Then we can decompose 
        \[
            x=x^{(1)}+x^{(2)}+x^{(3)}
        \]
        such that $x^{(1)}\in D^k\mathbb{Z}^n,x^{(2)}\in \Lambda_{V}$ and 
        $
            |x^{(3)}|_{q}\leq C_2(R+1)^{\gamma}
        $
        for some constant $C_2>0$ independent of $x$, $k$ and $R$.
    \end{lemma}
    \begin{proof}
    We recall by Lemma \ref{lem:finite-annihilator}, the map $\hat{\varphi}_k$ is explicitly expressed as 
        \[
            \hat{\varphi}_k
    \bigl([x]+\Lambda_{V,k}\bigr)
    =
    B^Tx+\widetilde D^k\mathbb Z^d,
        \]
    for all $x\in\mathbb{Z}^n$ and $[x]$ is its image in $G_k$.
    Now let $x\in \mathbb{Z}^n$ so that 
    $B^Tx+\tilde{D}^k\mathbb{Z}^d$ lies in $B_{\tilde{q}}(R_k)\subset \mathbb{Z}^d/\tilde{D}^k\mathbb{Z}^d$, 
    which means that there exists
    $v\in \mathbb{Z}^d$
    so that $B^Tx+\tilde{D}^kv\in B_{\tilde{q}}(R_k)\subset\mathbb{Z}^d$. 
    We can pick $u\in \mathbb{Z}^n$ with $B^Tu=v$ by Lemma \ref{lem:interpretation of choice of gammaW}.
    We take $x^{(1)}=-D^ku$, and in the following we can replace $x$ by $x+D^ku$.

    Set $y=B^Tx$, we have
    \[
        y\in B_{\tilde{q}}(R_k)\subset \mathbb{Z}^d.
    \]
    Let $\tilde{x}\in \mathbb{R}^n$ be the orthogonal projection of $x$ onto $V$, then $x-\tilde{x}\in V^{\perp}=W$.
    Since $B^T\tilde{x}=0$, we know $B^T(x-\tilde{x})=y$, thus estimate \eqref{eq:interpretation of choice of gammaW estimate 2}
    implies that for some constant $C_1$ 
    independent of $x$ and $R$
    \[
        |x-\tilde{x}|_q\leq C_1(|y|_{\tilde{q}})^\gamma\leq C_1R^{\gamma}.
    \]
    
    Let $x^{(2)}\in \Lambda_V$ be the point in $\Lambda_V=V\cap \mathbb{Z}^n$ closest to $\tilde{x}$, then there exist a constant $C'$ depending on the space $V$ such that $\lvert \tilde{x}-x^{(2)}\rvert_q\leq C'$, set $x^{(3)}=x-x^{(2)}$, we deduce that
    \[
        |x^{(3)}|_q\leq |x-\tilde{x}|_q+|\tilde{x}-x^{(2)}|_q\leq C_1R^\gamma+C'\leq C_2R^{\gamma}
        \]
        for some constant $C_2$ independent of $R$ and $x$. Note here we use the assumption that $R\geq 1$.
        This completes the proof.
        
    \end{proof}
% \textit{Version1: Zhirui Li}
%     Recall Lemma~\ref{lem:coset-fourier-transform}, we know $$\supp \hat{f}_k=\rho^{-1}(\supp\mathcal{F}_{H_k}h)\text{ and }\supp \hat{g}_k=\rho^{-1}(\supp\mathcal{F}_{H_k}g_{H_k}),$$where $\rho:G_k\to G_k/H^{\perp}_k=G_k/\Lambda_{V,k}$. Since $$\supp\mathcal{F}_{H_k}g_{H_k}\subset\supp\mathcal{F}_{H_k}h+(\hat{\varphi}_k)^{-1}B_{\tilde{q}}(\widetilde{R}_k),
%     $$ combine with Lemma~\ref{lem:transfer estimate from Btildeq ball R to Bq ball}, we know $$
%     \supp\hat{g_k}\subset\supp \hat{f_k}+\Lambda_{V,k}+B_{\widetilde{q}}(C\widetilde{R}_k^{\gamma_W})
%     $$ for a constant $C:=\max\{1,C_1,C_2\}$. Set $R:=C\widetilde{R}_k^{\gamma_W}\geq 1$, then Lemma~\ref{lem:relative-multiplier} follows from the formula \eqref{eq:estimate for supporf of gk in the proof of subspace multiplier lemma}, \eqref{eq:estimate for Fourier supporf of gk in the proof of subspace multiplier lemma}, and \eqref{eq:estimate for u_K in the proof of subspace multiplier lemma} directly, that finally completes the proof.

    % \textit{Version2: Hong Zhang}
    
    Recalling
    \eqref{eq:Relation of the transform on G and the transform on subgroup H},
    which illustrates the relation between the Fourier transform with respect to the subgroup $H$ and the Fourier transform with respect to $G_k$ of a function supported on some $H$-coset, we know
    \[
        \operatorname{supp }\mathcal{F}_H h\subset\{[\xi]\in G_k/\Lambda_{V,k}:\xi\in\operatorname{supp} \hat{f}_k\}.
    \]
    Thus it follows from Lemma \ref{lem:transfer estimate from Btildeq ball R to Bq ball}, \eqref{eq:Relation of the transform on G and the transform on subgroup H} and \eqref{eq:Fourier support of gk sharp} that   
    \[
        \operatorname{supp}\hat{g}_k\subset \operatorname{supp} \hat{f}_k+\Lambda_{V,k}+B_q(C\tilde{R}_k^{\gamma}) 
    \]
    for some constant $C>0$ independent of $k$. 
    Since the Fourier support of $f_k$ is invariant under translation along $\Lambda_{V,k}$ (by \eqref{eq:Translation invariance} and the support condition of $\hat{f}_k$), we obtain
    \begin{equation}\label{eq:estimate for Fourier supporf of gk in the proof of subspace multiplier lemma}  
    \operatorname{supp}\hat{g}_k\subset \operatorname{supp} \hat{f}_k+B_q(C\tilde{R}_k^{\gamma}) 
    \end{equation}
    
    Finally, we can take $R$ required in Lemma \ref{lem:relative-multiplier} to be $R=C\tilde{R}^\gamma$ for some large constant $C$. 
    We conclude that the property \eqref{eq:relative-multiplier-physical} follows from \eqref{eq:estimate for supporf of gk in the proof of subspace multiplier lemma}, 
    the property \eqref{eq:relative-multiplier-fourier} follows from 
    \eqref{eq:estimate for Fourier supporf of gk in the proof of subspace multiplier lemma} and \eqref{eq:estimate for u_K in the proof of subspace multiplier lemma}, and property \eqref{eq:relative-multiplier-radius} follows from \eqref{eq:Control of tilde R in the proof of 4.1}. This completes the proof of Lemma \ref{lem:relative-multiplier}.

\subsection*{Acknowledgements} \vskip2mm 

The first author would like to thank his advisor, Zhiwei Zheng, and the second author would like to thank his advisor, Long jin, for their continuous encouragement and support.
We are also grateful to Junhao Shen for inspiring discussions involving the proof in Appendix \ref{subsec:proof of 2.6}. The second author is supported by National Key R$\&$D
Program of China No. 2022YFA1007400.

\subsection*{Statements} 

\vskip2mm

The authors have no relevant financial or non-financial interests to disclose. Data sharing is not applicable to this article as no datasets were used.

\bibliographystyle{alpha}
\bibliography{reference}

\end{document}